\documentclass[11pt,reqno]{amsart}
\usepackage{amssymb, bbm, color}
\usepackage{amsfonts}
\usepackage{mathrsfs}
\usepackage{amsmath}
\usepackage{graphicx}
\usepackage{hyperref}
\usepackage{float}
\usepackage{epstopdf}
\usepackage{color}
\usepackage{bm}
\usepackage{comment}
\usepackage{soul}
\usepackage{esint}
\usepackage[shortlabels]{enumitem}
\usepackage{eufrak}

\allowdisplaybreaks
\newtheorem{theorem}{Theorem}[section]
\newtheorem{proposition}[theorem]{Proposition}
\newtheorem{lemma}[theorem]{Lemma}
\newtheorem{corollary}[theorem]{Corollary}
\newtheorem{remark}[theorem]{Remark}

\newtheorem{definition}[theorem]{Definition}

\def\mcB{\mathcal{B}}

\def\mcE{\mathcal{E}}
\def\mcF{\mathcal{F}}
\def\mcK{\mathcal{K}}
\def\mcQ{\mathcal{Q}}

\def\wh{\widehat}

\def\hcQ{{\wh {\mathcal{Q}}}}

\def\hF{{\wh {F}}}

\def\capa{\mathrm{Cap}}

\def\sE{\mathcal{E}}
\def\sF{\mathcal{F}}
\def\sX{\mathcal{X}}

\def\R{{\mathbbm R}}
\def\N{{\mathbbm N}}
\def\Z{{\mathbbm Z}}

\def\bP{{\mathbb P}}
\def\bE{{\mathbb E}}

\def\<{\langle}
\def\>{\rangle}

\def\rO{\mathring{\Omega}}
\def\ro{\mathring{\omega}}
\def\rP{\mathring{\bP}}
\def\rE{\mathring{\bE}}
\def\fe{\mathsf{e}}

\numberwithin{equation}{section}

\makeatletter
\def\@settitle{\begin{center}\baselineskip14\p@\relax\normalfont\bfseries\large\@title\end{center}}
\def\@setauthors{\begingroup\def\thanks{\protect\thanks@warning}\trivlist\centering\footnotesize\@topsep30\p@\relax\advance\@topsep by -\baselineskip\item\relax\def\and{\hspace{1.2em}{\normalfont and}\hspace{1.2em}}\normalsize\authors\endtrivlist\endgroup}
\def\author@andify{\nxandlist {\unskip ,\penalty-1 \space\ignorespaces}{\unskip {\hspace{1.2em}and\hspace{1.2em}}}{\unskip ,\penalty-2 \space and\hspace{1.2em}}}
\def\section{\@startsection{section}{1}\z@{.7\linespacing\@plus\linespacing}{.5\linespacing}{\normalfont\bfseries\centering}}
\def\ps@headings{\ps@empty\def\@evenhead{\normalfont\scriptsize\rlap{\thepage}\hfil\shortauthors\hfil}\def\@oddhead{\normalfont\scriptsize\hfil\shorttitle\hfil\llap{\thepage}}\let\@mkboth\@gobbletwo}
\makeatother

\begin{document}
\title[Stochastic Homogenization on Generalized Unbounded {S}ierpi\'{n}ski Carpets]{Stochastic Homogenization on Generalized Unbounded {S}ierpi\'{n}ski Carpets}

\author{Shiping Cao}
\address{Department of Mathematics, The Chinese University of Hong Kong, Shatin, Hong Kong}
\email{spcao@math.cuhk.edu.hk}

\author{Zhen-Qing Chen}
\address{Department of Mathematics, University of Washington, Seattle, WA 98195, USA}\email{zqchen@uw.edu}

\date{December 13, 2026}

\maketitle
\makeatletter\def\shorttitle{Stochastic Homogenization on Generalized Unbounded Sierpi\'{n}ski Carpets}\makeatother

\begin{abstract}
We study the quenched homogenization problem on unbounded generalized Sierpi\'nski carpets (GSCs). On the  level $0$ approximation domain of an unbounded GSC, we consider random divergence forms with random weights that are constant on each  unit cube. We assume that the weights are uniformly bounded between two positive constants, that their law is invariant under the local isometries of the approximation domain, and that they are polynomially mixing. This includes i.i.d.  uniformly elliptic weights as a special case. We show that, for almost every environment, the scaling limit of the associated diffusion process exists and is a deterministic time change of the Brownian motion on the unbounded GSC.
\end{abstract}

\smallskip
{\small
\noindent\textit{Keywords.} Sierpi\'nski carpets, stochastic homogenization, quenched invariance principle, random conductances, Mosco convergence.

\vspace{0.6\baselineskip}\noindent\textit{2020 Mathematics Subject Classification.} Primary 60K37, 28A80; Secondary 60F17, 31C25, 31E05, 35B27.\par}
\smallskip

\section{Introduction}\label{sec1}
Scaling limits of random walks on $\Z^d$ in random environments have been studied extensively. In the simplest case, i.i.d. random weights that are bounded and bounded away from $0$ are assigned to the edges of $\Z^d$. Then the scaling limit of the random walks is a Brownian motion on $\R^d$. We refer to \cite{DFGW,SS,BD,ABDH,ADS,CD} and to the survey \cite{Bis} for various generalizations. For example, the uniform bounds on the weights of the edges are replaced there by a lower bound \cite{BD} or by moment conditions \cite{DFGW,ADS,CD}, and the i.i.d. assumption is replaced by stationarity and ergodicity with respect to the shifts of $\Z^d$ \cite{DFGW,SS,ADS,CD}. For i.i.d. weights, the variable speed random walk satisfies a quenched invariance principle without any moment condition, provided that the edges with positive weights percolate, that is, that they have an infinite connected component \cite{ABDH}.

On fractals, the earliest work on homogenization of random environments goes back to \cite{KK}, where Kumagai and Kusuoka considered the convergence of random conductance models with i.i.d. uniformly elliptic conductances on the approximation graphs of nested fractals. Their result and their method were later improved in \cite{CHK}, where the conductances are assumed to be bounded below away from $0$ and to satisfy a moment condition (see \cite[Assumptions 6.6 and 6.9]{CHK}). A stronger result on Vicsek sets, which are tree-like fractals, can be found in \cite{HM}.

Despite these works, the topic is still at an early stage. First, strong assumptions on the random environments are needed, for example a lower bound on the conductances in \cite{KK,CHK}. Second, the existing works \cite{KK,CHK,HM} all concern finitely ramified fractals. They reduce the problem to the convergence of discrete Dirichlet forms on the finite graph that consists of the boundary vertices of a cell. There are essential difficulties in extending this approach to fractals that are not finitely ramified, such as Sierpi\'nski carpets.

In this paper, we study the homogenization problem on unbounded generalized Sierpi\'nski carpets ({\it GSCs}). Our main result, Theorem \ref{thm}, is a quenched invariance principle for uniformly elliptic weights. It covers i.i.d. weights and, more generally, weights whose law is invariant under the local isometries of the carpet and which are polynomially mixing.

\medskip

To our knowledge, Theorem \ref{thm} is the first quenched invariance principle for random media on a fractal that is not finitely ramified. It applies to all generalized Sierpi\'nski carpets in all dimensions $d\geq 2$, including the Sierpi\'nski sponge. The earlier results \cite{KK,CHK,HM} concern finitely ramified fractals, and those of \cite{KK,CHK} are annealed. 
The main contributions and novelties of this paper are as follows.

\begin{enumerate}
	\item[\rm (i)] We prove the invariance principle for almost every environment, along the full sequence of scales, and for every starting point.

	\item[\rm (ii)] On generalized Sierpi\'nski carpets, the homogenization problem cannot be reduced to finite graphs, so we develop a new approach. Our approach has four ingredients. The first is a criterion for Mosco convergence of the corresponding Dirichlet forms through the effective conductances between countably many pairs of unions of cells. The second is the identification of the annealed limit by the uniqueness theorem \cite[Theorem 1.2]{BBKT} of Barlow, Bass, Kumagai and Teplyaev. The third is a variance bound for the energies of the limit forms. It only uses the independence of  the energies on non-touching cells. The fourth is a multiscale analysis of good and bad cubes. It uses harmonic replacements and uniform decay estimates for the energy measures of harmonic functions.

	\item[\rm (iii)] Our method only uses two properties of the environment. The first is the invariance of its law under the local isometries of the carpet, which replaces stationarity. The second is a polynomial decay of correlations. So our result covers i.i.d. weights as well as  finite-range dependent and polynomially mixing weights; see Remark \ref{remark14}. We do not treat general ergodic environments in this paper.

	\item[\rm (iv)] We bound the homogenized constant by the harmonic and the arithmetic means of the weights; see Proposition \ref{prop67}.
\end{enumerate}

\medskip

To state our setting and the results precisely, we recall the definition of GSCs and their approximation domains (also called pre-carpets) from \cite{BB5,BBKT}. We fix integers $d\geq 2$ and $L_F\geq 3$. The symbol $:=$ means equality by definition. For each integer $n\in \Z$, we introduce the collection of cubes with side length $L_F^{-n}$: 
\[
\hcQ_n:=\Big\{\prod_{i=1}^d[(l_i-1)L_F^{-n}, \, l_iL_F^{-n}]:l_i\in \mathbb{Z},i=1,2,\cdots,d \Big\}.
\]
The hat indicates that $\hcQ_n$ is an infinite collection of cubes. It distinguishes $\hcQ_n$ from the collection $\mcQ_n$ used in \cite{CaoChen1}. For a set $A\subset \R^d$ and $n\in\Z$, we denote 
\[
\hcQ_n(A):=\big\{Q\in \hcQ_n: \operatorname{int}(Q)\cap A\neq \emptyset \big\},
\]
where $\operatorname{int}(Q)$  denotes the interior of $Q$ in $\R^d$.  

\begin{figure}[htp]
	\includegraphics[width=3.5cm]{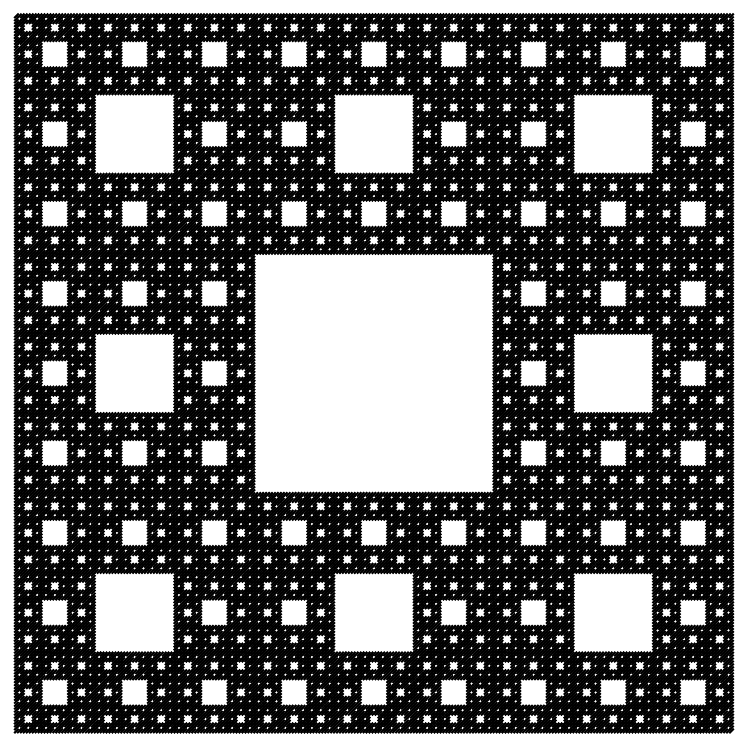}
	\caption{The standard Sierpi\'{n}ski carpet in $\R^2$}\label{fig1}
\end{figure}

\begin{figure}[htp]
	\includegraphics[width=3.5cm]{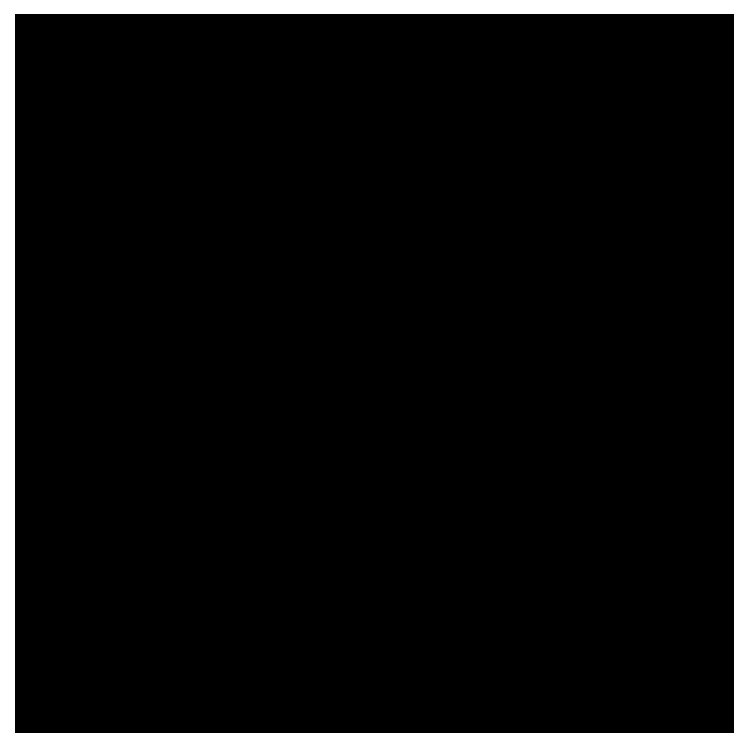}\qquad 
	\includegraphics[width=3.5cm]{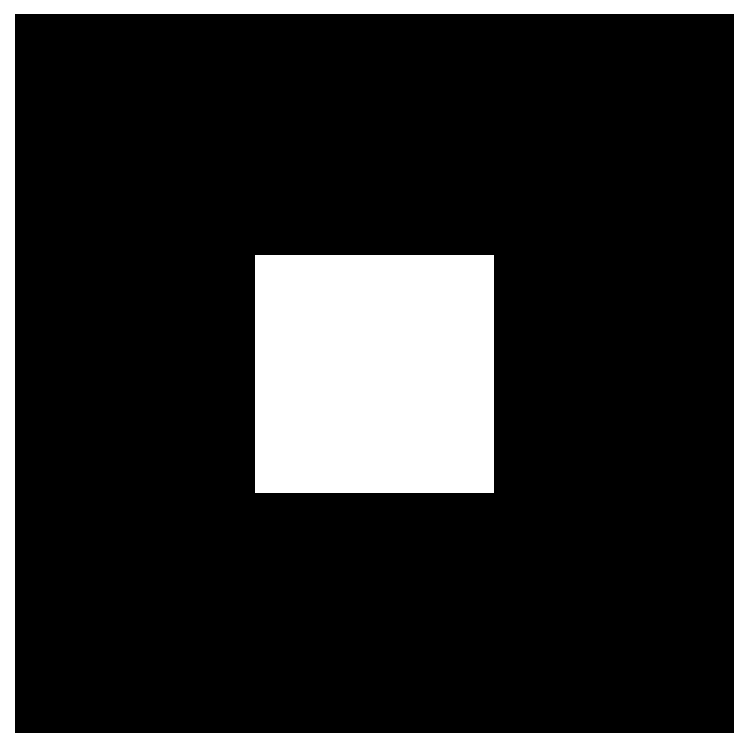}\qquad
	\includegraphics[width=3.5cm]{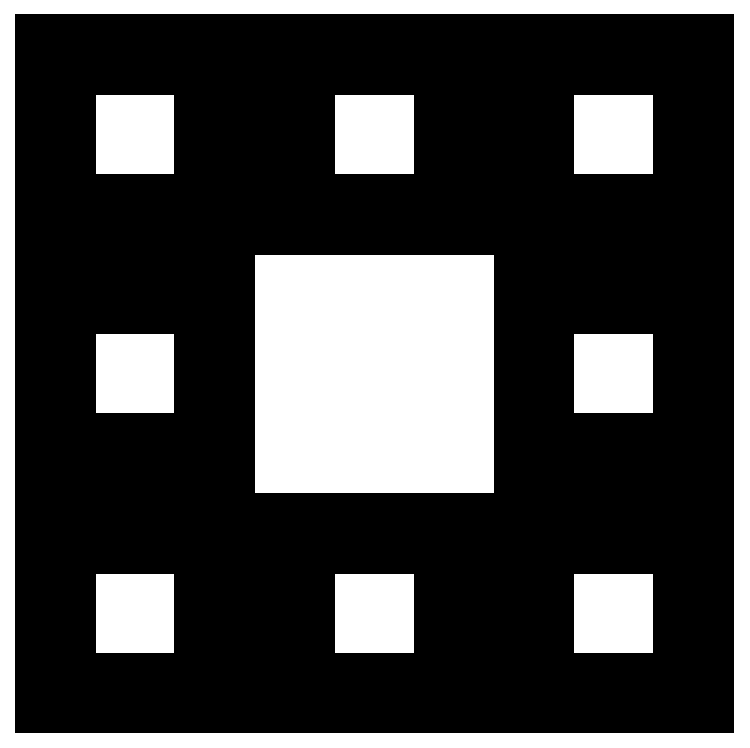}
	\caption{Approximation domains $F_0$, $F_1$ and $F_2$ of the standard {S}ierpi\'{n}ski carpet }\label{fig2}
\end{figure}

\begin{figure}[htp]
	\includegraphics[width=5cm]{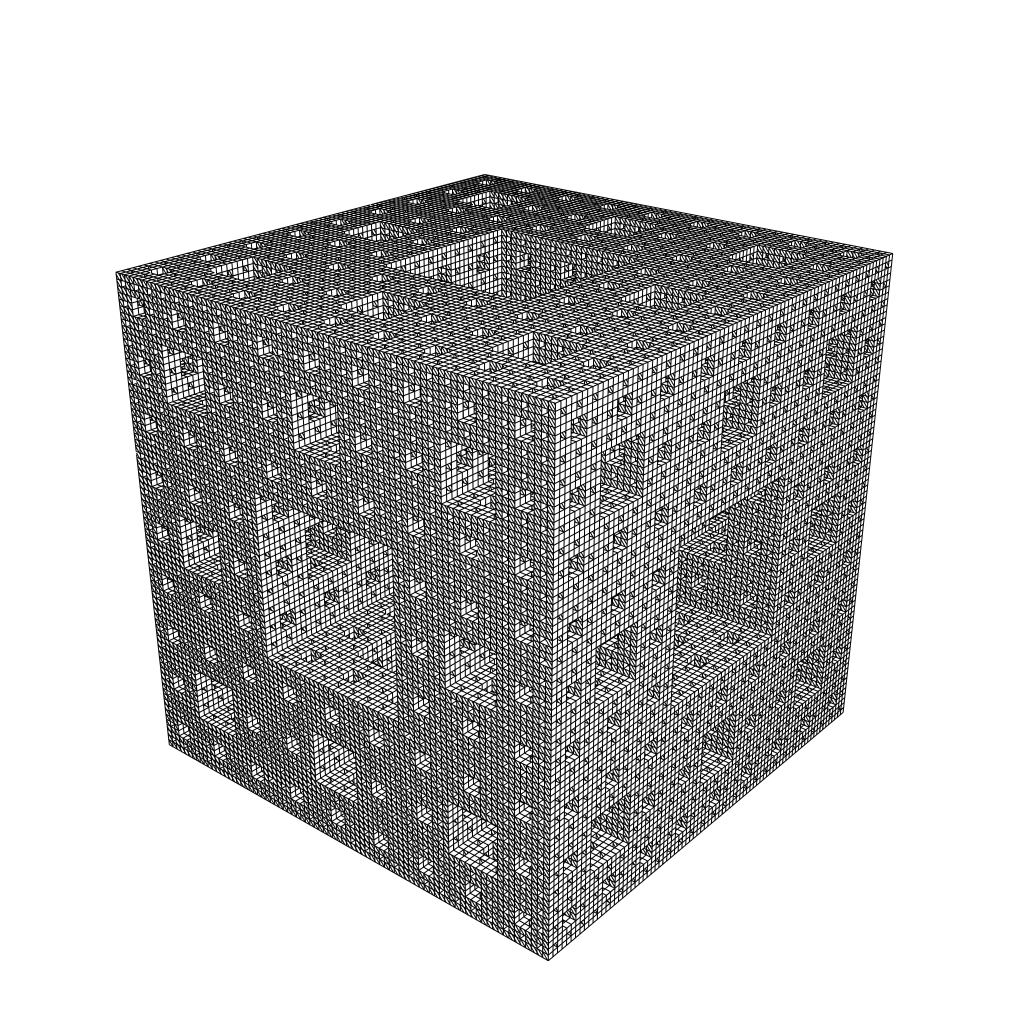}\vspace{-0.3cm}
	\caption{The {S}ierpi\'{n}ski sponge in $\R^3$}\label{SC3d}
\end{figure}

We let $F_0=[0,1]^d\in \hcQ_0$ and let $F_1\subsetneq F_0$ be a union of cubes in $\hcQ_1$. Inductively, we define
\[
F_n:=\bigcup_{Q\in \hcQ_1(F_1)} \Psi_Q(F_{n-1})\quad\hbox{ for }n\geq 2,
\]
where for each $Q\in \bigcup^\infty_{n=-\infty} \hcQ_n$,   $\Psi_Q$ is  the orientation preserving affine map from  $F_0$ onto $Q$. We call 
\[F=\bigcap_{n=0}^\infty F_n\] 
a generalized Sierpi\'nski carpet (GSC) if the following conditions {\rm (SC1)}--{\rm (SC4)} hold.
\begin{enumerate}[label={\rm (SC\arabic*)}]
	\item (Symmetry) $F_1$ is preserved by all the isometries of the unit cube $F_0$.
	
	\item (Connectedness) The interior ${\rm int}(F_1)$ of $F_1$ is connected.
	
	\item (Non-diagonality) Let $n\geq 1$ and $B\subset F_0$ be a cube of side length $2L_F^{-n}$, which is the union of $2^d$ distinct elements of $\hcQ_n$. If $\text{int}(F_1\cap B)$ is non-empty, then it is connected.
	
	\item (Borders included) $F_1$ contains the line segments
	{$\{x=(x_1,x_2,\cdots,x_d):0\leq x_i\leq 1 \hbox{ and } x_j=0 \hbox{ for } j\not= i \}$  for $1\leq i\leq d$. }
\end{enumerate}
Let  $m_F=\#\hcQ_1(F_1)$. Then $d_f=\frac{\log m_F}{\log L_F}$ is the Hausdorff dimension of $F$. The standard {S}ierpi\'{n}ski carpet in $\R^2$ is the GSC with $L_F=3$ and $m_F=8$. Its level one approximation domain $F_1$ is obtained from the unit square $F_0$ by removing the central square of side length $1/3$. Figure \ref{fig1} shows the standard Sierpi\'nski carpet in $\R^2$, and Figure \ref{fig2} shows its approximation domains $F_0,F_1,F_2$. Figure \ref{SC3d} shows the {S}ierpi\'{n}ski sponge, which is an example of GSC in $\R^3$.
 
\begin{figure}[htp]
	\includegraphics[width=5cm]{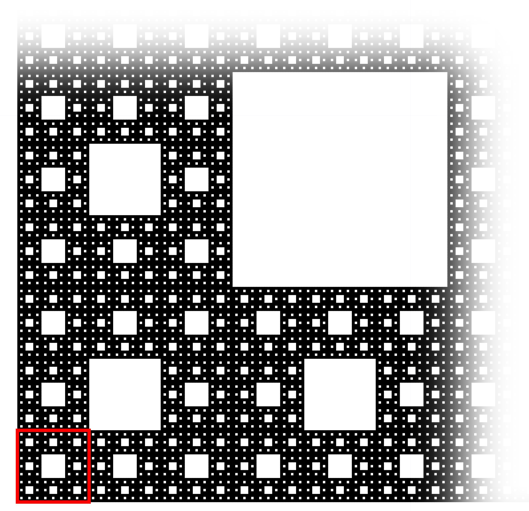}
	\caption{The unbounded standard Sierpi\'{n}ski carpet in $\R^2$}\label{fig4}
\end{figure}

In this paper, we focus on the unbounded GSC
\[
\hF=\bigcup_{k=0}^\infty L_F^kF.
\]
On $\hF$ a homogenization result can be stated naturally. See Figure \ref{fig4} for a picture of the unbounded standard Sierpi\'nski carpet in $\R^2$.
  We let 
$$
\wh {F}_n:=\bigcup_{Q\in \hcQ_n(\hF)}Q  
\quad \hbox{for }n\geq 0.
$$
Then $\{\wh {F}_n; n\geq 1\}$ is a decreasing sequence of unbounded closed sets in $\R^d$  with  $\bigcap_{n=0}^\infty\wh {F}_n=\wh {F}$, and 
$\wh {F}_n=L_F^{-1}\wh {F}_{n-1}$ for $n\geq 1$. 

\medskip

GSCs are infinitely ramified fractals. The study of Brownian motions on GSCs was initiated by Barlow and Bass \cite{BB1} in 1989. They constructed Brownian motions, also known as locally symmetric diffusions, on a planar GSC by a probabilistic approach. These processes are weak subsequential limits of the rescaled reflected Brownian motions $W_{\lambda_nt}^{(F_n)}$ on $F_n$, where $\lambda_n\in (0,\infty)$, $n\geq 0$, are time scaling factors. The same construction extends to higher dimensional cases in \cite{BB5}. The scaling factor $\lambda_n$ is given by
\begin{equation}\label{e:1.1}
\lambda_n=(\rho_F m_F /L_F^2)^n \quad \hbox{for }  n\geq 0,
\end{equation} 
where $\rho_F >0$ is the resistance scaling factor for $F$.  
  Using the resistance estimates \cite{BB3,Mc} and the elliptic Harnack inequalities \cite{BB1,BB5}, Barlow and Bass \cite{BB4,BB5}
	established the sub-Gaussian heat kernel estimates for a Brownian motion on GSCs:
\begin{equation}\label{e:1.2}
\begin{aligned}
 & \frac{c_1}{t^{d_f/d_w}}\exp \left({-c_2 \left(\frac{\rho(x,y)^{d_w}  }{t}\right)^{{1}/{(d_w-1)}}} \right) \leq p(t,x,y)\\ 
 & \hskip 0.2truein \leq \frac{c_3}{t^{d_f/d_w}}\exp \left({-c_4 \left(\frac{\rho(x,y)^{d_w}  }{t}\right)^{{1}/{(d_w-1)}}} \right) 
 \quad \hbox{for }  (t, x, y) \in (0, 1] \times F\times F,
\end{aligned}
\end{equation}
where 
$$
d_w:= \log (\rho_F m_F )/\log L_F >2 
$$
is called the walk dimension of $F$; see \cite[Theorem 1.3 and Remark 5.4]{BB5} or \cite[Remark 4.33]{BBKT}. We refer the reader to  \cite{KZ, GY} for two other constructions of Brownian motion on two-dimensional GSCs. Barlow, Bass, Kumagai and Teplyaev \cite[Theorem 1.2]{BBKT} proved the uniqueness of locally symmetric diffusions on GSCs. Using this result, we showed in \cite[Theorem 1.1]{CaoChen1} that on any GSC $F$ the full sequence $W_{\lambda_m t}^{(F_m)}$, $m\geq 0$, converges weakly to the Brownian motion on $F$. The above results hold on unbounded GSCs as well.  See Section \ref{sec2} and Corollary \ref{coro:4.13} for details.

 \medskip 

The convergence result in \cite[Theorem 1.1]{CaoChen1} is the starting point of our study of the quenched invariance principle of diffusions on GSCs in
 random environments.
 
 \medskip

\noindent\textbf{\emph{Random environment}}. 
Let $1\leq \Lambda<\infty$. The sample space is $\Omega=[\Lambda^{-1},\Lambda]^{\hcQ_0(\hF)}$ with its product Borel $\sigma$-field $\mathscr{F}$. We write $\omega_Q$ for the $Q$-coordinate of $\omega\in \Omega$, and $\mathscr{F}_{\mathcal{A}}:=\sigma(\omega_Q:Q\in \mathcal{A})$ for $\mathcal{A}\subset \hcQ_0(\hF)$. For a family $\mathcal{A}$ of cubes, $\bigcup\mathcal{A}$ denotes the union of its members. Let $\bP$ be a probability measure on $(\Omega,\mathscr{F})$, with expectation $\bE$. We consider the following two conditions on $\bP$.
\begin{enumerate}
\item[\rm (A1)] (Invariance under local isometries) Let $j\geq 0$, let $\mathcal{A},\mathcal{A}'$ be finite subsets of $\hcQ_{-j}(\hF)$, and let $\psi$ be an isometry of $\R^d$ that maps each cube of $\mathcal{A}'$ onto a cube of $\mathcal{A}$. Then the two families $\{\omega_{\psi(Q)}:Q\in \hcQ_0(\hF),\,Q\subset \bigcup\mathcal{A}'\}$ and $\{\omega_{Q}:Q\in \hcQ_0(\hF),\,Q\subset \bigcup\mathcal{A}'\}$ have the same law under $\bP$.
	
\item[\rm (A2)] (Polynomial mixing) There are constants $C_\alpha,\kappa\in(0,\infty)$ such that 
\[
\big|\bP(E\cap E')-\bP(E)\,\bP(E')\big|\leq C_\alpha\, r^{-\kappa}
\]
for each $r\geq 1$, all finite sets $\mathcal{A},\mathcal{A}'\subset \hcQ_0(\hF)$ with $\rho\big(\bigcup\mathcal{A},\bigcup\mathcal{A}'\big)\geq r$, and all events $E\in \mathscr{F}_{\mathcal{A}}$ and $E'\in \mathscr{F}_{\mathcal{A}'}$.
\end{enumerate}
In {\rm (A1)}, the isometry $\psi$ maps the cubes of $\hcQ_0(\hF)$ contained in $\bigcup\mathcal{A}'$ onto cubes of $\hcQ_0(\hF)$, by {\rm (SC1)}. If the coordinates $\omega_Q$, $Q\in \hcQ_0(\hF)$, are i.i.d. under $\bP$, then {\rm (A1)} holds, and {\rm (A2)} holds with $0$ in place of $C_\alpha r^{-\kappa}$. More examples are given in Remark \ref{remark14}.

Denote by $\mu_0$ the $d$-dimensional Lebesgue measure on the unbounded Lipschitz domain $\wh F_0$, and by $W^{1,2}(\wh {F}_0)$ the Sobolev space of   functions   $f\in L^2(\wh F_0, \mu_0)$ whose distributional derivatives $\nabla f$ are in $ L^2(\wh F_0, \mu_0)$. For each $\omega\in \Omega$, we define a strongly local regular Dirichlet form $(\mcE^{(\wh {F}_0,\omega)},W^{1,2}(\wh {F}_0))$ on $L^2(\wh {F}_0; \mu_0)$
by 
 \[
\mcE^{(\wh {F}_0,\omega)}(f,g)=\sum_{Q\in \hcQ_0(\hF)}\frac{\omega_Q}{2}\int_{Q}\nabla f(x)\cdot\nabla g(x)\,\mu_0(dx)
\qquad\hbox{for }  f,g\in W^{1,2}(\wh {F}_0).
\]
Let $\Big((X^{(\hF_0,\omega)}_t)_{t\geq 0},\mathbb{P}_x^{(\hF_0,\omega)}\Big)$ be the Hunt process associated with $(\mcE^{(\hF_0,\omega)},W^{1,2}(\wh {F}_0))$. It is known that $X^{(\hF_0,\omega)}$ has continuous sample paths with infinite lifetime;
see \cite[Proposition 2.3,  and Remarks 1 and 2]{Ch}.

We let $X^{(\hF_n,\omega)}_t:=L_F^{-n}X^{(\hF_0,\omega)}_{\alpha_nt}$ with $\alpha_n=L_F^{d_wn}$, and $\mathbb{P}^{(\hF_n,\omega)}_{x}:=\mathbb{P}^{(\hF_0,\omega)}_{L_F^nx}$. Then $\big((X^{(\hF_n,\omega)}_t)_{t\geq 0},\mathbb{P}_x^{(\hF_n,\omega)}\big)$ is a diffusion process on $\hF_n$. 

By Theorem \ref{thm33} below, applied with the coefficient $a(x)=\sum_{Q\in\hcQ_0(\hF)}\omega_Q1_{\operatorname{int}(Q)}(x)$, the process $X^{(\hF_0,\omega)}$ has a jointly continuous transition density $p^{(\hF_0,\omega)}_t(x,y)$ with respect to $\mu_0$, which satisfies two-sided sub-Gaussian estimates. Let $\mu_n$ be the measure on $\hF_n$ given by $\mu_n(A)=m_F^{-n}\mu_0(L_F^nA)$. Then the process $X^{(\hF_n,\omega)}$ has the jointly continuous transition density
\[
p^{(\hF_n,\omega)}_t(x,y)=m_F^{\,n}\,p^{(\hF_0,\omega)}_{L_F^{d_wn}t}\big(L_F^nx,L_F^ny\big),\qquad t>0,\ x,y\in\hF_n,
\]
with respect to $\mu_n$.

\begin{remark}\rm By the heat kernel estimates of Theorem \ref{thm33}, $\big((X^{(\hF_0,\omega)}_t)_{t\geq 0},\mathbb{P}_x^{(\hF_0,\omega)}\big)$ is a Feller process with the strong Feller property. So the law $\mathbb{P}_x^{(\hF_0,\omega)}$ of $X^{(\hF_0,\omega)}$ is well defined for every starting point $x\in\hF_0$.\qed 
\end{remark}

\begin{theorem}\label{thm}
Suppose that $\bP$ satisfies {\rm (A1)} and {\rm (A2)}. Then there are a constant $C_0$ with $\big(\bE[\omega_Q^{-1}]\big)^{-1}\leq C_0\leq \bE[\omega_Q]$ for each $Q\in\hcQ_0(\hF)$, and an event $\Omega_2\in \mathscr{F}$ with $\bP(\Omega_2)=1$ such that the following holds for each $\omega\in \Omega_2$. For each $x\in \hF$ and each sequence $x_n\in \hF_n$, $n\geq 0$, with $\lim_{n\to\infty}x_n=x$, we have
\[
\mathbb{P}^{(\hF_n,\omega)}_{x_n}\Big((X^{(\hF_n,\omega)}_{t})_{t\geq 0}\in \cdot\Big)\Rightarrow \mathbb{P}^{(\hF)}_{x}\Big((X^{(\wh {F})}_{C_0t})_{t\geq 0}\in \cdot\Big) \quad \hbox{as } n\to\infty ,
\]
where $\big((X^{(\wh {F})}_t)_{t\geq 0},\mathbb{P}^{(\wh {F})}_x\big)$ is the Brownian motion on $\wh {F}$ (see Section \ref{sec2} for the precise definition), and the weak convergence of laws refers to the topology of local uniform convergence on $C([0,\infty);\R^d)$.
\end{theorem}

The above theorem applies in particular to the i.i.d. case.

\begin{corollary}\label{coriid}
	Suppose that the coordinates $\omega_Q$, $Q\in \hcQ_0(\hF)$, are i.i.d. under $\bP$, with values in $[\Lambda^{-1},\Lambda]$. Then the conclusion of Theorem \ref{thm} holds.
\end{corollary}
\begin{proof}
	The weights are i.i.d. and bounded. So {\rm (A1)} holds, and {\rm (A2)} holds because events in $\mathscr{F}_{\mathcal{A}}$ and $\mathscr{F}_{\mathcal{A}'}$ are independent if $\mathcal{A}\cap\mathcal{A}'=\emptyset$. Hence Theorem \ref{thm} applies.
\end{proof}

\smallskip

\begin{remark}\label{remark14}\rm
We comment on the assumptions on the environment. As mentioned above, conditions {\rm (A1)} and {\rm (A2)} hold for i.i.d. weights. They also hold for finite-range dependent fields that are invariant under local isometries. An example is $\omega_Q=\Phi\big(\xi_Q,\sum_{Q'\in \hcQ_0,\,Q'\cap Q\neq\emptyset}\xi_{Q'}\big)$, where $\{\xi_{Q'}:Q'\in \hcQ_0\}$ are i.i.d. real random variables indexed by all the unit cubes of $\R^d$, and $\Phi:\R^2\to[\Lambda^{-1},\Lambda]$ is measurable. More generally, let $\{\omega_Q:Q\in \hcQ_0\}$ be a random field indexed by all the unit cubes of $\R^d$. Assume that its law is invariant under the isometries of the lattice $\Z^d$, and that it satisfies {\rm (A2)} with $\hcQ_0$ in place of $\hcQ_0(\hF)$. Then its restriction to $\hcQ_0(\hF)$ satisfies {\rm (A1)} and {\rm (A2)}.\qed
\end{remark}

There are two major difficulties that we need to overcome, compared with previous works on nested fractals \cite{KK,CHK,HM}. 

First, on finitely ramified fractals, the convergence of Dirichlet forms is usually proved (see, e.g., \cite{KK,CHK,HM}) through discrete Dirichlet forms  on the finite graphs that consist of the boundary vertices of cells. In contrast, generalized Sierpi\'nski carpets are  infinitely ramified fractals, whose cells meet along sets of positive dimension rather than at finitely many points, so this reduction to finite graphs is not available, and we need a different approach. Using the tightness of the processes, we first show that there is a subsequence along which the random forms converge in distribution, in a suitable sense. Then we use the mixing property {\rm (A2)} and the invariance  property  {\rm (A1)} to prove that the limit form is almost surely a constant multiple of the Dirichlet form of the Brownian motion on $\hF$. So the convergence in distribution can be strengthened to convergence in probability.

Second, our goal is to establish a quenched convergence theorem on generalized Sierpi\'nski carpets. Previously, only annealed convergence was proved in \cite{KK,CHK}, and only for finitely ramified fractals. So a new approach is needed. We first establish quenched convergence along a subsequence. Then we adapt the approach of our recent paper \cite{CaoChen1} to extend it to the convergence along the full sequence. A major difficulty is that we have to control the energies of harmonic functions in random environments.
 
\medskip 

We now briefly describe the structure of the paper.

Sections \ref{sec2} and \ref{sec3} are preliminary. In Section \ref{sec2}, we review the definition of the Brownian motion on a GSC, and we define the Brownian motion on an unbounded GSC. In Section \ref{sec3}, we review the properties of divergence forms on the approximation domains of unbounded GSCs, based on the stability theorem of heat kernel estimates \cite{BCM,BM}.

Section \ref{sec4} and Appendix \ref{secA} prepare the proof. In Section \ref{sec4}, we focus on Mosco convergence. In Subsection \ref{sec:4.1}, we show that each subsequence contains a further subsequence $(m_k)_{k\geq1}$ along which $\bar{\mcE}^{(\hF_{m_k})}$ is Mosco convergent. Here $(\bar{\mcE}^{(\hF_{m})},W^{1,2}(\hF_{m}))$ are rescaled versions of a strongly local Dirichlet form $(\bar{\mcE}^{(\hF_0)},W^{1,2}(\hF_0))$ on $L^2(\hF_0; \mu_0)$. In Subsection \ref{sec:4.2}, we show that the Mosco limits of the localized Dirichlet forms $\bar{\mcE}^{(F_{m_k,Q})}$ match the Mosco limit of $\bar{\mcE}^{(\hF_{m_k})}$. In Subsection \ref{sec:4.3}, we give a criterion for Mosco convergence in terms of effective conductances. In Appendix \ref{secA}, we consider a function on $\hF_m$ that is harmonic in a union of finitely many cells and equals $0$ or $1$ outside this region. We show that the energy of a small cell, and the energy near the boundary of the region, are small, uniformly in $m$. 

In Section \ref{sec5}, we prove a weak version of Theorem \ref{thm}. Along a subsequence, the rescaled Dirichlet forms are almost surely Mosco convergent to a constant multiple of the Dirichlet form of the Brownian motion on $\hF$. The proof uses the convergence in law of the random forms, which holds along a subsequence by compactness, and the properties of the limit forms.

We prove Theorem \ref{thm} in Section \ref{sec6} by a multi-scale argument on good and bad cubes.

\medskip

The results and techniques of \cite{CaoChen1} play an important role in this paper. We use the framework of convergence of functions on varying spaces \cite[Lemmas 2.10 and 2.11]{CaoChen1}, the Mosco convergence of the forms of the reflected Brownian motions \cite[Theorem 1.1]{CaoChen1}, and the fact that energy measures do not charge the boundaries of cells \cite[Corollary 4.9]{CaoChen1}. The multiscale argument of Section \ref{sec6} relies on the construction of harmonic functions with prescribed mean boundary values \cite[Corollary 5.13]{CaoChen1}, which is based on the trace theorems \cite[Theorems 4.2 and 4.3]{CaoChen1}, and on the uniform decay of energy measures near the boundaries of cells \cite[Theorem 6.2]{CaoChen1}.\medskip 

We close this introduction by fixing some notation. 

For $a, b\in \R$, $a\vee b:= \max\{a, b\}$, $a\wedge b:= \min \{a, b\}$ and $a^+:=a\vee 0$. 

\smallskip

In this paper, we focus on GSCs and their approximation domains, which are embedded in $\R^d$. We denote the Euclidean metric on $\R^d$ by $\rho$. We use the notation $x=(x_1,x_2,\cdots,x_d)$ to denote a point in $\R^d$. From time to time, we use the notation $tx$ to denote the point $tx=(tx_1,tx_2,\cdots,tx_d)$, where $t\in \R$ and $x=(x_1,x_2,\cdots,x_d)\in \R^d$. 

We also consider the general setting in which $(\mathcal{X},\rho)$ is a locally compact separable metric space. We use $\operatorname{int}(A)$ to denote the interior of $A\subset \mathcal{X}$ and $\bar A$ its closure. For two subsets $A_1,A_2\subset \mathcal{X}$,  we denote by  $\rho (A_1,A_2):=\inf_{x\in A_1,y\in A_2}\rho (x,y)$ the distance between them. We abbreviate $\rho(\{x\},A)$ to $\rho (x,A)$. For $A\subset \sX$, 
the (relatively) open ball in $A$ of radius $r$ centered at $x$ is $B_A(x,r)=\{y\in A:\rho (x,y)<r\}$. We omit $A$ when the underlying space is clear. 

For a measurable subset $A\subset \sX$,  we write $\mcB (A)$ for the space of real-valued measurable functions on $A$ with respect to the Borel $\sigma$-field of $(A,\rho)$. We write $C(A)=C(A,\rho)$ for the space of real-valued continuous functions on $A$, with the supremum norm $\|f\|_\infty:=\sup_{x\in A}|f(x)|$. The support of $f\in C(A)$ is the closure of $\{x\in A:f(x)\neq 0\}$. We denote by $C_c(A)$ the subspace of $C(A)$ of functions with compact support in $(A,\rho)$.

If $\mu$ is a Radon measure on $\mathcal{X}$, we denote by $\mu|_A$ the restriction of $\mu$ to $A$, that is, $\mu|_A(B)=\mu(B \cap A)$ for every Borel measurable $ B\subset \sX$. We can identify  $L^2(\sX;\mu|_A)$ with $L^2(A;\mu|_A)$, and abbreviate them to $L^2(A; \mu)$ from time to time.

\section{Brownian Motion and Dirichlet Form on $\hF$}\label{sec2}
In this section, we introduce the Brownian motion on $\hF$. It is based on the uniqueness of the Brownian motion (locally symmetric diffusion) on $F$, which was proved in \cite{BBKT}. We begin with some more notation. 

\medskip
 
  \noindent \textbf{\emph{Hausdorff measure on $\wh F$}}.  Denote by $\mu$ 
 the $d_f$-dimensional Hausdorff measure on $\wh {F}$, which is normalized so  that $\mu(F)=1$.

\smallskip 

\noindent \textbf{\emph{Cells}}. For each $n\in\Z$ and $Q\in\hcQ_n(\hF)$, we define $F_Q :=Q\cap \wh {F}$, and call $F_Q$ an $n$-cell of $\wh {F}$. For $\mathcal{A}\subset \hcQ_n(\hF)$, we define $F_{\mathcal{A}}:=\bigcup_{Q\in \mathcal{A}}F_Q$.\medskip

\smallskip

\noindent \textbf{\emph{Folding maps}}.  Let  $n\geq 0$ and $Q=\prod_{i=1}^d[(l_i-1 )L_F^{-n}, l_i L_F^{-n}]\in\hcQ_n(F)$.
  For $i=1,2,\cdots,d$,  define $\phi_Q^{(i)}:\mathbb{R}\to [(l_i-1 )L_F^{-n}, l_i L_F^{-n}]$ by 
\[
\phi_Q^{(i)}(t)=(l_i-1)L_F^{-n}+\min_{k\in \Z} \left| t-  (l_i-1+2 k ) L_F^{-n}  \right|.
\] 
The folding map $\phi_Q:F\to F_Q$ is
$$
\phi_Q(x) :=\left( \phi_Q^{(1)}(x_1),\phi_Q^{(2)}(x_2),\cdots,\phi_Q^{(d)}(x_d)\right)\quad\hbox{ for }
x=(x_1,x_2,\cdots,x_d)\in F.
$$

\smallskip

\noindent \textbf{\emph{Locally symmetric forms}}. 
Let $(\mcE^{(F)},\mcF^{(F)})$ be a strongly local regular Dirichlet form on $L^2(F; \mu)$. We say that $\mcE^{(F)}$ is locally symmetric if the following conditions hold.
\begin{enumerate}
\item[\rm (i)] If $Q\in \hcQ_n(F)$ for some $n\geq 0$, then $(f|_{F_Q})\circ \phi_Q\in \mcF^{(F)}$ for any $f\in \mcF^{(F)}$. 

\item[\rm (ii)]  Let $n\geq 0$, $Q_1,Q_2\,\in\,\hcQ_n(F)$ and let $\psi:Q_2\to Q_1$ be an isometry. Then for any $f\in \mcF^{(F)}$ and $g=f|_{F_{Q_1}}$, 
 $$
 g\circ \psi\circ \phi_{Q_2}\in \mcF^{(F)}  \quad \hbox{and} \quad  \mcE^{(F)}(g\circ \phi_{Q_1})=\mcE^{(F)}(g\circ \psi\circ \phi_{Q_2}).
 $$ 

\item[\rm (iii)] For all $n\geq 0$ and $f\in \mcF^{(F)}$,   $  \mcE^{(F)}(f)=  m_F^{-n}\sum_{Q\in \hcQ_n(F)}\mcE^{(F)}\big((f|_{F_Q})\circ \phi_Q\big)$.
\end{enumerate} 
Here for $f\in \mcF^{(F)}$, $ \mcE^{(F)}(f)$ is the abbreviation for $ \mcE^{(F)}(f, f)$.

\smallskip

\begin{remark}\label{remark21}
\rm	Let $H$ be a Hilbert space. Non-negative lower semicontinuous quadratic forms on $H$ with values in $[0,\infty]$ correspond one-to-one to closed non-negative definite symmetric bilinear forms on $H$; see \cite[Section 1(b)]{Mosco}. Let $\sE:H\to[0,\infty]$ be a non-negative lower semicontinuous quadratic form. Then a closed non-negative definite symmetric bilinear form $(\sE,\hbox{Dom}(\sE))$ is defined by the parallelogram law. We set $\hbox{Dom} (\sE)=\{f\in H:\sE(f)<\infty\}$ and
$$
\sE(f,g):=\frac{1}{4}\Big(\sE(f+g)-\sE(f-g)\Big) \quad \hbox{for }  f,g\in \hbox{Dom} (\sE).
$$
Conversely, given a closed non-negative definite symmetric bilinear form $(\sE,\hbox{Dom}(\sE))$, we define a non-negative lower semicontinuous quadratic form by 
$$
\sE(f):= \begin{cases} \sE(f,f) \quad &\hbox{if } f\in \hbox{Dom}(\sE), \cr
\infty   &\hbox{if  } f\in H\setminus \hbox{Dom}(\sE). 
\end{cases}
$$
Throughout the paper, we do not distinguish in notation between a non-negative symmetric closed bilinear form and its associated non-negative lower semicontinuous quadratic form. \qed
\end{remark}\smallskip

The following uniqueness theorem was established in \cite{BBKT}. 

\begin{theorem}[{\cite[Theorem 1.2]{BBKT}}]\label{thm22}
Let $F$ be a GSC in $\R^d$. Up to scalar multiples, there is a unique locally symmetric, non-zero, strongly local, regular Dirichlet form $(\mcE^{(F)},\mcF^{(F)})$ on $F$. 
\end{theorem}

\medskip

Let $\mcE^{(F_m)}$ be the rescaled form of the reflected Brownian motion on $F_m$; see Section \ref{sec3}. By \cite[Theorem 1.1]{CaoChen1} and Theorem \ref{thm22}, the forms $\mcE^{(F_m)}$ are Mosco convergent, as $m\to\infty$, to a locally symmetric, non-zero, strongly local, regular Dirichlet form on $L^2(F;\mu)$. In the sequel, we use  $(\mcE^{(F)},\mcF^{(F)})$ to denote this limit. Any other normalization of $\mcE^{(F)}$, for example by the mean exit time of the associated diffusion, is a constant multiple of this limit form. 

\medskip

\begin{remark}\label{remark23} \rm  With a slight abuse of notation, for $f\in \mcB (F)$ and $Q\in \hcQ_n(F),n\geq 0$, we abbreviate $f\circ (\Psi_Q|_F)$ to $f\circ \Psi_Q$; similarly, for $f\in \mcB (F_m),m\geq 0$ and $Q\in \hcQ_n(F),n\geq 0$, we abbreviate $f\circ (\Psi_Q|_{F_{(m-n)^+}})$ to $f\circ \Psi_Q$. \qed
\end{remark}

\noindent \textbf{\emph{Dirichlet forms on cells}}. For each $n\in \Z$ and $Q\in\hcQ_n(\hF)$, we define $(\mcE^{(F_Q)},\mcF^{(F_Q)})$ by
\begin{eqnarray*}
	&\mcF^{(F_Q)}= \left\{f\in L^2(F_Q;\mu):f\circ \Psi_Q\in \mcF^{(F)} \right\},\\
	&\mcE^{(F_Q)}(f,g)=L_F^{n(d_w-d_f)}\mcE^{(F)}(f\circ \Psi_Q,g\circ \Psi_Q)
	\quad\hbox{for } f,g\in \mcF^{(F_Q)}.
\end{eqnarray*}

\medskip

\begin{lemma}\label{lemma24}
	$(\mcE^{(F)},\mcF^{(F)})$ is self-similar: 
	\begin{equation}\label{eqn21}
		\mcF^{(F)}\cap C(F)=\left\{f\in C(F):\  f|_{F_Q}\in\mcF^{(F_Q)}\text{ for any } Q\in  \hcQ_1(F) \right\},
	\end{equation}
	and
	\begin{equation}\label{eqn22}
		\mcE^{(F)}(f)=\sum_{Q\in \hcQ_1(F)}\mcE^{(F_Q)}(f{|_{F_Q}})  \quad \text{for any } f\in\mcF^{(F)}.
	\end{equation}
\end{lemma}
\begin{proof}
	This is a consequence of the results of \cite{KZ} and \cite{BBKT}. See  also \cite[Theorem 4.1]{CQ2} and \cite[Lemma 3.2]{CaoChen1} for a discussion. 
\end{proof}

Next, we define the Dirichlet form on the unbounded GSC $\hF$.

\medskip

\noindent \textbf{\emph{The Dirichlet form on $\wh {F}$}}. Define 
\begin{eqnarray*}
 \mcF^{(\hF)}_c & :=& \Big\{f\in C_c(\wh {F}):  {f|_{F_Q}\in\mcF^{(F_Q)}\text{ for any } Q\in  \hcQ_0( \wh F)  } 
\hbox{ and } \sum_{Q\in\hcQ_0({\wh F} )}\mcE^{(F_Q)}(f)<\infty \Big\},\\
 \mcE^{(\wh {F})}(f) & :=& \sum_{Q\in\hcQ_0({\wh F})}\mcE^{(F_Q)}(f)\quad \text{ for }f\in \mcF^{(\hF)}_c.
\end{eqnarray*}

Let  $\mcF^{(\hF)}$ be the closure of $\mcF^{(\hF)}_c$ with respect to the norm ${\|\cdot\|_{\mcE_1^{(\hF)}}  }:=\sqrt{\mcE^{(\hF)}(\cdot)+\|\cdot\|^2_{L^2(\hF;\mu)}}$. For each $f\in \mcF^{(\hF)}$, we define $\mcE^{(\hF)}(f)=\lim\limits_{n\to\infty}\mcE^{(\hF)}(f_n)$, where $f_n\in \mcF^{(\hF)}_c$ for $n\geq 1$, the sequence $\{f_n;n\geq 1\}$ is Cauchy with respect to ${\|\cdot\|_{\mcE_1^{(\hF)}}  }$ norm and $f_n\to f$ strongly in $L^2(\hF; \mu)$. For each $f\in L^2(\hF;\mu)\setminus \mcF^{(\hF)}$, we let $\mcE^{(\hF)}(f)=\infty$. Then $\mcE^{(\hF)}$ is a non-negative lower semicontinuous quadratic form. 

\begin{remark}\rm
$\mcE^{(\wh {F})}$ is well-defined on $\mcF^{(\hF)}$. To see this, it suffices to show that $\mcE^{(\hF)}(f_n)\to 0$ if $\{f_n; n\geq 1\}$ is a Cauchy sequence in $\mcF^{(\hF)}_c$ equipped with ${\|\cdot\|_{\mcE_1^{(\hF)}}  }$ norm and $f_n\to 0$ strongly in $L^2(\hF;\mu)$. First, $\mcE^{(F_Q)}(f_n)\to 0$ as $n\to\infty$ for each $Q\in \hcQ_0(\hF)$, since $(\mcE^{(F_Q)},\mcF^{(F_Q)})$ is a Dirichlet form on $L^2(F_Q;\mu)$, $\{f_n|_{F_Q};n\geq 1\}$ is a Cauchy sequence in $\mcF^{(F_Q)}$ equipped with the norm 
${\|\cdot\|_{\mcE_1^{(F_Q)}}   }:=\sqrt{\mcE^{(F_Q)}(\cdot)+\|\cdot\|^2_{L^2(F_Q;\mu)}}$ and $f_n|_{F_Q}\to 0$ strongly in $L^2(F_Q;\mu)$. Moreover, $\big\{\{\sqrt{\mcE^{(F_Q)}(f_n)};Q\in \hcQ_0(\hF)\};n\geq 1\big\}$ is a Cauchy sequence in $l^2(\hcQ_0(\hF))$ equipped with the norm $\|a\|_{l^2(\hcQ_0(\hF))}=\sqrt{\sum_{Q\in \hcQ_0(\hF)}|a_Q|^2}$ for $a=\{a_Q;Q\in \hcQ_0(\hF)\}\in l^2(\hcQ_0(\hF))$.
This together with the previous observation yields   that  $\mcE^{(\hF)}(f_n)=\big\|\sqrt{\mcE^{(F_Q)}(f_n)}\big\|_{l^2(\hcQ_0(\hF))}^2\to 0$ as $n\to \infty$. 
\qed \end{remark} 

\smallskip

\noindent \textbf{\emph{Energy measure}}.
 Let $(\mcE,\mcF)$ be a strongly local regular Dirichlet form on $L^2(\mathcal{X};\mu)$. For $f\in L^\infty(\mathcal{X}; \mu)\cap \mcF$, we define the energy measure $\mu_{\< f\>}$ as the unique Radon measure on  $\mathcal{X}$ such that 
\begin{equation}\label{e:3.11}
	\int_{\mathcal{X}} g(x)\mu_{\< f\>}(dx)=\mcE(f,fg)-\frac12\mcE(f^2,g),\quad\  g\in C_c(\mathcal{X})\cap \mcF.
\end{equation} 
For general $f\in \mcF$, we define $\mu_{\< f\>}:=\lim_{n\to\infty}\mu_{\< f_n\>}$ with $f_n=(f\wedge n)\vee (-n)$; the limit exists by \cite{CF, FOT}. Our energy measure is $\frac12$ times that of \cite{FOT}, so that $\mu_{\< f\>}(\mathcal{X})=\mcE(f)$ for $f\in \mcF$.\smallskip

We write $(\mcE^{(*)},\mcF^{(*)})$, or $(\mcE^{(*)},W^{1,2}(*))$, for various Dirichlet forms, where $*$ denotes the underlying space. The energy measure of $f\in \mcF^{(*)}$ is denoted by $\mu^{(*)}_{\<f\>}$. For a form $(\bar{\mcE}^{(*)},\mcF^{(*)})$, we write $\bar{\mu}^{(*)}_{\<f\>}$ for the energy measure of $f$.\medskip

\begin{proposition}\label{prop26}
$(\mcE^{(\hF)},\mcF^{(\hF)})$ is a strongly local, regular, irreducible Dirichlet form on $L^2(\hF;\mu)$. In addition,
{it has a jointly continuous   heat kernel $p^{(\hF)}_t(x,y)$ with respect to $\mu$ on $\wh F$, which admits the following 
two-sided  sub-Gaussian estimates: }
\begin{equation}\label{e:2.3}
	\begin{aligned}
		& \frac{c_1}{t^{d_f/d_w}}\exp \left({-c_2 \left(\frac{\rho(x,y)^{d_w}  }{t}\right)^{{1}/{(d_w-1)}}} \right) \leq p^{(\hF)}_t(x,y)\\ 
		& \hskip 0.2truein \leq \frac{c_3}{t^{d_f/d_w}}\exp \left({-c_4 \left(\frac{\rho(x,y)^{d_w}  }{t}\right)^{{1}/{(d_w-1)}}} \right) 
		\quad \hbox{for }  (t, x, y) \in (0,\infty)\times \hF\times \hF.
	\end{aligned}
\end{equation} 
\end{proposition}

\begin{proof} As $\mcE^{(\hF)}(f)=\sum_{Q\in \hcQ_0(\hF)}\mcE^{(F_Q)}(f)$ for each $f\in \mcF^{(\hF)}$,   the Markov property and the strong locality follow from those of $(\mcE^{(F_Q)},\mcF^{(F_Q)})$, $Q\in \hcQ_0(\hF)$. The irreducibility will follow from \eqref{e:2.3}.  Next, we prove the regularity. First,  $\sF^{(\hF)} \cap C_c (\hF)$ is dense in $\sF^{(\hF)}$ with respect to the $\sE_1^{(\hF)}$-norm by definition. Second, $\sF^{(\hF)} \cap C_c (\hF)$ is dense in $C_c(\hF)$ with respect to the supremum norm. In fact, for each $f\in C_c(\hF)$, we can find $Q\in\bigcup_{n\in\mathbb Z}\hcQ_n(\hF)$ such that $\operatorname{supp}[f]\subset\operatorname{int}(F_Q)$, where $\operatorname{int}(F_Q)$ denotes the interior of $F_Q$ in $(\widehat F,\rho)$. By the regularity of $(\sE^{(F_Q)},\sF^{(F_Q)})$, there exists a sequence in $\sF^{(F_Q)}\cap C_c(\operatorname{int}(F_Q))$ converging uniformly to $f$. Extending these functions by zero outside $F_Q$, we obtain a sequence in $\sF_c^{(\hF)}$ converging uniformly to $f$.

It remains to prove \eqref{e:2.3}. 
By  \cite{GHL}, it suffices to show that the generalized capacity condition {(Gcap)} and Poincar\'e inequalities (PI)   are satisfied.

\medskip

\noindent{(Gcap)}: for each $x\in \hF$, $R,r\in (0,\infty)$ and $u\in \mcF^{(\hF)}\cap L^\infty(\hF; \mu)$, there is $f\in \mcF^{(\hF)}$ such that $0\leq f\leq 1$, $f|_{\hF\setminus B_{\hF}(x,R+r)}=0$, $f|_{U}=1$ for some neighborhood $U$ of $B_{\hF}(x,R)$, and \\
\[
\int_{A}u^2(x)\mu^{(\hF)}_{\<f\>}(dx)\leq c_1\int_{A}\mu^{(\hF)}_{\<u\>}(dx)+c_2r^{-d_w}\int_{A}u^2(x)\mu(dx),
\]
where $A=B_{\hF}(x,R+r)\setminus B_{\hF}(x,R)$ and the constants $c_1,c_2$ depend only on $\hF$.\smallskip

\noindent(PI): for each $x\in \hF$, $R\in (0,\infty)$ and $u\in \mcF^{(\hF)}$, we have 
\[
\int_{B_\hF(x,c_3R)} \Big(u(x)-\fint_{B_\hF(x,c_3R)}u(y)\mu(dy)\Big)^2 \mu(dx)\leq c_4R^{d_w}\int_{B_\hF(x,R)}\mu^{(\hF)}_{\<u\>}(dx)
\]
for some constants $c_3\in (0,1)$ and $c_4\in (0,\infty)$ that depend only on $\hF$. \medskip

By \cite[Theorem 1.2]{GHL} and the fact that $\mu$ is an Ahlfors-regular measure,  the heat kernel estimate \eqref{e:2.3} is equivalent to (Gcap)+(PI). The heat kernel is then jointly continuous: see {\rm (JC1)} in Section \ref{sec3}.

By \cite{BB4,BB5}, the heat kernel estimate \eqref{e:2.3} holds for $(\mcE^{(F)},\mcF^{(F)})$ and $(t,x,y)\in (0,1]\times F\times F$. Hence (Gcap) holds for $x\in F$ and $R,r>0$ such that $B_\hF(x,R+r)\subset F$, and (PI) holds for $x\in F$ and $R>0$ such that $B_{\hF}(x,R)\subset F$. Now let $x\in \hF$ and $R,r>0$. We choose $n\in \Z$ and $Q\in\hcQ_n(\hF)$ with $B_{\hF}(x,R+r)\subset F_Q$. Then (Gcap) holds for $x,R,r$ by self-similarity. In the same way, (PI) holds for each $x\in\hF$ and $R>0$. This finishes the proof.
\end{proof}

\noindent \emph{\textbf{Brownian motion on $\hF$}}. 
Let $\big((X^{(\wh {F})}_t)_{t\geq 0},\mathbb{P}^{(\wh {F})}_x\big)$ be the diffusion process on $\hF$ associated with $(\mcE^{(\hF)},\mcF^{(\hF)})$ on $L^2(\hF; \mu)$. By Proposition \ref{prop26}, the process is strongly Feller and the law $\mathbb{P}^{(\wh {F})}_x$ is determined for each $x\in \hF$.

\section{Energy Forms on Approximation Domains}\label{sec3}
In this section, we present some basic properties of energy forms on the approximation domains $F_n$ and $\wh {F}_n$. In this section and in the next one, all forms are deterministic. We first introduce some notation. \smallskip

\begin{definition} [Cells] \rm 
For $m\geq0$ and $Q\in\cup_{n=-\infty}^\infty\hcQ_n$, define $F_{m,Q}:=Q\cap\hF_m$. For $\mathcal{A}\subset\hcQ_n$, from time to time we write $F_{m,\mathcal{A}}:=\bigcup_{Q\in \mathcal{A}}F_{m,Q}$. We call $F_{m,Q}$ an \emph{$n$-cell} of $\hF_m$ if $Q\in \hcQ_n(\hF_m)$. 
\end{definition}

For each $m\geq 0$, we let $\mu_m$ be the multiple of the $d$-dimensional Lebesgue measure on $\hF_m$ such that $\mu_m(F_m)=1$, that is, $\mu_m(A)=m_F^{-m}\mu_0(L_F^mA)$ for Borel sets $A\subset\hF_m$. \medskip

Let $\big(\bar{\mcE}^{(\wh {F}_0)},W^{1,2}(\wh {F}_0)\big)$ be the Dirichlet form on $L^2(\wh {F}_0; \mu_0)$ defined by 
\begin{equation}\label{eqn31}
\bar{\mcE}^{(\wh {F}_0)}(f,g)=\frac12\int_{\wh {F}_0}a(x)\nabla f(x)\cdot\nabla g(x)\,\mu_0(dx)\quad\hbox{ for } f,g\in W^{1,2}(\wh {F}_0)
\end{equation}
for some real-valued measurable function $a$ on $\hF_0$ such that 
\begin{equation}\label{eqn32}
\Lambda^{-1}\leq a(x)\leq \Lambda\quad\hbox{for } x\in \wh {F}_0,
\end{equation}
where $\Lambda\geq1$ is a constant. For  $n\leq 0$ and $Q\in \hcQ_n(\hF)$, we define the restriction to the cell $F_{0,Q}$ by
\begin{equation}\label{eqn33}
\bar{\mcE}^{(F_{0,Q})}(f,g)=\frac12\int_{F_{0,Q}}a(x)\nabla f(x)\cdot\nabla g(x)\,\mu_0(dx)\quad\hbox{ for } f,g\in W^{1,2}(F_{0,Q}).
\end{equation}
We define the rescaled forms $\bar{\mcE}^{(\hF_m)}$ on $L^2(\hF_m; \mu_m)$ and $\bar{\mcE}^{(F_{m,Q})}$ on $L^2(F_{m,Q}; \mu_m)$ as follows. 
\begin{enumerate}
\item[\rm (i)] Let $\mathcal{R}:\R^d\to\R^d$ be the renormalization map, defined as $\mathcal{R}(x)=L_F^{-1}x$. For $m\geq0$, we write $\mathcal{R}^m$ for the $m$-fold composition of $\mathcal{R}$, that is, $\mathcal{R}^m(x)=L_F^{-m}x$.
	
\item[\rm (ii)] For each $m\geq 0$, we let 
\[
\bar{\mcE}^{(\hF_m)}(f,g)=L_F^{(d_w-d_f)m}\bar{\mcE}^{(\hF_0)}(f\circ \mathcal{R}^m,g\circ \mathcal{R}^m)\quad\hbox{ for } f,g\in W^{1,2}(\hF_m).
\]
For each $n\in \Z$, $m\geq n^+$ and $Q\in \hcQ_n(\hF_m)$, we let 
\[
\bar{\mcE}^{(F_{m,Q})}(f,g)=L_F^{(d_w-d_f)m}\bar{\mcE}^{(F_{0,Q'})}(f\circ \mathcal{R}^m,g\circ \mathcal{R}^m)\quad\hbox{ for } f,g\in W^{1,2}(F_{m,Q}),
\]
where $Q'\in\hcQ_{n-m}(\hF_0)$ is the cube with $Q=\mathcal{R}^m(Q')$.  
\end{enumerate}

Let $\big((\bar{X}^{(\wh {F}_m)}_t)_{t\geq 0},\bar{\mathbb{P}}^{(\wh {F}_m)}_x\big)$ be the diffusion process associated with the regular strongly local Dirichlet form 
$\big(\bar{\mcE}^{(\wh {F}_m)},W^{1,2}(\wh {F}_m)\big)$ on $L^2(\wh {F}_m; \mu_m)$. Let $\bar{p}^{(\wh {F}_m)}_t(x,y)$ be the transition density of the process with respect to $\mu_m$; it has a jointly continuous version by Theorem \ref{thm37}, and we always use this version.

Similarly, we let $\big((\bar{X}^{(F_{m,Q})}_t)_{t\geq 0},\bar{\mathbb{P}}^{(F_{m,Q})}_x\big)$ be the diffusion process associated with 
the regular strongly local Dirichlet form $\big(\bar{\mcE}^{(F_{m,Q})},W^{1,2}(F_{m,Q})\big)$ on $L^2(F_{m,Q}; \mu_m)$. Let $\bar{p}^{(F_{m,Q})}_t(x,y)$ be the transition density of the process with respect to $\mu_m$; it has a jointly continuous version by {\rm (JC3)} after Theorem \ref{thm33}, and we always use this version.

\begin{remark}\rm
	\begin{enumerate}
		\item[\rm (i)] When $Q=F_0$, we use the notation $\bar{\mcE}^{(F_m)}$ instead of $\bar{\mcE}^{(F_{m,F_0})}$. 
		
		\item[\rm (ii)] When $a\equiv1$ in \eqref{eqn31} and \eqref{eqn33}, we get the Dirichlet form of the reflected Brownian motion on $\hF_0$. As in \cite{CaoChen1}, we write $\mcE^{(\hF_m)},\mcE^{(F_{m,Q})},\mcE^{(F_m)}$ for these forms.  The notation for the associated processes and kernels, such as $X^{(\wh {F}_m)}_t,\mathbb{P}^{(\wh {F}_m)}_x,p^{(\wh {F}_m)}_t(x,y)$, is adjusted in the same way.  \qed
	\end{enumerate}
\end{remark}

\begin{remark}\label{remark3m}\rm
The constants in the estimates of this section, of Section \ref{sec4} and of Appendix \ref{secA} depend only on $F$ and $\Lambda$. So all the results of these sections remain true if, at each level $m$, the coefficient $a$ in \eqref{eqn31} and \eqref{eqn33} is replaced by a coefficient $a^{(m)}$ that satisfies \eqref{eqn32}. In this case, $\bar{X}^{(\hF_m)}_t=L_F^{-m}Y^{(m)}_{L_F^{d_wm}t}$, where $Y^{(m)}$ is the diffusion on $\hF_0$ associated with \eqref{eqn31} with coefficient $a^{(m)}$. We use this in Section \ref{sec5} for the coupled environments $\ro_k(\ro)$ of Definition \ref{def52}, which depend on $k$.\qed
\end{remark}

Next, we consider basic properties of the diffusion processes $\bar{X}^{(\hF_m)}$ and $\bar{X}^{(F_{m,Q})}$. For $m\geq 0$, we introduce the function 
\begin{equation}\label{eqn34}
	\psi_m(r):=
	\begin{cases}
		r^{d_w},&\text{ if }r\geq L_F^{-m},\\
		L_F^{(2-d_w)m}\,r^2,&\text{ if }0<r<L_F^{-m}.
	\end{cases}
\end{equation}
It will be used to estimate the mean time in which $\bar{X}^{(\hF_m)}$ escapes from $B_{\hF_m}(x,r)$ starting from $x\in \hF_m$. We may couple $\bar{X}^{(\hF_m)}$ and $\bar{X}^{(\hF_0)}$ so that $\bar{X}^{(\hF_m)}_t=L_F^{-m}\bar{X}^{(\hF_0)}_{L_F^{d_wm}t}$.
 Observe that  
\[
\psi_m(r)=L_F^{-d_wm}\psi_0(L_F^mr).
\]

The following heat kernel estimate of $X^{(\hF_0)}$ was obtained in \cite{BB5}.

\begin{theorem}[{\cite[Theorem 1.4]{BB5}}]\label{thm32}
The process $X^{(\hF_0)}$ has a jointly continuous transition density $p^{(\hF_0)}_t(x,y)$ with respect to $\mu_0$, which satisfies the two-sided estimates
 \[
\frac{c_1}{\mu_0(B(x,\psi_0^{-1}(t)))}e^{-c_2\phi_0(\rho(x,y),t)}
\leq p^{(\hF_0)}_t(x,y)\leq \frac{c_3}{\mu_0(B(x,\psi_0^{-1}(t)))}e^{-c_4\phi_0(\rho(x,y),t)}
\]
for each $t>0$ and $x,y\in \hF_0$, where $\phi_0:[0,\infty)\times (0,\infty)\to (0,\infty)$ is defined by
\[
\phi_0(r,t):=
\begin{cases}
	r^2/t,&\text{ if }t\leq r,\\
	(r^{d_w}/t)^{1/(d_w-1)},&\text{ if }t>r,
\end{cases}
\] 
and $c_1,c_2,c_3,c_4$ are constants depending only on $F$.
\end{theorem}

As a consequence of Theorem \ref{thm32} and the stability of heat kernel estimates \cite{BCM,BM,GHL}, the same heat kernel estimate holds for $\bar{X}^{(\hF_0)}$. 

\begin{theorem}\label{thm33}
The process $\big((\bar{X}^{(\hF_0)}_t)_{t\geq 0},\bar{\mathbb{P}}^{(\hF_0)}_x\big)$ has a jointly continuous transition density $\bar{p}^{(\hF_0)}_t(x,y)$ with respect to $\mu_0$, which satisfies the two-sided estimates
\[
\frac{c_1}{\mu_0(B(x,\psi_0^{-1}(t)))}e^{-c_2\phi_0(\rho(x,y),t)}
\leq \bar{p}^{(\hF_0)}_t(x,y)\leq \frac{c_3}{\mu_0(B(x,\psi_0^{-1}(t)))}e^{-c_4\phi_0(\rho(x,y),t)}
\]
for $t>0$ and $x,y\in \hF_0$, where $c_1$, $c_2$, $c_3$, $c_4$ depend only on $\Lambda$ and $F$.
\end{theorem}

We record the joint continuity of the transition densities that we use.
	\begin{enumerate}
		\item[\rm (JC1)] Let $(\mcE,\mcF)$ be a strongly local regular Dirichlet form on a metric measure space with a volume doubling measure, whose heat kernel satisfies two-sided estimates of the form of Theorem \ref{thm33} or of \eqref{e:2.3}. Then the parabolic Harnack inequality holds \cite{BGK,GHL}. By the parabolic Harnack inequality, the solutions of the heat equation are locally H\"older continuous in space and time, with estimates that depend only on the constants in the heat kernel estimates; see \cite{BGK}. Applied to $(s,y)\mapsto p_s(x,y)$, this shows that the heat kernel has a version that is jointly continuous, indeed locally H\"older continuous, in $(t,x,y)\in(0,\infty)\times\mathcal{X}\times\mathcal{X}$. This gives the joint continuity in Proposition \ref{prop26} and in Theorems \ref{thm32} and \ref{thm33}.
	
		\item[\rm (JC2)] By the scaling $\bar{X}^{(\hF_m)}_t=L_F^{-m}\bar{X}^{(\hF_0)}_{L_F^{d_wm}t}$ and $\mu_m(A)=m_F^{-m}\mu_0(L_F^mA)$, the transition density of $\bar{X}^{(\hF_m)}$ with respect to $\mu_m$ is 
\begin{equation}\label{e:3.5}	
		\bar{p}^{(\hF_m)}_t(x,y)=m_F^{\,m}\,\bar{p}^{(\hF_0)}_{L_F^{d_wm}t}(L_F^mx,L_F^my),
\end{equation}
 which is jointly continuous; here $\bar p^{(\hF_0)}$ is the kernel of Theorem \ref{thm33} for the coefficient $a(L_F^{-m}\,\cdot\,)$ on $\hF_0$, which satisfies \eqref{eqn32} with the same constant $\Lambda$.
	
		\item[\rm (JC3)] Let $n\in\Z$, $m\geq n^+$ and $Q\in\hcQ_n(\hF_m)$. As in the proof of Lemma \ref{lemma34}, by the symmetry of $F$ and since the coefficient $a$ in \eqref{eqn31}--\eqref{eqn33} is arbitrary, each ball $B_{F_{m,Q}}(x,r)$ with $x\in F_{m,Q}$ and $r\in(0,L_F^{-n}/2)$ is mapped by an isometry of $\R^d$ onto a ball $B_{\hF_m}(x',r)$ with $x'\in[0,L_F^{-n}/2]^d$, which is contained in the corner cell $[0,L_F^{-n}]^d$, and $\bar{X}^{(F_{m,Q})}$ is mapped up to the exit time from the ball onto a process $\bar{X}^{(\hF_m)}$ with a transported coefficient that satisfies \eqref{eqn32}. Hence the parabolic Harnack inequality holds for $\bar{X}^{(F_{m,Q})}$ on these balls, with constants that depend only on $\Lambda$ and $F$. The local argument of {\rm (JC1)} then shows that $\bar{p}^{(F_{m,Q})}_t(x,y)$ has a jointly continuous version.
		\item[\rm (JC4)] The same holds for the limit processes: by Proposition \ref{prop26}, Corollary \ref{coro:4.13} and the stability of heat kernel estimates \cite{BCM,BM,GHL}, the process $\bar X^{(\hF)}$ of Proposition \ref{prop:4.8} has a jointly continuous transition density with respect to $\mu$ that satisfies \eqref{e:2.3}, with constants that depend only on $\Lambda$ and $F$. In particular, it is a Feller process with the strong Feller property.
	\end{enumerate}
\medskip

We next present some consequences of the heat kernel estimates for the entry, hitting and exit times of the processes.

 \medskip
Let $\big((X_t)_{t\geq 0},\bP_x\big)$ be a Hunt process on a metric space $(\mathcal{X},\rho)$. For each $A\subset\mathcal{X}$, we define
\[
\sigma_A:=\inf\{t\geq 0:\, X_t\in A\},\quad \dot\sigma_A:=\inf\{t>0:\,X_t\in A\},
\]
and 
\[
\tau_A:=\inf\{t\geq 0:\,X_t\notin A\}.
\]
We also define the stopping time $\tau_r$ by 
\[
\tau_r:=\inf\{t\geq 0:\,\rho(X_t,X_0)\geq r\}. 
\]\vspace{0.0cm}

\begin{lemma}\label{lemma34}
There exists $C>0$ depending only on $\Lambda$ and $F$ such that 
\begin{equation}\label{eqn35}
C^{-1}\psi_m(r)\leq \bar{\bE}_x^{(\hF_m)}(\tau_r)\leq C\psi_m(r)\quad\hbox{ for }x\in \hF_m,\ r>0,
\end{equation}
holds for each $m\geq 0$, and 
\begin{equation}\label{eqn36}
C^{-1}\psi_m(r)\leq \bar{\bE}_x^{(F_{m,Q})}(\tau_r)\leq C\psi_m(r)\quad\hbox{ for }x\in F_{m,Q},r\in (0,L_F^{-n}/2) 
\end{equation}
holds for each $n\in \Z$, $m\geq n^+$ and $Q\in\hcQ_n(\hF_m)$.
\end{lemma}
\begin{proof}
 The two-sided heat kernel estimates for $\bar{X}^{(\hF_0)}$ from  Theorem \ref{thm33} yield the exit time estimates \eqref{eqn35}  for $m=0$; see \cite[Theorem 1.2]{GHL}. For general $m\geq 0$, \eqref{eqn35} holds since $\bar{X}^{(\hF_m)}_t=L_F^{-m}\bar{X}^{(\hF_0)}_{L_F^{d_wm}t}$. Finally, to show \eqref{eqn36}, by symmetry, since the coefficient $a$ in \eqref{eqn31}--\eqref{eqn33} is arbitrary, we only need to consider $Q=[0,L_F^{-n}]^d$ and $x\in F_{m,Q}\cap [0,L_F^{-n}/2]^d$. For such $x$ and $r$ we have $B_{\hF_m}(x,r)=B_{F_{m,Q}}(x,r)$. Hence $\bar{\bE}_x^{(F_{m,Q})}(\tau_r)=\bar{\bE}_x^{(\hF_m)}(\tau_r)$, and \eqref{eqn36} follows from \eqref{eqn35}.
\end{proof}\medskip

\begin{definition} \rm
Let $(\mcE,\mcF)$ be a regular Dirichlet form on $L^2(\mathcal{X};\mu)$. Let $f\in \mcF$ and let $U\subset \mathcal{X}$ be an open subset. We say that $f$ is {\it $\mcE$-harmonic in $U$}  if $\mcE(f,g)=0$ for every $g\in C_c(\mathcal{X})\cap \mcF$ whose support  is contained in $U$.
\end{definition}

We refer the reader to  \cite{Ch2} 
for the equivalence between the analytic and probabilistic notions of harmonicity.

\begin{lemma}[Uniform elliptic Harnack inequality (EHI)]\label{lemma35}
There is $C\in(1,\infty)$ depending only on $F$ and $\Lambda$ such that the following hold. If $m\geq 0$, $x\in \hF_m$, $r>0$ and $h\in W^{1,2}(\hF_m)$ is non-negative and $\bar{\mcE}^{(\hF_m)}$-harmonic in $B_{\hF_m}(x,r)$, then 
\[
h(y)\leq C\,  h(z)  \quad\hbox{for every }  y,z\in B_{\hF_m}(x,r/2).
\]
If $n\in\Z$, $m\geq n^+$, $Q\in\hcQ_n(\hF_m)$, $x\in F_{m,Q}$, $r>0$ and $h\in W^{1,2}(F_{m,Q})$ is non-negative and $\bar{\mcE}^{(F_{m,Q})}$-harmonic in  $B_{F_{m,Q}}(x,r)$, then 
\[
h(y)\leq C\,  h(z)  \quad\hbox{for every }  y,z\in B_{F_{m,Q}}(x,r/2).
\]
\end{lemma}
\begin{proof}
Two-sided sub-Gaussian heat kernel estimates imply (EHI); see \cite[Theorem 1.2]{GHL}. So the statement on $\wh {F}_0$ follows from Theorem \ref{thm33}. The other statements follow by the scaling and the symmetry argument of the proof of Lemma \ref{lemma34}.
\end{proof}

Next, we consider the resolvent operators. For $\lambda>0$ and $m\geq 0$, let 
$\bar{U}^{(\hF_m)}_\lambda$ be the $\lambda$-resolvent operator of $\big((\bar{X}^{(\hF_m)}_t)_{t\geq 0},\bar{\bP}^{(\hF_m)}_x\big)$; for $\lambda>0,m\geq 0,n\in \Z$ and $Q\in\hcQ_n(\hF_m)$, let $\bar{U}^{(F_{m,Q})}_\lambda$ be the $\lambda$-resolvent operator of $\big((\bar{X}^{(F_{m,Q})}_t)_{t\geq 0},\bar{\bP}^{(F_{m,Q})}_x\big)$. 

The equicontinuity of $U^{(F_m)}_\lambda f$, $m\geq 0$, $\|f\|_\infty\leq 1$, was proved in \cite[Section 3.1]{BBKT} by the uniform elliptic Harnack inequality and exit time estimates. The method works in our setting.

\begin{lemma}\label{lemma36}
Let $\lambda>0$. There exist $\alpha,C>0$ depending only on $F$, $\Lambda$ and $\lambda$ such that the following estimates hold. For each $m\geq 0$ and $f\in C_c(\hF_m)$ with $\|f\|_{\infty}\leq 1$, it holds that 
\[
|\bar{U}^{(\hF_m)}_\lambda f(x)-\bar{U}^{(\hF_m)}_\lambda f(y)|\leq C\,\rho^\alpha(x,y)\quad\hbox{ for }x,y\in \hF_m.
\]
For each $n\in \Z$, $m\geq n^+$, $Q\in \hcQ_n(\hF_m)$ and $f\in C_c(F_{m,Q})$ with $\|f\|_{\infty}\leq 1$, it holds that 
\[
|\bar{U}^{(F_{m,Q})}_\lambda f(x)-\bar{U}_\lambda^{(F_{m,Q})} f(y)|\leq C\,\rho^\alpha(x,y)\quad\hbox{ for }x,y\in F_{m,Q}.
\]
\end{lemma} 
\begin{proof}
We use the method of \cite{BB1}, and we prove the estimate on $\hF_m$ only. Since $\|\bar{U}^{(\hF_m)}_\lambda f\|_\infty\leq \lambda^{-1}$, it suffices to prove the estimates for $x,y\in \hF_m$ such that $\rho(x,y)<1$. Fix $x,y\in \hF_m$ such that $\rho(x,y)<1$, and write $r=\rho(x,y)$. Let $h\in \mcB (\hF_m)$ be defined by
\[
h(z):=\bar{\bE}^{(\hF_m)}_z[e^{-\lambda\tau_{B(x,\sqrt{r})}}\bar{U}^{(\hF_m)}_\lambda f(\bar{X}^{(\hF_m)}_{\tau_{B(x,\sqrt{r})}})]\quad\hbox{ for }z\in \hF_m.
\]
Then, $h$ is $\bar{\mcE}^{(\hF_m)}$-harmonic in $B_{\hF_m}(x,\sqrt{r})$ and $\|h\|_\infty\leq \|\bar{U}^{(\hF_m)}_\lambda f\|_\infty\leq\lambda^{-1}$, so by (EHI) (Lemma \ref{lemma35})
\begin{equation}\label{eqn37}
	|h(x)-h(y)|\leq C_1\,(\frac{r}{\sqrt{r}})^\beta\, \|h\|_\infty\leq C_1\lambda^{-1}\, r^{\beta/2}
\end{equation}
for some $C_1>0,\beta>0$ depending only on $F$ and $\Lambda$. Moreover, by using Lemma \ref{lemma34},
\begin{align*}
|\bar{U}^{(\hF_m)}_\lambda f(z)-h(z)|&=|\bar{\bE}^{(\hF_m)}_z[\int_0^{\tau_{B(x,\sqrt{r})}}e^{-\lambda t}f(\bar{X}^{(\hF_m)}_t)dt]|\\&\leq \bar{\bE}^{(\hF_m)}_z[\tau_{B(x,\sqrt{r})}]
\leq \bar{\bE}^{(\hF_m)}_z[\tau_{B(z,2\sqrt{r})}]\leq C_2\psi_m(2\sqrt{r})\leq C_3r
\end{align*}
for $z\in B_{\hF_m}(x,\sqrt{r})$, where the constants $C_2,C_3$ only depend on $\Lambda$ and $F$. Hence, 
\begin{equation}\label{eqn38}
|\bar{U}^{(\hF_m)}_\lambda f(x)-h(x)|\leq C_3r\quad\hbox{ and }\quad |\bar{U}^{(\hF_m)}_\lambda f(y)-h(y)|\leq C_3r.
\end{equation}

Finally, the lemma follows by combining \eqref{eqn37} and \eqref{eqn38}. 
\end{proof}

The heat kernel estimates also hold for $\bar{X}^{(\hF_m)}$, $m\geq 0$, by Theorem \ref{thm33} and the scaling $\bar{X}^{(\hF_m)}_t=L_F^{-m}\bar{X}^{(\hF_0)}_{L_F^{d_wm}t}$; see {\rm (JC2)}.

\begin{theorem}\label{thm37}
For each $m\geq 0$, the transition density $\bar{p}^{(\hF_m)}_t(x,y)$ of $\bar X^{(\hF_m)}$ with respect to $\mu_m$ is jointly continuous, and the heat kernel estimate
\[
\frac{c_1}{\mu_m(B(x,\psi_m^{-1}(t)))}e^{-c_2\phi_m(\rho(x,y),t)}\leq \bar{p}^{(\hF_m)}_t(x,y)\leq\frac{c_3}{\mu_m(B(x,\psi_m^{-1}(t)))}e^{-c_4\phi_m(\rho(x,y),t)}
\]
holds for each $t>0$ and $x,y\in \hF_m$, with the constants $c_1$, $c_2$, $c_3$, $c_4$ of Theorem \ref{thm33}. Here, for each $r>0$ and $t>0$,
	\[
	\phi_m(r,t):=\phi_0(L_F^mr,L_F^{md_w}t)=
	\begin{cases}
		L_F^{(2-d_w)m}\,r^2/t,&\text{ if }L_F^{md_w}t\leq L_F^mr,\\
		(r^{d_w}/t)^{1/(d_w-1)},&\text{ if }L_F^{md_w}t> L_F^mr.
	\end{cases}
	\] 
\end{theorem}

We also let $\bar{P}_t^{(\hF_m)}$ denote the heat operator associated with $(\bar{\mcE}^{(\hF_m)},W^{1,2}(\hF_m))$, that is,
$$
\bar{P}_t^{(\hF_m)}g(x):=\int_{\hF_m}\bar{p}^{(\hF_m)}_t(x,y)g(y)\mu_m(dy)\quad\hbox{ for }g\in L^2(\hF_m;\mu_m)\hbox{ and }x\in \hF_m.
$$

\begin{lemma}\label{lemma38}
Denote  the  origin of $\R^d$ by ${\bf 0} :=(0,0,\cdots,0)\in \R^d$. 
\begin{enumerate}
\item[\rm (i)] $\lim\limits_{r\to\infty}\sup\limits_{m\geq 0}\sup\limits_{0<t\leq T}\|\bar{P}_t^{(\hF_m)}(f|_{\hF_m})\|_{L^2(\hF_m\setminus B({\bf 0},r);\mu_m)}=0$ for each $T>0$ and $f\in C_c(\R^d)$.
	
\item[\rm (ii)] $\lim\limits_{r\to\infty}\sup\limits_{m\geq 0}\|\bar{U}_\lambda^{(\hF_m)}(f|_{\hF_m})\|_{L^2(\hF_m\setminus B({\bf 0},r);\mu_m)}=0$ for each $\lambda>0$ and $f\in C_c(\R^d)$. 
\end{enumerate}
\end{lemma}
\begin{proof}
(i). Note that $\phi_m(r,t)\geq (r^{d_w}/t)^{1/(d_w-1)}$ and $\mu_m(B_{\hF_m}(x,r))\geq r^{d_f}\wedge C_1'r^d$ for each $t>0,r>0$ and $m\geq 0$, where $C_1'$ is a constant depending only on $F$. So, by Theorem \ref{thm37}, for each $t>0$, $m\geq 0$ and $x,y\in \hF_m$, we have
\[
\bar{p}^{(\hF_m)}_t(x,y)\leq \frac{c'_3}{t^{d_f/d_w}\wedge  t^{d/2}}\exp\big(-c_4(\frac{\rho(x,y)}{t^{1/{d_w}}})^{d_w/(d_w-1)}\big)
\]
for some $c'_3$ depending only on $F$ and the constant $c_3$ of Theorem \ref{thm37}. Next, for each $m\geq 0, y\in \hF_m,r>0,t>0$, we notice that $\|\bar{p}^{(\hF_m)}_t(\cdot,y)\|_{L^1(\hF_m;\mu_m)}=1$, so 
\[
\|\bar{p}^{(\hF_m)}_t(\cdot,y)\|_{L^2(\hF_m\setminus B(y,r);\mu_m)}\leq \sqrt{\frac{c_3'}{t^{d_f/d_w}\wedge t^{d/2}}\exp\big(-c_4(\frac{r}{t^{1/{d_w}}})^{d_w/(d_w-1)}\big)}.
\]
Let $t>0$, and let $r$ be so large that $\operatorname{supp}[f]\subset B({\bf 0},r/2)$, where $\operatorname{supp}[f]$ is the support of $f$. By the Minkowski inequality,
\begin{align*}
&\|\bar{P}_t^{(\hF_m)}(f|_{\hF_m})\|_{L^2(\hF_m\setminus B({\bf 0},r);\mu_m)}\\
\leq& \int_{\operatorname{supp}[f]\cap\hF_m}\|\bar{p}^{(\hF_m)}_t(\cdot,y)\|_{L^2(\hF_m\setminus B({\bf 0},r);\mu_m)}|f(y)|\mu_m(dy)\\
\leq& \int_{\operatorname{supp}[f]\cap \hF_m}\|\bar{p}^{(\hF_m)}_t(\cdot,y)\|_{L^2(\hF_m\setminus B(y,r/2);\mu_m)}|f(y)|\mu_m(dy)\\
\leq&\|f|_{\hF_m}\|_{L^1(\hF_m;\mu_m)}\cdot \sqrt{\frac{c_3'}{t^{d_f/d_w}\wedge t^{d/2}}\exp\big(-c_4(\frac{r/2}{t^{1/{d_w}}})^{d_w/(d_w-1)}\big)}.
\end{align*}
The last factor tends to $0$ as $r\to\infty$, uniformly in $t\in (0,T]$. So (i) follows, noticing that $\sup_{m\geq 0} \|f|_{\hF_m}\|_{L^1(\hF_m;\mu_m)}<\infty$ since $\mu_m$ converges weakly to $\mu$.

(ii) follows from (i). Indeed, $\bar{U}_\lambda^{(\hF_m)}=\int_0^\infty e^{-\lambda t}\bar{P}_t^{(\hF_m)}dt$ and $\bar{P}_t^{(\hF_m)}$ is a contraction on $L^2(\hF_m;\mu_m)$. Hence, for each $T>0$ and $r>0$,
\begin{align*}
\|\bar{U}_\lambda^{(\hF_m)}(f|_{\hF_m})\|_{L^2(\hF_m\setminus B({\bf 0},r);\mu_m)}\leq\ &\frac{1}{\lambda}\sup_{0<t\leq T}\|\bar{P}_t^{(\hF_m)}(f|_{\hF_m})\|_{L^2(\hF_m\setminus B({\bf 0},r);\mu_m)}\\
&+\frac{e^{-\lambda T}}{\lambda}\|f|_{\hF_m}\|_{L^2(\hF_m;\mu_m)},
\end{align*}
and $\sup_{m\geq 0}\|f|_{\hF_m}\|_{L^2(\hF_m;\mu_m)}<\infty$.
\end{proof}

\section{Mosco Convergence}\label{sec4}
In this section, we study the convergence of the Dirichlet forms $\bar{\mcE}^{(\hF_m)}$ on $W^{1,2}(\hF_m)$ and $\bar{\mcE}^{(F_{m,Q})}$ on $W^{1,2}(F_{m,Q})$. We divide the section into three parts.

In Subsection \ref{sec:4.1}, we will use the tightness of the diffusion processes $\bar{X}^{(\hF_m)}$ and $\bar{X}^{(F_{m,Q})}$ to show that each subsequence $(m_k)$ has a further subsequence $(m_{k(l)})$ along which $\bar{\mcE}^{(\hF_m)}$, or $\bar{\mcE}^{(F_{m,Q})}$, is Mosco convergent. In Subsection \ref{sec:4.2}, we will show that the Mosco convergence of $\bar{\mcE}^{(\hF_{m_k})}$ implies the Mosco convergence of $\bar{\mcE}^{(F_{m_k,Q})}$, and that the limits are compatible.
In Subsection \ref{sec:4.3}, we  will show that the convergence of the effective conductances between countably many pairs of sets implies the Mosco convergence of the forms.\medskip

Before the proofs, we recall from \cite{CaoChen1} some notions of convergence for functions, operators and symmetric quadratic forms that live on different $L^2$ spaces. They are adapted from \cite{KS}.  

\medskip

\noindent $\bullet$ \textbf{\emph{Setting for Definitions \ref{def41}--\ref{def44} and Lemmas \ref{lemma45}, \ref{lemma46}, \ref{lemma4+}}}.
\emph{Let $(\mathcal{X},\rho)$ be a locally compact separable metric space, and let $A_n$, $n\geq 1$, and $A$ be closed subsets of $(\mathcal{X},\rho)$ such that 
\[
\delta_H(A_n,A)<\infty \hbox{ for each } n\geq 1 \quad \hbox{and} \quad  \lim\limits_{n\to\infty}\delta_H(A_n,A)=0,
\]
where $\delta_{H}(B,B'):=\max \Big\{\sup\limits_{x\in B'}\rho(x,B),\sup\limits_{x\in B}\rho(x,B') \Big\}$ is the Hausdorff distance between $B,B'\subset \mathcal{X}$. Let $\mu$ be a Radon measure on $A$, and let $\mu_n$ be a Radon measure on $A_n$, $n\geq 1$. We regard them as measures on $\mathcal{X}$, and we assume that $\mu_n$ converges vaguely to $\mu$ as $n\to \infty$. That is, 
\[
\lim\limits_{n\to\infty}\int_{A_n}f(x)\mu_n(dx)=\int_A f(x)\mu(dx) \quad\hbox{for every }  f\in C_c(\mathcal{X}).
\]}

\begin{definition}\label{def41} \rm 
	Let $f_n\in \mcB (A_n),n\geq 1$ and $f\in \mcB (A)$. We say that $f_n\rightarrowtail f$ if and only if $\lim_{n\to \infty} f_n(x_n)= f(x)$ holds for any sequence $x_n\in A_n,n\geq 1$ and $x$ such that $x_n\to x$. 
\end{definition}

\begin{definition}\label{def42} \rm
Let $f_n\in L^2(A_n; \mu_n),n\geq 1$ and let $f\in L^2(A; \mu)$. 
\begin{enumerate}
	\item[\rm (i)] We say that $f_n\to f$ strongly in $L^2$ if and only if there is a sequence $g_j\in C_c(\mathcal{X}),j\geq 1$ such that $\lim\limits_{j\to\infty}\|g_j|_A-f\|_{L^2(A; \mu)}=0$ and
	\[
	\lim\limits_{j\to\infty}\limsup\limits_{n\to\infty}\|f_n-g_j|_{A_n}\|_{L^2(A_n; \mu_n)}=0.
	\]
	This is an equivalent form of the usual definition of strong convergence in $L^2$; see \cite[Definition 2.6, Lemma 2.7]{CaoChen1}. 
		
	\item[\rm (ii)]  We say that $f_n\to f$ weakly in $L^2$ if and only if
	\[
	\lim\limits_{n\to\infty}(f_n,g_n)_{L^2(A_n; \mu_n)}=(f,g)_{L^2(A; \mu)}
	\]
	for any strongly convergent sequence $g_n\in L^2(A_n; \mu_n),n\geq 1$ and its strong limit $g\in L^2(A; \mu)$.
\end{enumerate} 
\end{definition}

\begin{definition}\label{def43} \rm 
For $O_n:L^2(A_n; \mu_n)\to L^2(A_n; \mu_n),n\geq 1$ and $O:L^2(A; \mu)\to L^2(A; \mu)$, we say that $O_n$ converges strongly in $L^2$ to $O$ if $O_nf_n\to Of$ strongly in $L^2$ for any $f_n\in L^2(A_n; \mu_n),n\geq 1$ and $f\in L^2(A; \mu)$ such that $f_n\to f$ strongly in $L^2$.
\end{definition}

\begin{definition}[Mosco convergence]\label{def44} \rm 
 Let $\sE^{(n)}$, $n\geq 1$, be non-negative lower semicontinuous quadratic forms on $L^2(A_n; \mu_n)$ with values in $[0,\infty]$, and let $\sE$ be such a form on $L^2(A; \mu)$. By Remark \ref{remark21}, these are the same as closed non-negative definite symmetric bilinear forms, extended by $+\infty$ outside their domains. The domains need not be dense. In particular, every Dirichlet form is of this type. We say that $\sE^{(n)}$ is Mosco convergent to $\sE$ if and only if the following conditions hold.
		
\begin{enumerate}
	\item[\rm (M1)]  For any sequence $f_n\in L^2(A_n; \mu_n)$, $n\geq 1$,  that converges weakly in $L^2$ to $f\in L^2(A; \mu)$, we have 
	\[\liminf_{n\to\infty} \sE^{(n)}(f_n)\geq \sE(f).\]
			
	\item[\rm (M2)]  For each $f\in L^2(A; \mu)$, there exists a sequence $f_n\in L^2(A_n; \mu_n),n\geq 1$ such that $f_n\to f$ strongly in $L^2$ and
	\[\limsup_{n\to\infty} \sE^{(n)}(f_n)\leq \sE(f).\]
	\end{enumerate} 
\end{definition}

Finally, we prove two lemmas about strong convergence and the convergence `$\rightarrowtail$'.
\begin{lemma}\label{lemma45}
Let $f_n\in L^2(A_n;\mu_n),n\geq 1$, $f\in L^2(A;\mu)$ and $g\in C_c(\mathcal{X})$, and assume $f_n\to f$ strongly in $L^2$. Then $f_n\cdot (g|_{A_n})\to f\cdot (g|_A)$ strongly in $L^2$.
\end{lemma}
\begin{proof}
We can find $g_j\in C_c(\mathcal{X}),j\geq 1$ such that $g_j|_A\to f$ strongly in $L^2(A;\mu)$ and
\[
\lim\limits_{j\to\infty}\limsup_{n\to\infty}\|f_n-g_j|_{A_n}\|_{L^2(A_n;\mu_n)}=0.
\]
Then, $(g\cdot g_j)|_A=(g|_A)\cdot (g_j|_A)$ converges strongly to $(g|_A)\cdot f$ in $L^2(A;\mu)$ and 
\[
\begin{aligned}
	&\lim\limits_{j\to\infty}\limsup_{n\to\infty}\|f_n\cdot (g|_{A_n})-(g_j|_{A_n})\cdot (g|_{A_n})\|_{L^2(A_n; \mu_n)}\\
	\leq &\lim\limits_{j\to\infty}\limsup_{n\to\infty}\|f_n-g_j|_{A_n}\|_{L^2(A_n; \mu_n)}\cdot \|g\|_\infty=0.
\end{aligned}
\]
This shows $f_n\cdot (g|_{A_n})\to f\cdot (g|_A)$ strongly in $L^2$. 
\end{proof}

\begin{lemma}\label{lemma46}
Let $f_n\in C(A_n)\cap L^2(A_n;\mu_n),n\geq 1$ and $f\in C(A)$, $g\in C(A)\cap L^2(A;\mu)$. If $f_n\rightarrowtail f$ and $f_n\to g$ strongly in $L^2$, then $f=g$ everywhere.  
\end{lemma}
\begin{proof}
Let $B_j,j\geq 1$ be a sequence of compact subsets of $\mathcal{X}$ such that $\mathcal{X}=\bigcup_{j\geq 1}B_j$, which exists because $(\mathcal{X},\rho)$ is a locally compact separable metric space. For $j\geq 1$, we choose $u_j\in C_c(\mathcal{X})$ such that $u_j|_{B_j}=1$. Then, for each $j\geq 1$, we see that $f_n\cdot (u_j|_{A_n})\rightarrowtail f\cdot (u_j|_A)$, so $f_n\cdot(u_j|_{A_n})\to f\cdot (u_j|_A)$ strongly in $L^2$ by \cite[Lemma 2.11(b)]{CaoChen1}; we also see that $f_n\cdot (u_j|_{A_n})\to g\cdot (u_j|_A)$ strongly in $L^2$ by Lemma \ref{lemma45}. Combining the above observations,  for each $j\geq 1$, we see that $f\cdot (u_j|_A)=g\cdot (u_j|_A)$ in $L^2(A;\mu)$, and hence $f\cdot (u_j|_A)=g\cdot (u_j|_A)$ everywhere by continuity. Hence $f=g$ everywhere.
\end{proof}

\subsection{Tightness}\label{sec:4.1} 

\begin{lemma}\label{lemma:4.7}
Let $x_m\in\hF_m$, $m\geq1$, be a bounded sequence. Then the laws of $\bar{X}^{(\hF_m)}$ under $\bar{\bP}^{(\wh {F}_m)}_{x_m}$, $m\geq 1$, are tight in $D([0,\infty);\R^d)$ equipped with the Skorokhod topology.
\end{lemma}
\begin{proof}
The lemma follows from the Aldous criterion for tightness; see \cite[Theorem 16.10]{Bill}, and Lemma \ref{lemma34}. 
\end{proof}

\begin{proposition}\label{prop:4.8}
For each subsequence $(m_k)_{k\geq 1}$, there exist a further subsequence $(m_{k(l)})_{l\geq1}$, a strongly local regular Dirichlet form $(\bar{\mcE}^{(\hF)},\bar{\mcF}^{(\hF)})$ on $L^2(\hF;\mu)$ and a Feller process $((\bar{X}^{(\hF)}_t)_{t\geq 0},\bar{\bP}^{(\hF)}_x)$ such that the following hold.  
\begin{enumerate}
	\item[\rm (i)] $(\bar{\mcE}^{(\hF)},\bar{\mcF}^{(\hF)})$ is the Dirichlet form of $((\bar{X}^{(\hF)}_t)_{t\geq 0},\bar{\bP}^{(\hF)}_x)$.
	
	\item[\rm (ii)] $\bar{\mcE}^{(\hF_{m_{k(l)}})}$ is Mosco convergent to $\bar{\mcE}^{(\hF)}$ as $l\to\infty$.
	
	\item[\rm (iii)] $\bar{\bP}^{(\wh {F}_{m_{k(l)}})}_{x_{m_{k(l)}}}\big(\bar{X}^{(\wh {F}_{m_{k(l)}})}\in \bullet\big)$ converges weakly to $\bar{\bP}^{(\wh {F})}_{x}\big(\bar{X}^{(\wh {F})}\in \bullet\big)$ whenever $x_{m_{k(l)}}\in\hF_{m_{k(l)}}$, $x\in\hF$ and $x_{m_{k(l)}}\to x$ as $l\to\infty$. 
\end{enumerate}
\end{proposition}
\begin{proof}
We use the strategy of \cite{BB1} for the weak convergence of the processes and the convergence of resolvent operators. The Mosco convergence then follows from \cite[Theorem 2.4]{KS} and \cite[Proposition 2.15]{CaoChen1}. Throughout the proof, we fix a subsequence $(m_k)_{k\geq 1}$.\medskip

We first choose the further subsequence. For each $f\in C_c(\R^d)$ and $\lambda>0$, the functions $\bar{U}^{(\hF_{m_k})}_\lambda (f|_{\hF_{m_k}})$, $k\geq 1$, are equicontinuous by Lemma \ref{lemma36}, and $\|\bar{U}^{(\hF_{m_k})}_\lambda (f|_{\hF_{m_k}})\|_{\infty}\leq \lambda^{-1}\|f\|_{\infty}$. Hence, by \cite[Lemma 2.10 (a)]{CaoChen1}, we can find a further subsequence $m_{\bar k(l)}$ and $g\in C(\hF)$ such that $\bar{U}^{(\hF_{m_{\bar k(l)}})}_\lambda (f|_{\hF_{m_{\bar k(l)}}})\rightarrowtail g$ as $l\to\infty$. Let $\mathscr{C}$ be a countable dense subset of $C_c(\R^d)$. By a diagonal argument, there is a subsequence $m_{k(l)}$ with the following property. For each $f\in \mathscr{C}$ and $\lambda\in \mathbb{Q}_+$, there is $g\in C(\hF)$ such that $\bar{U}^{(\hF_{m_{k(l)}})}_\lambda (f|_{\hF_{m_{k(l)}}})\rightarrowtail g$ as $l\to\infty$. We write $\bar{U}^{(\hF)}_\lambda(f|_{\hF}):=g$. So, with our notation:
\[
\bar{U}^{(\hF_{m_{k(l)}})}_\lambda (f|_{\hF_{m_{k(l)}}})\rightarrowtail \bar{U}^{(\hF)}_\lambda(f|_{\hF})\ \hbox{ for }f\in\mathscr{C}, \lambda\in \mathbb{Q}_+.
\] 

Next, noticing that  $\|\bar{U}^{(\hF_m)}_\lambda(f|_{\hF_m})-\bar{U}^{(\hF_m)}_\lambda(\bar{f}|_{\hF_m})\|_\infty\leq \lambda^{-1}\|f-\bar{f}\|_\infty$ for each $m\geq 0,\lambda>0$ and $f,\bar{f}\in C_c(\R^d)$, we have that $\|\bar{U}^{(\hF)}_\lambda(f|_{\hF})-\bar{U}^{(\hF)}_\lambda(\bar{f}|_{\hF})\|_\infty\leq \lambda^{-1}\|f-\bar{f}\|_\infty$ for each $f,\bar{f}\in \mathscr{C}$ and $\lambda\in \mathbb{Q}_+$. Hence, by continuity, we can define $\bar{U}^{(\hF)}_\lambda(f|_{\hF})$ for each $f\in C_c(\R^d)$ such that $\|\bar{U}^{(\hF)}_\lambda(f|_{\hF})-\bar{U}^{(\hF)}_\lambda(f_j|_\hF)\|_\infty\to 0$ as $j\to\infty$ for each $f_j\in \mathscr{C},j\geq 1$ such that $f_j$ converges to $f$ uniformly. By the uniform convergence, we get 
\begin{equation}\label{e:4.1}
\bar{U}^{(\hF_{m_{k(l)}})}_\lambda (f|_{\hF_{m_{k(l)}}})\rightarrowtail \bar{U}^{(\hF)}_\lambda(f|_{\hF})\ \hbox{ for }f\in C_c(\R^d), \lambda\in \mathbb{Q}_+.
\end{equation}
By \eqref{e:4.1}, the map $C_c(\R^d)\ni f\mapsto\bar{U}^{(\hF)}_\lambda(f|_{\hF})\in C(\hF)$ is linear. 

For each $x\in \hF$, the functional $C_c(\R^d)\ni f\to \bar{U}^{(\hF)}_\lambda(f|_{\hF})(x)$ defines a Radon measure on $\R^d$, denoted by $\bar{U}^{(\hF)}_\lambda(x,dy)$ for convenience. For any $x_{m_{k(l)}}\in \hF_{m_{k(l)}},l\geq 1$ and $x\in \hF$ such that $x_{m_{k(l)}}\to x$ as $l\to\infty$, by \eqref{e:4.1}, we see the weak convergence of measures 
\begin{equation}\label{e:4.2}
\bar{u}^{(\hF_{m_{k(l)}})}_\lambda(x_{m_{k(l)}},y)\mu_{m_{k(l)}}(dy)\Rightarrow \bar{U}^{(\hF)}_\lambda(x,dy),
\end{equation}
where $\bar{u}^{(\hF_{m_{k(l)}})}_\lambda(x,y)=\int_0^\infty e^{-\lambda t}\bar{p}^{(\hF_{m_{k(l)}})}_t(x,y)dt$ is the integral kernel of the resolvent operator. In particular, \eqref{e:4.2} implies that $\bar{U}^{(\hF)}_\lambda(x,dy)$ is supported on $\hF$ for each $x\in \hF$. Hence the map $C_c(\R^d)\ni f\to \bar{U}^{(\hF)}_\lambda(f|_{\hF})\in C(\hF)$ determines a bounded operator $\bar{U}^{(\hF)}_\lambda:C_c(\hF)\to C(\hF)$ by $\bar{U}^{(\hF)}_\lambda g=\bar{U}^{(\hF)}_\lambda(f|_\hF)$ for each $g\in C_c(\hF)$, where $f\in C_c(\R^d)$ is any function with $f|_{\hF}=g$. 

We can also extend $\bar{U}^{(\hF)}_\lambda$ to a bounded operator on $L^2(\hF;\mu)$. It suffices to show that $\|\bar{U}^{(\hF)}_\lambda g\|_{L^2(\hF;\mu)}\leq \lambda^{-1}\|g\|_{L^2(\hF;\mu)}$ for each $g\in C_c(\hF)$ and $\lambda\in \mathbb{Q}_+$, which follows from the following facts:
\begin{enumerate}
	\item[\rm (F1)] $\|\bar{U}^{(\hF_m)}_\lambda(f|_{\hF_m})\|_{L^2(\hF_m;\mu_m)}\leq \lambda^{-1}\|f|_{\hF_m}\|_{L^2(\hF_m;\mu_m)}$ for each $m\geq 0,\lambda>0$ and $f\in C_c(\R^d)$.
	
	\item[\rm (F2)] $\bar{U}^{(\hF_{m_{k(l)}})}_\lambda (f|_{\hF_{m_{k(l)}}})\to \bar{U}^{(\hF)}_\lambda(f|_{\hF})$ strongly in $L^2$ for each $f\in C_c(\R^d),\lambda\in \mathbb{Q}_+$ by \eqref{e:4.1}, Lemma \ref{lemma38} and \cite[Lemma 2.11(b)]{CaoChen1}.
	
	\item[\rm (F3)] $f|_{\hF_m}\to f|_{\hF}$ strongly in $L^2$ for each $f\in C_c(\R^d)$ by \cite[Lemma 2.7]{CaoChen1}.
\end{enumerate}
In addition, (F1), (F2) and \cite[Proposition 2.15]{CaoChen1} together imply that 
\begin{equation}\label{e:4.3}
	\bar{U}^{(\hF_{m_{k(l)}})}_\lambda\hbox{ converges strongly to }\bar{U}^{(\hF)}_\lambda\hbox{ for each }\lambda\in \mathbb{Q}_+.
\end{equation}\smallskip

Next, we consider the convergence of processes.

Let $x_{m_{k(l)}}\in \hF_{m_{k(l)}}$, $l\geq 1$, and $x\in \hF$ with $x_{m_{k(l)}}\to x$. By Lemma \ref{lemma:4.7}, there is a further subsequence $(m_{k'(l)})$ along which the law of $\bar{X}^{(\wh {F}_{m_{k'(l)}})}$ under $\bar{\bP}^{(\hF_{m_{k'(l)}})}_{x_{m_{k'(l)}}}$ converges weakly in $D([0,\infty);\R^d)$. We temporarily denote the limit by the law $\bar{\bP}^{(\hF)}_x$ of a process $\bar{X}^{(\hF)}$. Since $\bar{X}^{(\wh {F}_{m_{k'(l)}})},l\geq 1$ have continuous sample paths, the convergence also takes place in $C([0,\infty);\R^d)$ equipped with the locally uniform topology. We define
\[
\bar{P}^{(\hF)}_t(x,dy):=\bar{\bP}^{(\hF)}_x(\bar{X}^{(\hF)}_t\in dy).
\]
Then, by the weak convergence of  $\bar{X}^{(\wh {F}_{m_{k'(l)}})}$ to $\bar{X}^{(\hF)}$ in $C([0,\infty))$ and by \eqref{e:4.2}, we can see that 
\[
\bar{U}^{(\hF)}_\lambda(x,dy)=\int_0^\infty e^{-\lambda t}\bar{P}^{(\hF)}_t(x,dy)dt.
\]
This identity uniquely characterizes the one-dimensional laws $\bar{P}^{(\hF)}_t(x,dy),t\geq 0$ as $\bar{X}^{(\hF)}$ has continuous sample paths. The argument applies to each such subsequence and each sequence $x_{m_{k'(l)}}\to x$. Hence, for each $x\in \hF$ and $t>0$, there is a probability distribution $\bar{P}_{t}^{(\hF)}(x,dy)$ such that
\begin{equation}\label{e:4.4}
	\bar{p}^{(\hF_{m_{k(l)}})}_t(x_{m_{k(l)}},y)\mu_{m_{k(l)}}(dy)\Rightarrow \bar{P}^{(\hF)}_t(x,dy)
\end{equation}
for each sequence $x_{m_{k(l)}}\in \hF_{m_{k(l)}}$, $l\geq 1$, with $x_{m_{k(l)}}\to x$ as $l\to\infty$. The processes $\bar{X}^{(\hF_{m_{k(l)}})}$ are Feller processes, and \eqref{e:4.4} implies that $\bar{P}^{(\hF_{m_{k(l)}})}_t(f|_{\hF_{m_{k(l)}}})\rightarrowtail \bar{P}^{(\hF)}_t(f|_\hF)$ for each $f\in C_c(\R^d)$. Hence $\bar{P}^{(\hF)}_t(x,dy)$ defines a bounded linear operator $C_c(\hF)\to C(\hF)$, which extends to a bounded operator on $L^2(\hF; \mu)$ by the same argument as for $\bar{U}_\lambda^{(\hF)}$. We record these observations as (F4) and (F5).
\begin{enumerate}
	\item[\rm (F4)] $\bar{P}_t^{(\hF)}\hbox{ maps } C_c(\hF)\hbox{ into } C(\hF)$.
	
	\item[\rm (F5)] $\bar{P}_t^{(\hF_{m_{k(l)}})}$ converges to $\bar{P}_t^{(\hF)}$ strongly in $L^2$ as $l\to\infty$.
\end{enumerate}

Now, we fix a subsequence $m_{k'(l)},l\geq 1$, $x_{m_{k'(l)}}\in \hF_{m_{k'(l)}},l\geq 1$ and $x\in \hF$ such that $x_{m_{k'(l)}}\to x$ and $\bar{X}^{(\wh {F}_{m_{k'(l)}})}$ with law $\bar{\bP}^{(\hF_{m_{k'(l)}})}_{x_{m_{k'(l)}}}$ converges weakly in $D([0,\infty))$ to some process $\bar{X}^{(\hF)}$ with law $\bar{\bP}^{(\hF)}_x$. For each $i\geq 1$, $f_1,f_2,\cdots,f_i\in C_c(\R^d)$ and $0<t_1<t_2<\cdots<t_i<\infty$, by the convergence of the finite dimensional distributions, we see that
\begin{equation}\label{e:4.5}
	\begin{aligned}
	&\bar{P}_{t_1}^{(\hF_{m_{k'(l)}})}\left(f_1|_{\hF_{m_{k'(l)}}}\cdot \bar{P}_{t_2-t_1}^{(\hF_{m_{k'(l)}})}\big(f_2|_{\hF_{m_{k'(l)}}}\cdots \bar{P}_{t_i-t_{i-1}}^{(\hF_{m_{k'(l)}})}(f_i|_{\hF_{m_{k'(l)}}})\big)\right)(x_{m_{k'(l)}})\\
	=&\bar{\bE}^{(\hF_{m_{k'(l)}})}_{x_{m_{k'(l)}}}[f_1(\bar{X}^{(\hF_{m_{k'(l)}})}_{t_1})\,f_2(\bar{X}^{(\hF_{m_{k'(l)}})}_{t_2})\,\cdots\,f_i(\bar{X}^{(\hF_{m_{k'(l)}})}_{t_i})]\\
	\to & \bar{\bE}^{(\hF)}_{x}[f_1(\bar{X}^{(\hF)}_{t_1})\,f_2(\bar{X}^{(\hF)}_{t_2})\,\cdots\,f_i(\bar{X}^{(\hF)}_{t_i})]\quad\hbox{ as }l\to\infty,
	\end{aligned}
\end{equation}
	for any $x_{m_{k'(l)}}\in \hF_{m_{k'(l)}},l\geq 1$ and $x\in \hF$ such that $x_{m_{k'(l)}}\to x$. 
On the other hand, combining (F5) and Lemma \ref{lemma45}, we also see that 
\begin{equation}\label{e:4.6}
\begin{aligned}
	&\bar{P}_{t_1}^{(\hF_{m_{k'(l)}})}\left((f_1|_{\hF_{m_{k'(l)}}})\cdot \bar{P}_{t_2-t_1}^{(\hF_{m_{k'(l)}})}\big(\cdots \bar{P}_{t_i-t_{i-1}}^{(\hF_{m_{k'(l)}})}(f_i|_{\hF_{m_{k'(l)}}})\big)\right)\\
\to &\bar{P}_{t_1}^{(\hF)}\left((f_1|_{\hF})\cdot \bar{P}_{t_2-t_1}^{(\hF)}\big(\cdots \bar{P}_{t_i-t_{i-1}}^{(\hF)}(f_i|_{\hF})\big)\right) \quad\hbox{ strongly in }L^2,
\end{aligned}
\end{equation}
and the limit is continuous by (F4). So we conclude by using Lemma \ref{lemma46} that 
\[
\bar{P}_{t_1}^{(\hF)}\left((f_1|_{\hF})\cdot \bar{P}_{t_2-t_1}^{(\hF)}\big(\cdots \bar{P}_{t_i-t_{i-1}}^{(\hF)}(f_i|_{\hF})\big)\right)(x)=\bar{\bE}^{(\hF)}_{x}[f_1(\bar{X}^{(\hF)}_{t_1})\,f_2(\bar{X}^{(\hF)}_{t_2})\,\cdots\,f_i(\bar{X}^{(\hF)}_{t_{i}})].
\]
This uniquely characterizes the finite dimensional distributions of $\bar{X}^{(\hF)}$ with law $\bar{\bP}^{(\hF)}_x$, and hence determines the law $\bar{\bP}^{(\hF)}_x$. The argument applies to each subsequence of $(m_{k(l)})$, each $x\in \hF$ and each sequence $x_{m_{k(l)}}\to x$. Hence there is a limit process $\big((\bar{X}^{(\hF)}_t)_{t\geq 0},\bar{\bP}^{(\wh {F})}_{x}\big)$ such that $\bar{\bP}^{(\wh {F}_{m_{k(l)}})}_{x_{m_{k(l)}}}\big(\bar{X}^{(\wh {F}_{m_{k(l)}})}\in \bullet\big)$ converges weakly to $\bar{\bP}^{(\wh {F})}_{x}\big(\bar{X}^{(\wh {F})}\in \bullet\big)$ whenever $x_{m_{k(l)}}\to x$. By the previous arguments, the process is Markovian and has continuous sample paths. By (F4), it is a Feller process. The operator $\bar{P}_t^{(\hF)}$ is self-adjoint on $L^2(\hF; \mu)$. Indeed,
\begin{align*}
(f,\bar{P}_t^{(\hF)}g)_{L^2(\hF; \mu)}&=\lim\limits_{l\to\infty}(f_l,\bar{P}_t^{(\hF_{m_{k(l)}})}g_l)_{L^2(\hF_{m_{k(l)}}; \mu_{m_{k(l)}})}\\
&=\lim\limits_{l\to\infty}(\bar{P}_t^{(\hF_{m_{k(l)}})}f_l,g_l)_{L^2(\hF_{m_{k(l)}}; \mu_{m_{k(l)}})}=(\bar{P}_t^{(\hF)}f,g)_{L^2(\hF; \mu)}
\end{align*} 
for each $f,g\in L^2(\hF; \mu)$, where we choose $f_l,g_l\in L^2(\hF_{m_{k(l)}}; \mu_{m_{k(l)}})$ such that $f_l\to f$ strongly in $L^2$ and $g_l\to g$ strongly in $L^2$. So $\bar{P}_t^{(\hF)}$, $t>0$, determine a strongly local regular Dirichlet form  $(\bar{\mcE}^{(\hF)},\bar{\mcF}^{(\hF)})$ on $L^2(\hF;\mu)$. Finally, Mosco convergence of $\bar{\mcE}^{(\hF_{m_{k(l)}})}$ to $\bar{\mcE}^{(\hF)}$ is a consequence of \eqref{e:4.3} and \cite[Theorem 2.4]{KS}. We will prove in Corollary \ref{coro:4.13} that $\Lambda^{-1}\mcE^{(\hF)}\leq \bar{\mcE}^{(\hF)}\leq \Lambda\mcE^{(\hF)}$, so that $\bar{\mcF}^{(\hF)}=\mcF^{(\hF)}$.
\end{proof}

The same proof applies on cells.

\begin{proposition}\label{prop:4.10}
Let $n\in \Z$ and $Q\in \hcQ_n(\hF)$. For each subsequence $(m_k)_{k\geq 1}$, there exist a further subsequence $(m_{k(l)})_{l\geq1}$ and a strongly local regular Dirichlet form $(\bar{\mcE}^{(F_Q)},\bar{\mcF}^{(F_Q)})$ on $L^2(F_Q; \mu)$ such that $\bar{\mcE}^{(F_{m_{k(l)},Q})}$ is Mosco convergent to $\bar{\mcE}^{(F_Q)}$. Moreover, $\bar{\mcF}^{(F_Q)}=\mcF^{(F_Q)}$ and $\Lambda^{-1}\mcE^{(F_Q)}\leq\bar{\mcE}^{(F_Q)}\leq \Lambda\mcE^{(F_Q)}$, and there is a Feller process associated with $(\bar{\mcE}^{(F_Q)},\mcF^{(F_Q)})$ whose law is defined for each starting point in $F_Q$.
\end{proposition}
\begin{proof}
The first claim is proved as Proposition \ref{prop:4.8}. By \cite[Theorem 1.1]{CaoChen1} and the self-similarity, $\mcE^{(F_{m,Q})}$ is Mosco convergent to $\mcE^{(F_Q)}$. Since $\Lambda^{-1}\mcE^{(F_{m,Q})}\leq\bar{\mcE}^{(F_{m,Q})}\leq \Lambda\mcE^{(F_{m,Q})}$, the Mosco limits satisfy the same inequalities. The last claim follows as in Proposition \ref{prop:4.8}.
\end{proof}

\subsection{Convergence of Forms on Cells}\label{sec:4.2}
The goal of this subsection is to improve Proposition \ref{prop:4.10}. Let $(m_k)_{k\geq 1}$ be a subsequence along which the convergence in Proposition \ref{prop:4.8} holds. We show that we then have the Mosco convergence of $\bar{\mcE}^{(F_{m_k,Q})}$ to some form $\bar{\mcE}^{(F_Q)}$, and $\bar{\mcE}^{(F_Q)}(f)=\bar{\mcE}^{(\hF)}(f)$ for $f\in C_c(\hF)$ with $\operatorname{supp}[f]\subset F_Q$. 

We use the following lemma, in the setting introduced at the beginning of Section \ref{sec4}.
\begin{lemma}\label{lemma4+}
Let $\mcE^{(n)}$, $n\geq1$, be densely defined non-negative lower semicontinuous quadratic forms on $L^2(A_n;\mu_n)$, and let $\mcE$ be a densely defined non-negative lower semicontinuous quadratic form on $L^2(A;\mu)$. 

Assume that each subsequence $(n_k)_{k\geq 1}$ has a further subsequence $(n_{k(l)})_{l\geq1}$ such that $\mcE^{(n_{k(l)})}$ is Mosco convergent to $\mcE$. Then $\mcE^{(n)}$ is Mosco convergent to $\mcE$. 
\end{lemma}
\begin{proof}
We first prove the following claim. Let $f_n\in L^2(A_n;\mu_n)$, $n\geq 1$, and $f\in L^2(A;\mu)$. Assume that each subsequence $(n_k)_{k\geq 1}$ has a further subsequence $(n_{k(l)})_{l\geq 1}$ with $f_{n_{k(l)}}\to f$ strongly in $L^2$. Then $f_n\to f$ strongly in $L^2$. We argue by contradiction, and we assume that $f_n$ does not converge strongly to $f$ in $L^2$. Then there is a sequence $g_i\in C_c(\mathcal{X}),i\geq 1$ such that $\big\|g_i|_{A}-f\big\|_{L^2(A;\mu)}\to0$ as $i\to\infty$ and $\lim\limits_{i\to\infty}\limsup\limits_{n\to\infty}\big\|f_n-g_i|_{A_n}\big\|_{L^2(A_n;\mu_n)}>0$, and we denote the positive limit by $C_1$. We can find a large $j$ and a subsequence  $f_{n_k},k\geq 1$ so that $\|g_j|_A-f\|_{L^2(A;\mu)}\leq\frac{C_1}{4}$ and  $\lim\limits_{k\to\infty}\|f_{n_k}-g_j|_{A_{n_k}}\|_{L^2(A_{n_k};\mu_{n_k})}\geq \frac{3C_1}{4}$, which implies that
	\[
	\begin{aligned}
	&\limsup_{k\to\infty}\|f_{n_k}-g'|_{A_{n_k}}\|_{L^2(A_{n_k};\mu_{n_k})}\\\geq& \limsup_{k\to\infty}\|f_{n_k}-g_j|_{A_{n_k}}\|_{L^2(A_{n_k};\mu_{n_k})}-\lim_{k\to\infty}\|(g'-g_j)|_{A_{n_k}}\|_{L^2(A_{n_k};\mu_{n_k})}\\
	\geq &\frac{3C_1}{4}-\|(g'-g_j)|_{A}\|_{L^2(A;\mu)}\\
	\geq &\frac{C_1}{2}-\|g'|_{A}-f\|_{L^2(A;\mu)}
	\end{aligned}
	\]
	for each $g'\in C_c(\mathcal{X})$. Then, we can see that any subsequence of $f_{n_k}$ does not converge to $f$ strongly in $L^2$, since $\liminf\limits_{i\to\infty}\limsup\limits_{k\to\infty}\|f_{n_k}-g'_i|_{A_{n_k}}\|_{L^2(A_{n_k};\mu_{n_k})}\geq\frac{C_1}{2}$ for any sequence $g_i'\in C_c(\mathcal{X}),i\geq 1$ such that $\big\|g_i'|_{A}-f\big\|_{L^2(A;\mu)}\to0$ as $i\to\infty$. This contradicts the assumption.
	
	Let $U^{(n)}_\lambda$ and $U_\lambda$ be the $\lambda$-resolvent operators of $\mcE^{(n)}$ and $\mcE$. Next, $U^{(n)}_\lambda$ converges strongly in $L^2$ to $U_\lambda$ if each subsequence $(n_k)_{k\geq 1}$ has a further subsequence $(n_{k(l)})_{l\geq1}$ along which $U^{(n_{k(l)})}_\lambda$ converges strongly in $L^2$ to $U_\lambda$. Indeed, let $g_n\to g$ strongly in $L^2$. Each subsequence has a further subsequence $(n_{k(l)})$ with $U_\lambda^{(n_{k(l)})}g_{n_{k(l)}}\to U_\lambda g$ strongly in $L^2$. By the claim, $U_\lambda^{(n)}g_n\to U_\lambda g$ strongly in $L^2$.
	 
	Finally, the lemma follows from \cite[Theorem 2.4]{KS}, which states that the Mosco convergence of the forms is equivalent to the strong convergence in $L^2$ of the resolvent operators.
\end{proof}

\begin{proposition}\label{prop:4.12}
Let $(m_k)_{k\geq 1}$ be a subsequence such that $\bar{\mcE}^{(\hF_{m_k})}$ is Mosco convergent to $\bar{\mcE}^{(\hF)}$ for some strongly local regular Dirichlet form $(\bar{\mcE}^{(\hF)},\bar{\mcF}^{(\hF)})$ as in Proposition \ref{prop:4.8}. 

Then, for each $n\in\Z$ and $Q\in\hcQ_n(\hF)$, $\bar{\mcE}^{(F_{m_k,Q})}$ is Mosco convergent to a strongly local regular Dirichlet form $(\bar{\mcE}^{(F_Q)},\mcF^{(F_Q)})$ as in Proposition \ref{prop:4.10}. In addition, 
\begin{equation}\label{e:4.7}
	\bar{\mcE}^{(F_Q)}(f)=\bar{\mcE}^{(\hF)}(f)\ \hbox{ for } f\in C_c(\hF)\hbox{ such that }\operatorname{supp}[f]\subset F_Q.
\end{equation}
\end{proposition}

\begin{proof}
We write $\partial_oF_Q:=F_Q\cap \partial Q$.

(i) (Uniqueness) We first show that there is at most one strongly local regular Dirichlet form $(\bar{\mcE}^{(F_Q)},\mcF^{(F_Q)})$ on $L^2(F_Q; \mu)$ such that $\Lambda^{-1}\mcE^{(F_Q)}\leq \bar{\mcE}^{(F_Q)}\leq \Lambda\mcE^{(F_Q)}$ and \eqref{e:4.7} holds. Let $g\in C(F_Q)\cap\mcF^{(F_Q)}$, let $A$ be a compact subset of $F_Q\setminus \partial_oF_Q$, and let $u\in C_c(\hF)\cap \bar{\mcF}^{(\hF)}$ such that $\operatorname{supp}[u]\subset F_Q$ and $u=1$ on a neighborhood of $A$, so $u|_{F_Q}\in \mcF^{(F_Q)}$ as well by \eqref{e:4.7}. Then, we can check that 
\begin{equation}\label{e:4.8}
	\bar{\mu}^{(F_Q)}_{\<g\>}(A)=\bar{\mu}^{(F_Q)}_{\<ug\>}(A)=\bar{\mu}^{(\hF)}_{\<ug\>}(A),
\end{equation}
 where we view $ug$ as the function in $C_c(\hF)$ that equals $u(x)g(x)$ on $F_Q$ and $0$ outside $F_Q$. By \eqref{e:4.7}, $\bar{\mcE}^{(\hF)}(ug)=\bar{\mcE}^{(F_Q)}(ug)<\infty$, so $ug\in \bar{\mcF}^{(\hF)}$. The last equality in \eqref{e:4.8} holds because
\[
\begin{aligned}
	\bar{\mu}^{(F_Q)}_{\<ug\>}(A)&=\lim\limits_{j\to\infty}\Big(\bar{\mcE}^{(F_Q)}(ug,ug\,v_j)-\frac12\bar{\mcE}^{(F_Q)}\big((ug)^2,v_j\big)\Big)\\
	&=\lim\limits_{j\to\infty}\Big(\bar{\mcE}^{(\hF)}(ug,ug\,v_j)-\frac12\bar{\mcE}^{(\hF)}\big((ug)^2,v_j\big)\Big)=\bar{\mu}^{(\hF)}_{\<ug\>}(A)
\end{aligned}
\]
where we choose $v_j\in C_c(\hF)\cap\bar{\mcF}^{(\hF)}$, $j\geq 1$, with support in a neighborhood of $A$ on which $u=1$, such that $0\leq v_j\leq 1$ and $v_j$ converges to the indicator function $1_A$ pointwise. By \eqref{e:4.7}, $v_j\in\mcF^{(F_Q)}$ as well. Since $A$ can be an arbitrary compact subset of $F_Q\setminus \partial_oF_Q$, we see that $\bar{\mu}^{(F_Q)}_{\<g\>}(F_Q\setminus \partial_oF_Q)$ is uniquely determined by \eqref{e:4.7}. Finally, by \cite[Corollary 4.9]{CaoChen1}, Lemma \ref{lemmaA4} and the fact that $\bar{\mcE}^{(F_Q)}\leq \Lambda\mcE^{(F_Q)}$, we see that $\bar{\mu}^{(F_Q)}_{\<g\>}(\partial_oF_Q)=0$, hence $\bar{\mcE}^{(F_Q)}(g)=\bar{\mu}^{(F_Q)}_{\<g\>}(F_Q)$ is uniquely determined by \eqref{e:4.7}. Now, we see that \eqref{e:4.7} uniquely determines $\bar{\mcE}^{(F_Q)}|_{\mcF^{(F_Q)}\cap C(F_Q)}$, so it uniquely determines $\bar{\mcE}^{(F_Q)}$ by the regularity. \medskip

(ii) (Existence) By Proposition \ref{prop:4.10}, each subsequence of $(m_k)_{k\geq 1}$ has a further subsequence along which $\bar{\mcE}^{(F_{m_k,Q})}$ is Mosco convergent to a strongly local regular Dirichlet form $(\bar{\mcE}^{(F_Q)},\mcF^{(F_Q)})$ with $\Lambda^{-1}\mcE^{(F_Q)}\leq \bar{\mcE}^{(F_Q)}\leq \Lambda\mcE^{(F_Q)}$. We show that every such limit satisfies \eqref{e:4.7}. By the uniqueness, all these limits coincide, and Lemma \ref{lemma4+} gives the Mosco convergence of the full sequence. To prove \eqref{e:4.7}, we may assume, after passing to a subsequence, that $\bar{\mcE}^{(F_{m_k,Q})}$ is Mosco convergent to $\bar{\mcE}^{(F_Q)}$. We fix $f\in C_c(\hF)$ such that $\operatorname{supp}[f]\subset F_Q$. Since $\bar{\mcE}^{(\hF_{m_k})}$ is Mosco convergent to $\bar{\mcE}^{(\hF)}$, we can find $f_{m_k}\in L^2(\hF_{m_k};\mu_{m_k})$ such that $f_{m_k}\to f$ strongly in $L^2$ and $\lim_{k\to\infty}\bar{\mcE}^{(\hF_{m_k})}(f_{m_k})=\bar{\mcE}^{(\hF)}(f)$. We can in addition assume that $\|f_{m_k}\|_\infty\leq\|f\|_\infty$ by replacing $f_{m_k}$ with $\big(f_{m_k}\vee (-\|f\|_\infty)\big)\wedge \|f\|_\infty$. Fix $i\geq 1$. By Lemma \ref{lemma36}, the functions $i\,\bar{U}_i^{(\hF_{m_k})}f_{m_k}$, $k\geq 1$, are uniformly bounded and equicontinuous; see \cite[Lemma 2.10]{CaoChen1} for these notions. They converge strongly in $L^2$ to $i\,\bar{U}_i^{(\hF)}f$. We conclude that $i\,\bar{U}_i^{(\hF_{m_k})}f_{m_k}\rightarrowtail i\,\bar{U}_i^{(\hF)}f$ by \cite[Lemma 2.10(a),(b) and Lemma 2.11(b)]{CaoChen1}. Then, by \cite[Lemma 2.11(a)]{CaoChen1}, we can find $i(k)\in \N,k\geq 1$ such that 
\[
g_{m_k}^*:=i(k)\,\bar{U}_{i(k)}^{(\hF_{m_k})}f_{m_k}\rightarrowtail f.
\]
In addition, $\limsup_{k\to\infty}\bar{\mcE}^{(\hF_{m_k})}(g_{m_k}^*)\leq \bar{\mcE}^{(\hF)}(f)$ since $\bar{\mcE}^{(\hF_{m_k})}(g_{m_k}^*)\leq \bar{\mcE}^{(\hF_{m_k})}(f_{m_k})$ for $k\geq 1$. Finally, by \cite[Lemma 2.10(b)]{CaoChen1}, we can find $\varepsilon_k\in \R_+,k\geq 1$ such that $\varepsilon_k\to 0$ and 
\[
g_{m_k}\in C_c(\hF_{m_k}),\ \hbox{ where }g_{m_k}(x):=
\begin{cases}g_{m_k}^*(x)-\varepsilon_k&\hbox{ if }g_{m_k}^*(x)>{\varepsilon_k}\hbox{ and }x\in F_{m_k,Q},\\
	0,&\hbox{ if }|g_{m_k}^*(x)|\leq{\varepsilon_k}\text{ or }x\in \hF_{m_k}\setminus F_{m_k,Q},\\
	g_{m_k}^*(x)+\varepsilon_k&\hbox{ if }g_{m_k}^*(x)<-{\varepsilon_k}\text{ and }x\in F_{m_k,Q}.
\end{cases}
\]
Then $g_{m_k}\rightarrowtail f$, so $g_{m_k}\to f$ strongly in $L^2$ by \cite[Lemma 2.11(b)]{CaoChen1}. By the Markov property and the strong locality, $\limsup_{k\to\infty}\bar{\mcE}^{(\hF_{m_k})}(g_{m_k})\leq\limsup_{k\to\infty}\bar{\mcE}^{(\hF_{m_k})}(g_{m_k}^*)\leq \bar{\mcE}^{(\hF)}(f)$. So by Mosco convergence
\[
\bar{\mcE}^{(F_Q)}(f)\leq\limsup_{k\to\infty}\bar{\mcE}^{(F_{m_k,Q})}(g_{m_k})=\limsup_{k\to\infty}\bar{\mcE}^{(\hF_{m_k})}(g_{m_k})\leq \bar{\mcE}^{(\hF)}(f).
\]
The reverse inequality follows by the same argument, with the roles of $\bar{\mcE}^{(\hF_{m_k})}$ and $\bar{\mcE}^{(F_{m_k,Q})}$ exchanged:
\[
\bar{\mcE}^{(\hF)}(f)\leq \bar{\mcE}^{(F_Q)}(f).
\]
Hence \eqref{e:4.7} holds.
\end{proof}

We next present two corollaries of Proposition \ref{prop:4.12}.

\begin{corollary}\label{coro:4.13}
$\mcE^{(\hF_m)}$ is Mosco convergent to $\mcE^{(\hF)}$. Hence, in Proposition \ref{prop:4.8}, we have $\bar{\mcF}^{(\hF)}=\mcF^{(\hF)}$ and $\Lambda^{-1}\mcE^{(\hF)}\leq \bar{\mcE}^{(\hF)}\leq \Lambda\mcE^{(\hF)}$.
\end{corollary}
\begin{proof}
By Proposition \ref{prop:4.8} with $a\equiv1$, each subsequence has a further subsequence $(m_k)$ along which $\mcE^{(\hF_{m_k})}$ is Mosco convergent to some limit $\bar{\mcE}^{(\hF)}$. 
	
By \cite[Theorem 1.1]{CaoChen1} and self-similarity, we know that $\mcE^{(F_{m,Q})}$ is Mosco convergent to $\mcE^{(F_Q)}$ for any $Q\in \hcQ_n(\hF),n\in \Z$. Let $f\in C_c(\hF)$. Then there are $n\in\Z$ and $Q\in \hcQ_n(\hF)$ such that $\operatorname{supp}[f]\subset F_Q$, so by Proposition \ref{prop:4.12}, 
\[
\bar{\mcE}^{(\hF)}(f)=\mcE^{(F_Q)}(f)=\mcE^{(\hF)}(f).
\]
Hence, $\bar{\mcF}^{(\hF)}\cap C_c(\hF)=\mcF^{(\hF)}\cap C_c(\hF)$ and $\bar{\mcE}^{(\hF)}|_{\mcF^{(\hF)}\cap C_c(\hF)}=\mcE^{(\hF)}|_{\mcF^{(\hF)}\cap C_c(\hF)}$. By the regularity of $(\bar{\mcE}^{(\hF)},\bar{\mcF}^{(\hF)})$, we see that $\bar{\mcE}^{(\hF)}=\mcE^{(\hF)}$. The first claim follows by Lemma \ref{lemma4+}. The comparison $\Lambda^{-1}\mcE^{(\hF_m)}\leq\bar{\mcE}^{(\hF_m)}\leq \Lambda\mcE^{(\hF_m)}$ passes to the Mosco limits, and this gives the second claim.
\end{proof}

\begin{corollary}\label{coro415}
Assume that $\bar{\mcE}^{(\wh {F}_{m_k})}$ is Mosco convergent to $\bar{\mcE}^{(\wh {F})}$. By Proposition \ref{prop:4.12}, for any $n\in \mathbb{Z}$ and $Q\in \hcQ_n(\hF)$, $\bar{\mcE}^{(F_{m_k,Q})}$ is Mosco convergent to $\bar{\mcE}^{(F_Q)}$, which is determined by \eqref{e:4.7}. Then the following hold.
\begin{enumerate}
	\item[\rm (i)] For each $f\in \mcF^{(\hF)}$, $n\in \Z$ and $\mathcal{A}\subset \hcQ_n(\hF)$,
	\[
	\bar{\mu}^{(\hF)}_{\<f\>}(F_{\mathcal{A}})=\sum_{Q\in \mathcal{A}}\bar{\mu}^{(\hF)}_{\<f\>}(F_Q)=\sum_{Q\in \mathcal{A}}\bar{\mcE}^{(F_Q)}(f).
	\]
	
	\item[\rm (ii)] For each $n\in \Z$, $Q^*\in \hcQ_n(\hF)$, $m\geq 1$ and $f\in \mcF^{(F_{Q^*})}$,
	\[
	\bar{\mcE}^{(F_{Q^*})}(f)=\sum_{Q\in \hcQ_{m+n}(F_{Q^*})}\bar{\mcE}^{(F_{Q})}(f).
	\]
\end{enumerate}
\end{corollary}
\begin{proof}
We first show (ii). By \eqref{e:4.8} and the same argument, we see that 
\[
\bar{\mu}^{(F_{Q^*})}_{\<f\>}(F_Q\setminus\partial_o F_Q)=\bar{\mu}_{\<f\>}^{(F_Q)}(F_Q\setminus \partial_o F_Q)\quad\hbox{ for each }Q\in \hcQ_{m+n}(F_{Q^*})
\]
so
\[
\bar{\mu}^{(F_{Q^*})}_{\<f\>}\big(\bigcup_{Q\in \hcQ_{m+n}(F_{Q^*})}(F_Q\setminus\partial_oF_Q)\big)=\sum_{Q\in \hcQ_{m+n}(F_{Q^*})}\bar{\mu}_{\<f\>}^{(F_Q)}(F_Q\setminus\partial_oF_Q). 
\]
(ii) then follows from the fact $\bar{\mu}^{(F_{Q^*})}_{\<f\>}(\partial_o F_Q)=\bar{\mu}_{\<f\>}^{(F_Q)}(\partial_o F_Q)=0$ for each $Q\in \hcQ_{m+n}(F_{Q^*})$. This fact follows from $\bar{\mcE}^{(F_{Q^*})}\leq \Lambda\mcE^{(F_{Q^*})}$, $\bar{\mcE}^{(F_{Q})}\leq \Lambda\mcE^{(F_{Q})}$, the self-similarity, \cite[Corollary 4.9]{CaoChen1} and Lemma \ref{lemmaA4}. 

By the same argument, we also have
\[
\bar{\mu}^{(F_{Q^*})}_{\<f\>}(F_{\mathcal{A}})=\sum_{Q\in \mathcal{A}}\bar{\mu}^{(F_{Q})}_{\<f\>}(F_Q)=\sum_{Q\in \mathcal{A}}\bar{\mcE}^{(F_Q)}(f)
\]
for each $\mathcal{A}\subset \hcQ_{m+n}(F_{Q^*})$. Hence, if $f\in \mcF^{(\hF)}\cap C_c(\hF)$ and the support of $f$ is contained in $Q^*$, then by \eqref{e:4.8}  we see 
\[
\bar{\mu}^{(\hF)}_{\<f\>}(F_{\mathcal{A}})=\bar{\mu}^{(F_{Q^*})}_{\<f\>}(F_{\mathcal{A}})=\sum_{Q\in \mathcal{A}}\bar{\mu}^{(\hF)}_{\<f\>}(F_Q)=\sum_{Q\in \mathcal{A}}\bar{\mu}^{(F_{Q^*})}_{\<f\>}(F_Q)=\sum_{Q\in \mathcal{A}}\bar{\mcE}^{(F_Q)}(f)
\] 
as desired. Part (i) follows from the regularity of $(\bar{\mcE}^{(\hF)},\bar{\mcF}^{(\hF)})$. 
\end{proof}

\subsection{A Criterion for Mosco Convergence}\label{sec:4.3}
Finally, we provide a criterion for Mosco convergence in the uniformly elliptic setting, which is easier to test.

We recall the definition of the effective conductance (capacity). Let $(\mcE,\mcF)$ be a strongly local regular Dirichlet form on $L^2(\mathcal{X}; \mu)$, let $K\subset \mathcal{X}$ be compact and let $U\subset \mathcal{X}$ be open with $K\subset U$. We write 
\[
\capa_{\mcE}(K,U)=\inf\{\mcE(h):h\in \mcF,\ \tilde{h}|_K=1,\ \tilde{h}|_{\mathcal{X}\setminus U}=0\ \hbox{q.e.}\},
\] 
where $\tilde{h}$ is a quasi continuous modification of $h$, q.e. stands for quasi-everywhere, that is, outside a set of zero capacity, and we use the convention $\inf\emptyset=+\infty$.

\begin{definition}\label{def415} \rm 
	We define 
	\[
	\begin{aligned}
		\mathbb{K}=\{(\mcK_1,\mcK_2): & \mcK_1,\mcK_2  \text{ are finite subsets of }\wh {\mathcal{Q}}_n(\hF) \text{ for some }n\in\Z\text{ such that }\\
		&F_{\mcK_2}\text{ is a neighborhood of }F_{\mcK_1}\text{ in }\hF\}.
	\end{aligned}
	\] 
	
	\begin{enumerate}
	\item[\rm (i)] Let $(\mcE,\mcF)$ be a strongly local regular Dirichlet form on $L^2(\wh {F}; \mu)$. We define $\mathfrak{Cap}(\mcE)\in [0,\infty]^{\mathbb{K}}$ by $\mathfrak{Cap}(\mcE):=\big(\mathfrak{Cap}_{\mcE}(\mcK_1,\mcK_2)\big)_{(\mcK_1,\mcK_2)\in\mathbb{K}}$, where
	\[
	\mathfrak{Cap}_{\mcE}(\mcK_1,\mcK_2):=\capa_{\mcE}(K,U),\quad\forall (\mcK_1,\mcK_2)\in \mathbb{K},
	\]
	with $K=F_{\mcK_1}$ and $U=\wh {F}\setminus (F_{\hcQ_n(\hF)\setminus \mcK_2})$ with $n\in \Z$ such that $\mcK_1,\mcK_2\subset \wh {\mathcal{Q}}_n$. 
	
	\item[\rm (ii)] Let $m\geq 0$ and $(\mcE^{(m)},\mcF^{(m)})$ be a strongly local regular Dirichlet form on $L^2(\wh {F}_m; \mu_m)$. We define $\mathfrak{Cap}(\mcE^{(m)})\in [0,\infty]^{\mathbb{K}}$ by $\mathfrak{Cap}(\mcE^{(m)}):=\big(\mathfrak{Cap}_{\mcE^{(m)}}(\mcK_1,\mcK_2)\big)_{(\mcK_1,\mcK_2)\in\mathbb{K}}$, where
	\[
	\mathfrak{Cap}_{\mcE^{(m)}}(\mcK_1,\mcK_2):=\capa_{\mcE^{(m)}}(K_m,U_m),\quad\forall (\mcK_1,\mcK_2)\in \mathbb{K},
	\]
    with $K_m=F_{m,\mcK_1}$ and $U_m=\wh {F}_m\setminus (F_{m,\hcQ_n(\hF_m)\setminus \mcK_2})$ with $n\in \Z$ such that $\mcK_1,\mcK_2\subset \wh {\mathcal{Q}}_n$. 
	\end{enumerate}
\end{definition}

\begin{lemma}\label{lemma416}
Let $(\mcE,\mcF)$ and $(\bar{\mcE},\bar{\mcF})$ be strongly local regular Dirichlet forms on $L^2(\wh {F}; \mu)$. Then, $\mcE\geq \bar{\mcE}$ if and only if $\mathfrak{Cap}(\mcE)\geq \mathfrak{Cap}(\bar{\mcE})$.
\end{lemma}

\begin{proof}
Let $(\mcE,\mcF)$ and $(\bar{\mcE},\bar{\mcF})$ be strongly local regular Dirichlet forms on $L^2(\wh {F}; \mu)$.
 The ``only if'' part follows from the definition of capacity, so we prove the ``if'' part.

Let $K\subset \wh {F}$ be compact, and let $U$ be a relatively compact open neighborhood of $K$. There are pairs $(\mcK_1^{(i)},\mcK_2^{(i)})\in \mathbb{K}$, $i\geq 1$, with the following properties. Let $n_i\in\Z$ be such that $\mcK_1^{(i)},\mcK_2^{(i)}\subset\hcQ_{n_i}$, and let $K^{(i)}=F_{\mcK_1^{(i)}}$ and $U^{(i)}=\hF\setminus F_{\hcQ_{n_i}(\hF)\setminus \mcK_2^{(i)}}$. 
Then $ K^{(i)}$ is decreasing in $i$
with  $K=\bigcap_{i=1}^\infty K^{(i)}$, and $U^{(i)}$ is increasing in $i$ with $U=\bigcup_{i=1}^\infty U^{(i)}$. Next, we claim that 
\[
\capa_{\mcE}(K,U)=\lim\limits_{i\to\infty}\capa_{\mcE}(K^{(i)},U^{(i)})\geq\lim\limits_{i\to\infty}\capa_{\bar{\mcE}}(K^{(i)},U^{(i)})=\capa_{\bar{\mcE}}(K,U).
\]
We show the first equality below; the second equality holds for the same reason. For each $i\geq 1$, let $h_i$ be the function that is $1$ on $K^{(i)}$, $0$ on $\hF\setminus U^{(i)}$ and $\mcE$-harmonic in $U^{(i)}\setminus K^{(i)}$. By the Banach--Saks theorem, the Ces\`aro mean $\frac1k\sum\limits_{j=1}^kh_{i_j}$ of some subsequence $h_{i_j},j\geq 1$ converges in $\|\cdot\|_{\mcF}$-norm (which is defined as $\|f\|^2_{\mcF}=\mcE(f)+\|f\|^2_{L^2(\hF; \mu)}$) to a function $h$. We can see that $h=1$ q.e. on $K$ and $h=0$ q.e. on $\hF\setminus U$ by \cite[Theorem 2.1.4]{FOT}. In addition, $h$ is $\mcE$-harmonic in $U\setminus K$. Indeed, for $f\in C_c(\hF)\cap\mcF$ such that $\operatorname{supp}[f]\subset U\setminus K$, we can see $\mcE(f,h)=\lim\limits_{k\to\infty}\mcE(f,\frac1k\sum\limits_{j=1}^kh_{i_j})=\lim\limits_{k\to\infty}\frac1k\sum\limits_{j=1}^k\mcE(f,h_{i_j})=0$, since $\mcE(f,h_{i_j})=0$ for all large $j$, namely for those $j$ with $\operatorname{supp}[f]\subset U^{(i_j)}\setminus K^{(i_j)}$. Hence, 
\[
\capa_\mcE(K,U)=\mcE(h)=\lim\limits_{k\to\infty}\mcE(\frac1k\sum\limits_{j=1}^kh_{i_j})\geq\limsup\limits_{k\to\infty}\capa_{\mcE}(K^{(i_k)},U^{(i_k)}),
\]
where the inequality holds because $\frac1k\sum\limits_{j=1}^kh_{i_j}=1$ on $K^{(i_k)}$ and $\frac1k\sum\limits_{j=1}^kh_{i_j}=0$ on $\hF\setminus U^{(i_k)}$. On the other hand, $\capa_\mcE(K,U)\leq \capa_\mcE(K^{(i_j)},U^{(i_j)})$ for each $j\geq 1$ since $K\subset K^{(i_j)}$ and $U^{(i_j)}\subset U$. Combining the above observations, we finally see $\capa_{\mcE}(K,U)=\lim\limits_{j\to\infty}\capa_{\mcE}(K^{(i_j)},U^{(i_j)})=\lim\limits_{i\to\infty}\capa_{\mcE}(K^{(i)},U^{(i)})$, where the second equality holds because $\capa_{\mcE}(K^{(i)},U^{(i)}),i\geq 1$ is a decreasing sequence.

Next,  we show that $\mcE(f)\geq\bar{\mcE}(f)$ for  non-negative $f\in C_c(\wh {F})$. This is trivial if $\mcE(f)=\infty$, so we assume $\mcE(f)<\infty$.  Without loss of generality, we  assume $\|f\|_\infty\leq 1$. Let 
\[
K_{i,k}=\{x\in \wh {F}:f(x)\geq i 2^{-k} \}\ \hbox{ and }\ U_{i,k}=\{x\in \wh {F}:f(x)> (i-1)  2^{-k}\}
\]
for $k\geq 1$ and $0<i\leq 2^k$. The set $K_{i,k}$ is compact, and $U_{i,k}$ is a relatively compact open neighborhood of $K_{i,k}$. The function $f_{i,k}:=(2^kf-(i-1))^+ \wedge1$ belongs to $\mcF$, equals $1$ on $K_{i,k}$ and vanishes outside $U_{i,k}$. Hence $\capa_{\mcE}(K_{i,k},U_{i,k})<\infty$, and, by the first part of the proof, $\capa_{\bar{\mcE}}(K_{i,k},U_{i,k})\leq\capa_{\mcE}(K_{i,k},U_{i,k})<\infty$.
  If $K_{i,k}\neq\emptyset$, 
 let $h_{i,k}$ be the function that is $1$ on $K_{i,k}$, $0$ on $\hF\setminus U_{i,k}$ and $\mcE$-harmonic in $U_{i,k}\setminus K_{i,k}$, so that $0\leq h_{i,k}\leq1$ and $\mcE(h_{i,k})=\capa_{\mcE}(K_{i,k},U_{i,k})$;  if $K_{i,k}=\emptyset$, then let $h_{i,k}\equiv0$. Define $g_k:=\sum_{i=1}^{2^k}2^{-k}h_{i,k}$. We claim that
\begin{align}
\operatorname{supp}[g_k]\subset\operatorname{supp}[f],\quad |g_k-f|\leq 2^{-k}\ \hbox{q.e. on }\hF,\label{eqn-support}\\  
\mcE(g_k)=4^{-k}\sum_{i=1}^{2^k}\capa_{\mcE}(K_{i,k},U_{i,k})\leq\mcE(f).\label{eqn-capdec}
\end{align} 
Denote by $\overline{U}_{i,k}$ the closure of $U_{i,k}$. Then, $\operatorname{supp}[g_k]\subset \overline{U}_{1,k} =\operatorname{supp}[f]$. Set $K_{0,k}:=\hF$. Then on $K_{i-1,k}\setminus K_{i,k}$ with $1\leq i\leq 2^k$,
\begin{align*}
\frac{i-1}{2^k}\leq f<\frac{i}{2^k} \quad \hbox{ and } \quad 
\frac{i-1}{2^k}=2^{-k}\sum_{j=1}^{i-1}h_{j,k}\leq g_k=2^{-k}\sum_{j=1}^{i}h_{j,k}\leq \frac{i}{2^k}\quad\hbox{q.e.};
\end{align*}
here we used that $h_{j,k}=1$ q.e. on $K_{j,k}\supset K_{i-1,k}$ for $j\leq i-1$, and that $h_{j,k}=0$ q.e. outside $U_{j,k}$, where $U_{j,k}\subset K_{i,k}$ for $j\geq i+1$. On $K_{2^k,k}$ we have $g_k=f=1$ q.e.
As $\hF=(\bigcup_{i=1}^{2^k}K_{i-1,k}\setminus K_{i,k})\bigcup K_{2^k,k}$, the above implies the inequality \eqref{eqn-support}.
For the energy, we note that $\mcE(h_{i,k})\leq \mcE(f_{i,k})$ by the construction of $h_{i,k}$, and 
\[
\mcE(g_k)=\sum_{i=1}^{2^k}4^{-k}\mcE(h_{i,k})\quad\hbox{ and }\quad\mcE(f)=\sum_{i=1}^{2^k}4^{-k}\mcE(f_{i,k})
\]
by the strong locality and \cite[Theorem 2.4.3 and Remark 2.4.4]{CF}. This establishes \eqref{eqn-capdec}.

 By \eqref{eqn-support}, $g_k\to f$ in $L^2(\hF;\mu)$. Thus, by \eqref{eqn-capdec} and the lower semicontinuity of $\mcE$, 
\[
\mcE(f)\leq\liminf_{k\to\infty}\mcE(g_k)\leq\limsup_{k\to\infty}\mcE(g_k)\leq\mcE(f).
\]
It follows that 
$$
\mcE(f)=\lim_{k\to\infty}\mcE(g_k)=\lim_{k\to\infty}4^{-k}\sum_{i=1}^{2^k}\capa_{\mcE}(K_{i,k},U_{i,k}).
$$
 For $\bar{\mcE}$, let $\bar h_{i,k}$ and $\bar g_k:=\sum_{i=1}^{2^k}2^{-k}\bar h_{i,k}$ be defined in the same way; they exist since $\capa_{\bar{\mcE}}(K_{i,k},U_{i,k})<\infty$. 
 So $\bar g_k\to f$ in $L^2(\hF;\mu)$ and $\bar{\mcE}(\bar g_k)=4^{-k}\sum_{i=1}^{2^k}\capa_{\bar{\mcE}}(K_{i,k},U_{i,k})$. By the lower semicontinuity of $\bar{\mcE}$ and the first part of the proof,
\[
\bar{\mcE}(f)\leq\liminf_{k\to\infty}4^{-k}\sum_{i=1}^{2^k}\capa_{\bar{\mcE}}(K_{i,k},U_{i,k})\leq\lim_{k\to\infty}4^{-k}\sum_{i=1}^{2^k}\capa_{\mcE}(K_{i,k},U_{i,k})=\mcE(f).
\]

Each $f\in C_c(\hF)$ can be written as $f_+-f_-$, where $f_+=f\vee 0$ and $f_-=(-f)\vee 0$ are non-negative. So the inequality $\mcE(f)\geq \bar{\mcE}(f)$ holds for each $f\in C_c(\wh {F})$ by the local property. 

Finally, the inequality $\mcE\geq\bar{\mcE}$ holds on $L^2(\wh {F}; \mu)$ by the regularity of $(\mcE,\mcF)$. Indeed, for each $f\in L^2(\hF; \mu)$, if $\mcE(f)=\infty$, then there is nothing to prove. If $\mcE(f)<\infty$, then $f\in \mcF$ and we can find a sequence $f_i\in C_c(\hF)\cap \mcF$ that converges to $f$ in $\mcF$, so 
\[
\mcE(f)=\lim\limits_{i\to\infty}\mcE(f_i)\geq \liminf\limits_{i\to\infty}\bar{\mcE}(f_i)\geq \bar{\mcE}(f), 
\]
where we use the lower semi-continuity of $\bar{\mcE}$ in the last inequality. 
\end{proof}

\begin{proposition}\label{prop417}
$\bar{\mcE}^{(\wh {F}_m)}$ is Mosco convergent if and only if $\mathfrak{Cap}(\bar{\mcE}^{(\wh {F}_m)})$ converges pointwise in $[0,\infty]^{\mathbb{K}}$. In addition, the limit form $(\bar{\mcE}^{(\wh {F})},\mcF^{(\wh {F})})$ is characterized by  $\mathfrak{Cap}(\bar{\mcE}^{(\wh {F})})=\lim\limits_{m\to\infty}\mathfrak{Cap}(\bar{\mcE}^{(\wh {F}_m)})$. 	The same statement holds along any subsequence.
\end{proposition}
\begin{proof}	
Both types of convergence are sequentially compact in our setting, by Proposition \ref{prop:4.8} and since $[0,\infty]^{\mathbb{K}}$ is compact. Hence, by Lemma \ref{lemma4+}, we only need to show the second assertion. We assume $\bar{\mcE}^{(\wh {F}_m)}$ is Mosco convergent to $\bar{\mcE}^{(\wh {F})}$ and $\lim\limits_{m\to\infty}\mathfrak{Cap}(\bar{\mcE}^{(\wh {F}_m)})$ exists. The same argument works for a subsequence. We also fix $(\mcK_1,\mcK_2)\in \mathbb{K}$ and let $n\in\Z$ such that $\mcK_1,\mcK_2\subset \wh {\mathcal{Q}}_n$. We write $K=F_{\mcK_1}$ and $U=\wh {F}\setminus (F_{\hcQ_n(\hF)\setminus \mcK_2})$; and we write $K_m=F_{m,\mcK_1}$ and $U_m=\wh {F}_m\setminus (F_{m,\hcQ_n(\hF_m)\setminus \mcK_2})$. When $m\geq n$, we have $\hcQ_n(\hF_m)=\hcQ_n(\hF)$ and $U_m$ is a neighborhood of $K_m$. We want to show 
\[
\capa_{\bar{\mcE}^{(\wh {F})}}(K,U)=\lim\limits_{m\to\infty}\capa_{\bar{\mcE}^{(\wh {F}_m)}}(K_m,U_m).
\]\vspace{0.0cm}
	
First, we show $\capa_{\bar{\mcE}^{(\wh {F})}}(K,U)\leq\liminf\limits_{m\to\infty}\capa_{\bar{\mcE}^{(\wh {F}_m)}}(K_m,U_m)$. For each $m\geq 0$, we let $h_m\in W^{1,2}(\hF_m)$ be the function that is $1$ on $K_m$, $0$ on $\wh {F}_m\setminus U_m$ and $\bar{\mcE}^{(\wh {F}_m)}$-harmonic elsewhere. The limit process satisfies a heat kernel estimate by {\rm (JC4)} in Section \ref{sec3}. Moreover, there is $C>0$ depending only on $\hF$ such that $\mu\big(B_K(x,\varepsilon)\big)>C\, \mu\big(B_{\hF}(x,\varepsilon)\big)$ for $x\in K$ and $\varepsilon<L_F^{-n}$. Hence each $x\in K$ is a regular point of $K$, that is, $\bar{\bP}^{(\hF)}_x(\dot\sigma_K=0)=1$. Similarly, each $x\in \hF\setminus U$ is a regular point of $\hF\setminus U$. Then, by using the proof of \cite[Lemma 5.4]{CaoChen1}, we can find a subsequence $m_l,l\geq 1$ such that $h_{m_l}\rightarrowtail h$ and hence $h_{m_l}\to h$ strongly in $L^2$ by \cite[Lemma 2.11]{CaoChen1}.  Then $h=1$ on $K$ and $h=0$ on $\wh {F}\setminus U$, so
	\[
	\capa_{\bar{\mcE}^{(\wh {F})}}(K,U)\leq \bar{\mcE}^{(\wh {F})}(h)\leq\liminf_{l\to\infty}\bar{\mcE}^{(\wh {F}_{m_l})}(h_{m_l}) \leq\liminf\limits_{m\to\infty}\capa_{\bar{\mcE}^{(\wh {F}_{m})}}(K_{m},U_{m}).
	\] 
	
Next, we show $\capa_{\bar{\mcE}^{(\wh {F})}}(K,U)\geq\limsup\limits_{m\to\infty}\capa_{\bar{\mcE}^{(\wh {F}_m)}}(K_m,U_m)$.  Let $h\in \mcF^{(\hF)}$ such that $h=0$ on $\hF\setminus U$, $h=1$ on $K$ and $h$ is $\bar{\mcE}^{(\hF)}$-harmonic in $U\setminus K$. $h\in C_c(\hF)$ by the arguments in the previous paragraph, so by the same argument in the proof of Proposition \ref{prop:4.12}, we can find $f_m\in C_c(\hF_m)\cap W^{1,2}(\hF_m)$ such that $f_m\rightarrowtail h$, $f_m\to h$ strongly in $L^2$ and $\lim\limits_{m\to\infty}\bar{\mcE}^{(\hF_m)}(f_m)=\bar{\mcE}^{(\hF)}(h)$. This implies that $\capa_{\bar{\mcE}^{(\wh {F})}}(K,U)=\bar{\mcE}^{(\wh {F})}(h)= \lim\limits_{m\to\infty}\bar{\mcE}^{(\hF_m)}(f_m)\geq\limsup\limits_{m\to\infty}\capa_{\bar{\mcE}^{(\wh {F}_m)}}(K_m,U_m)$.
\end{proof}

\section{A Good Subsequence}\label{sec5}
The main result of this section is Proposition \ref{prop51} below. It is a version of Theorem \ref{thm} along a subsequence. We first recall the Dirichlet forms in random environment from the introduction. We also fix the notation for the localized and scaled Dirichlet forms, as in Section \ref{sec3}.\medskip

\noindent(\emph{\textbf{Random environment}}). Let $(\Omega,\mathscr{F},\bP)$ be as in the introduction, with $\Omega=[\Lambda^{-1},\Lambda]^{\hcQ_0(\hF)}$, and assume that {\rm (A1)} and {\rm (A2)} hold. For each $\omega\in \Omega$, the Dirichlet form $(\mcE^{(\hF_0,\omega)},W^{1,2}(\hF_0))$ on $L^2(\hF_0; \mu_0)$ is
\[
\mcE^{(\hF_0,\omega)}(f,g)=\sum_{Q\in \hcQ_0(\hF)}\frac{\omega_Q}{2}\int_{Q}\nabla f(x)\cdot\nabla g(x)\,\mu_0(dx)\qquad\hbox{for } f,g\in W^{1,2}(\hF_0).
\]

\noindent(\textbf{Localized and scaled random Dirichlet forms}). Let $n\leq 0$ and $Q\in \hcQ_n(\hF)$. For $f,g\in W^{1,2}(F_{0,Q})$ we define
\begin{equation}\label{eqn51}
	\mcE^{(F_{0,Q},\omega)}(f,g)=\sum_{Q'\in \hcQ_0(\hF),\,Q'\subset Q}\frac{\omega_{Q'}}{2}\int_{Q'}\nabla f(x)\cdot\nabla g(x)\,\mu_0(dx).
\end{equation}
Let $\mathcal{R}(x)=L_F^{-1}x$ be the renormalization map of Section \ref{sec3}, so that $\mathcal{R}^m(x)=L_F^{-m}x$ for $m\geq0$. For $m\geq 0$ and $f,g\in W^{1,2}(\hF_m)$ we define
\[
\mcE^{(\hF_m,\omega)}(f,g)=L_F^{(d_w-d_f)m}\,\mcE^{(\hF_0,\omega)}(f\circ \mathcal{R}^m,g\circ \mathcal{R}^m).
\]
For $n\in \Z$, $m\geq n^+$, $Q\in \hcQ_n(\hF)$ and $f,g\in W^{1,2}(F_{m,Q})$ we define
\[
\mcE^{(F_{m,Q},\omega)}(f,g)=L_F^{(d_w-d_f)m}\,\mcE^{(F_{0,L_F^mQ},\omega)}(f\circ \mathcal{R}^m,g\circ \mathcal{R}^m).
\]
For each fixed $\omega\in \Omega$, these are the Dirichlet forms $\bar{\mcE}^{(\hF_m)}$ and $\bar{\mcE}^{(F_{m,Q})}$ of Section \ref{sec3} with the coefficient $a(x)=\omega_Q$ for $x\in \operatorname{int}(Q)$, $Q\in \hcQ_0(\hF)$. Hence all the results of Sections \ref{sec3} and \ref{sec4} and of Appendix \ref{secA} apply to them. By Remark \ref{remark3m}, these results also apply to $\mcE^{(\hF_m,\omega^{(m)})}$ and $\mcE^{(F_{m,Q},\omega^{(m)})}$ for any sequence $\omega^{(m)}\in \Omega$, $m\geq 0$.

For $m\geq 0$ and $\omega\in \Omega$,  we write
\[
\mathfrak{Cap}^{(m)}(\omega):=\mathfrak{Cap}\big(\mcE^{(\hF_m,\omega)}\big)\in [0,\infty]^{\mathbb{K}}
\]
for the vector of capacities of Definition \ref{def415}. Each coordinate of $\mathfrak{Cap}^{(m)}$ depends on finitely many coordinates of $\omega$, and it is a continuous function of them. In particular $\mathfrak{Cap}^{(m)}$ is $\mathscr{F}$-measurable.\medskip

\color{black}
Below is the main result of the section.
\begin{proposition}\label{prop51}
	There are a subsequence $(m_k)_{k\geq 1}$ and a constant $C_0\in(0,\infty)$ such that $\mcE^{(\wh {F}_{m_k},\omega)}$ is Mosco convergent to $C_0\,\mcE^{(\wh {F})}$ $\mathbb{P}$-a.s. 
\end{proposition}

 To prove the proposition, we first note that, by tightness, $\mathfrak{Cap}^{(m)}$ converges in law along a subsequence $(m_k)_{k\geq1}$. It therefore suffices to show that the limiting random vector is almost surely equal to $\mathfrak{Cap}(C_0\mcE^{(\wh F)})$ for some $C_0\in(0,\infty)$. For this, we apply the Skorokhod representation theorem and the transfer theorem to construct a new probability space $(\rO,\mathring{\mathscr{F}},\rP)$ on which the convergence in law of $\mathfrak{Cap}^{(m_k)}$ is realized as almost sure convergence.

\begin{definition}\label{def52} \rm
	Let $(m_k)_{k\geq 1}$ be a subsequence of $(m)_{m\geq 0}$. A \emph{coupled Mosco limit along $(m_k)_{k\geq 1}$} consists of a probability space $(\rO,\mathring{\mathscr{F}},\rP)$, measurable maps $\ro_k:\rO\to\Omega$ for $k\geq 1$, and an event $\rO_0\in \mathring{\mathscr{F}}$ with $\rP(\rO_0)=1$, such that the following hold.
	\begin{enumerate}
		\item[\rm (i)] For each $k\geq 1$, the law of $\ro_k$ under $\rP$ is $\bP$.
		
		\item[\rm (ii)] For each $\ro\in \rO_0$, the Dirichlet forms $\mcE^{(\hF_{m_k},\ro_k(\ro))}$ are Mosco convergent as $k\to\infty$ to a strongly local regular Dirichlet form $(\bar{\mcE}^{(\hF,\ro)},\mcF^{(\hF)})$ on $L^2(\hF;\mu)$.
	\end{enumerate}
	We call $\bar{\mcE}^{(\hF,\ro)}$ the \emph{limit form}. For $n\in \Z$, $Q\in \hcQ_n(\hF)$ and $\ro\in \rO_0$, we denote by $\bar{\mcE}^{(F_Q,\ro)}$ the Mosco limit of $\mcE^{(F_{m_k,Q},\ro_k(\ro))}$ as $k\to\infty$,
	which exists by Proposition \ref{prop:4.12} and Remark \ref{remark3m}. We write $\rE$ for the expectation with respect to $\rP$.
\end{definition}

By Corollary \ref{coro:4.13} and Proposition \ref{prop:4.10}, every limit form satisfies $\Lambda^{-1}\mcE^{(\hF)}\leq \bar{\mcE}^{(\hF,\ro)}\leq \Lambda\mcE^{(\hF)}$ and $\Lambda^{-1}\mcE^{(F_Q)}\leq \bar{\mcE}^{(F_Q,\ro)}\leq \Lambda\mcE^{(F_Q)}$.

\begin{lemma}\label{lemma53}
	Every subsequence of $(m)_{m\geq 0}$ has a further subsequence $(m_k)_{k\geq 1}$ along which a coupled Mosco limit exists. 
	The following hold for every coupled Mosco limit.
		\begin{enumerate}
		\item[\rm (i)] For each $\ro\in \rO_0$, $\lim_{k\to\infty}\mathfrak{Cap}^{(m_k)}\big(\ro_k(\ro)\big)=\mathfrak{Cap}\big(\bar{\mcE}^{(\hF,\ro)}\big)$ pointwise on $\mathbb{K}$.
		
		\item[\rm (ii)] For each $f\in L^2(\hF;\mu)$, the map $\ro\mapsto \bar{\mcE}^{(\hF,\ro)}(f)\in [0,\infty]$ is measurable on $\rO_0$. For each $n\in \Z$, $Q\in \hcQ_n(\hF)$ and $g\in L^2(F_Q;\mu)$, the map $\ro\mapsto \bar{\mcE}^{(F_Q,\ro)}(g)\in [0,\infty]$ is measurable on $\rO_0$.
	\end{enumerate}
\end{lemma}
 
\begin{proof} Suppose we  are given a subsequence of $(m)_{m\geq 0}$.
	
	\smallskip
	
	\noindent(\emph{Subsequential compactness in law}). Since the set $\mathbb{K}$ is countable,  $[0,\infty]^{\mathbb{K}}$ with the topology of pointwise convergence is a compact metrizable space. By the Prokhorov theorem there is a further subsequence $(m_k)_{k\geq 1}$ such that the laws of $\mathfrak{Cap}^{(m_k)}$ under $\bP$ converge weakly as $k\to\infty$ to a probability measure on $[0,\infty]^{\mathbb{K}}$.
	
	\smallskip
	
	\noindent(\emph{Coupling}). By the Skorokhod representation theorem \cite[Theorem 6.7]{Bill},  there is  a probability space
	$(\widetilde   \Omega, \widetilde   \bP)$  with random elements $\{Y_k;  k\geq 1\}$  and $Y$ of $[0,\infty]^{\mathbb{K}}$ such that $Y_k$ has the law of $\mathfrak{Cap}^{(m_k)}$ under $\bP$ and $\lim_{k\to\infty}Y_k=Y$ $\widetilde \bP$-almost surely. 
The space $  \Omega=[\Lambda^{-1},\Lambda]^{\hcQ_0(\hF)}$ of environments is compact and metrizable. We apply the transfer theorem \cite[Theorem 6.10]{Kal} successively for $k=1,2,\cdots$. It gives an extension $(\rO,\mathring{\mathscr{F}},\rP)$ of $(\widetilde   \Omega, \widetilde   \bP)$ and measurable maps $\ro_k:\rO\to \Omega$ such that $(\ro_k,Y_k)$ under $\rP$ has the law of $(\omega,\mathfrak{Cap}^{(m_k)}(\omega))$ under $\bP$. In particular, $\ro_k$ has law $\bP$ and $Y_k=\mathfrak{Cap}^{(m_k)}(\ro_k)$ $\rP$-a.s.  Let $\rO_0 \subset \rO$ be the event that $Y_k=\mathfrak{Cap}^{(m_k)}(\ro_k)$ for all $k\geq 1$ and $\lim_{k\to\infty}Y_k=Y$. 
Then $\rP(\rO_0)=1$.
	
	\smallskip
	
	\noindent(\emph{Mosco convergence}). Fix $\ro\in \rO_0$. The vectors $\mathfrak{Cap}^{(m_k)}(\ro_k(\ro))$ converge pointwise on $\mathbb{K}$ as $k\to\infty$. By Proposition \ref{prop417} and Remark \ref{remark3m}, the forms $\mcE^{(\hF_{m_k},\ro_k(\ro))}$ are Mosco convergent as $k\to\infty$ to a form $\bar{\mcE}^{(\hF,\ro)}$, and (i) holds. By Proposition \ref{prop:4.8} and Corollary \ref{coro:4.13}, the limit is a strongly local regular Dirichlet form with domain $\mcF^{(\hF)}$. So we have a coupled Mosco limit along $(m_k)_{k\geq 1}$. The same argument proves (i) for every coupled Mosco limit.

	\smallskip

	\noindent(\emph{Measurability}). Let $f\in L^2(\hF;\mu)$, and choose a deterministic sequence $f_k\in L^2(\hF_{m_k};\mu_{m_k})$ so that  $f_k\to f$ strongly in $L^2$. For $\lambda>0$ let $U_\lambda^{(k,\ro)}$ and $\bar{U}_\lambda^{(\ro)}$ be the $\lambda$-resolvent operators of $\mcE^{(\hF_{m_k},\ro_k(\ro))}$ and $\bar{\mcE}^{(\hF,\ro)}$. By \cite[Theorem 2.4]{KS}, for each $\ro\in \rO_0$,
	\[
	\lim_{k\to\infty}\big(f_k,U_\lambda^{(k,\ro)}f_k\big)_{L^2(\hF_{m_k};\mu_{m_k})}=\big(f,\bar{U}_\lambda^{(\ro)}f\big)_{L^2(\hF;\mu)}.
	\]
	The left side is measurable in $\ro$ for each $k$, hence so is the right side. Moreover,
	\[
	\bar{\mcE}^{(\hF,\ro)}(f)=\lim_{\lambda\to\infty}\lambda\big(f-\lambda\bar{U}_\lambda^{(\ro)}f,f\big)_{L^2(\hF;\mu)}\in[0,\infty]
	\]
	by \cite[Lemma 1.3.4]{FOT}. This proves the first claim of (ii). The proof of the second claim is the same.
\end{proof}

Next, we show two properties of the limit forms.

\begin{lemma}\label{lemma54}
	Consider a coupled Mosco limit along a subsequence $(m_k)_{k\geq 1}$.
	\begin{enumerate}
		\item[\rm (i)] Let $n\in \Z$ and let $Q,Q'\in \hcQ_n(\hF)$ with $Q\cap Q'=\emptyset$. Let $g\in L^2(F_Q;\mu)$ and $g'\in L^2(F_{Q'};\mu)$. Then the random variables $\bar{\mcE}^{(F_Q,\ro)}(g)$ and $\bar{\mcE}^{(F_{Q'},\ro)}(g')$ are independent under $\rP$.
		
		\item[\rm (ii)] There is a constant $C\in [\Lambda^{-1},\Lambda]$ such that $\rE\big[\bar{\mcE}^{(\hF,\ro)}(f)\big]=C\,\mcE^{(\hF)}(f)$ for each $f\in L^2(\hF; \mu)$.
	\end{enumerate}
\end{lemma}

\begin{proof}
	(i). Suppose that  $Q$ and $Q'$ are  two disjoint cubes in $\hcQ_n(\hF)$. This part uses {\rm (A2)}.
	
	\smallskip
	
	\noindent(\emph{Mixing before the limit}). Fix $\lambda>0$. Choose deterministic $g_k\in L^2(F_{m_k,Q};\mu_{m_k})$ and $g'_k\in L^2(F_{m_k,Q'};\mu_{m_k})$ with $g_k\to g$ and $g'_k\to g'$ strongly in $L^2$ as $k\to\infty$. Let $U_\lambda^{(k,Q,\ro)}$ be the $\lambda$-resolvent operator of $\mcE^{(F_{m_k,Q},\ro_k(\ro))}$, and set
	\[
	 \xi_k:=\big(g_k,U_\lambda^{(k,Q,\ro)}g_k\big)_{L^2(F_{m_k,Q};\mu_{m_k})},\qquad 
	 \xi_k':=\big(g'_k,U_\lambda^{(k,Q',\ro)}g'_k\big)_{L^2(F_{m_k,Q'};\mu_{m_k})}.
	\]
	The random variable $ \xi_k$ is a measurable function of the coordinates of $\ro_k$ in $\mathcal{A}_k:=\{Q''\in \hcQ_0(\hF):Q''\subset L_F^{m_k}Q\}$. The random variable $ \xi_k'$ is a measurable function of the coordinates of $\ro_k$ in $\mathcal{A}_k':=\{Q''\in \hcQ_0(\hF):Q''\subset L_F^{m_k}Q'\}$. Two disjoint cubes of $\hcQ_n$ are at a distance of at least $L_F^{-n}$. Hence $\rho\big(L_F^{m_k}Q,L_F^{m_k}Q'\big)\geq L_F^{m_k-n}$. Let $\varphi,\varphi':\R\to[0,1]$ be continuous. For $k$ with $m_k\geq n$, by {\rm (A2)} and since $\ro_k$ has law $\bP$,
	\begin{equation}\label{e:5.2}
	\begin{split}
		&\big|\rE[\varphi(\xi_k )\varphi'( \xi_k' )]-\rE[\varphi( \xi_k)]\,\rE[\varphi'( \xi_k')]\big|\\
		=\,&\Big|\int_0^1\!\!\int_0^1\Big(\rP\big(\varphi( \xi_k)>s,\varphi'( \xi_k')>t\big)-\rP\big(\varphi( \xi_k)>s\big)\rP\big(\varphi'( \xi_k')>t\big)\Big)ds\,dt\Big|\\
		\leq\,& C_\alpha L_F^{-\kappa (m_k-n)}.
	\end{split} 
	\end{equation}
	
	\noindent(\emph{Passage to the limit}). By \cite[Theorem 2.4]{KS}, for each $\ro\in \rO_0$ we have $\lim_{k\to\infty} \xi_k=\xi_\lambda$ 
	and $\lim_{k\to\infty} \xi_k' = \xi'_\lambda$, where $\xi_\lambda:=(g,\bar{U}^{(Q,\ro)}_\lambda g)_{L^2(F_Q;\mu)}$, $ \xi'_\lambda :=(g',\bar{U}^{(Q',\ro)}_\lambda g')_{L^2(F_{Q'};\mu)}$, and $\bar{U}^{(Q,\ro)}_\lambda$, $\bar{U}^{(Q',\ro)}_\lambda$ are the $\lambda$-resolvent operators of $\bar{\mcE}^{(F_Q,\ro)}$ and $\bar{\mcE}^{(F_{Q'},\ro)}$. By the dominated convergence theorem and \eqref{e:5.2},
	\[
	\rE[\varphi( \xi_\lambda)\varphi'( \xi_\lambda')]=\rE[\varphi( \xi_\lambda)]\,\rE[\varphi'( \xi_\lambda')].
	\]
	Since $\varphi,\varphi'$ are arbitrary, $ \xi_\lambda$ and $ \xi'_\lambda $ are independent under $\rP$. As in the proof of Lemma \ref{lemma53},
	\[
	\bar{\mcE}^{(F_Q,\ro)}(g)=\lim_{\lambda\to\infty}\lambda\big(\|g\|^2_{L^2(F_Q;\mu)}-\lambda  \xi_\lambda\big),\qquad \bar{\mcE}^{(F_{Q'},\ro)}(g')=\lim_{\lambda\to\infty}\lambda\big(\|g'\|^2_{L^2(F_{Q'};\mu)}-\lambda  \xi'_\lambda \big),
	\]
	where the limits are taken along integers $\lambda$. 
	This establishes (i) as  the almost sure limit of independent pairs is an independent pair. 
	
	 \smallskip
	
	(ii). This part uses {\rm (A1)}.
	Recall that $F_0=[0,1]^d\in \hcQ_0(\hF)$ and $F_{F_0}=F$. For $n\in \Z$, $Q\in \hcQ_n(\hF)$ and $g\in L^2(F_Q;\mu)$,
	 define
	\[
	\mcE^*_Q(g):=\rE\big[\bar{\mcE}^{(F_Q,\ro)}(g)\big]\in[0,\infty],\qquad \mcE^*:=\mcE^*_{F_0}.
	\]
	
	\noindent(\emph{$\mcE^*$ is a Dirichlet form}). We have $\Lambda^{-1}\mcE^{(F)}\leq \bar{\mcE}^{(F,\ro)}\leq \Lambda\mcE^{(F)}$ for $\ro\in \rO_0$. Hence $\Lambda^{-1}\mcE^{(F)}\leq \mcE^*\leq \Lambda\mcE^{(F)}$. So $\mcE^*$ is finite exactly on $\mcF^{(F)}$, and 
	the quadratic form $( \mcE^*,  \mcF^{(F)})$ is closed. The parallelogram law, the Markov property and the strong locality pass from $\bar{\mcE}^{(F,\ro)}$ to its expectation. So $(\mcE^*,\mcF^{(F)})$ is a non-zero strongly local regular Dirichlet form on $L^2(F;\mu)$.
	
	\smallskip
	
	\noindent(\emph{Invariance}). Let $n\in \Z$, $Q,Q'\in \hcQ_n(\hF)$, and let $\psi$ be an isometry of $\R^d$ with $\psi(Q')=Q$. Then $\psi(F_{Q'})=F_Q$ and $\psi(F_{m,Q'})=F_{m,Q}$ for $m\geq n^+ $, by {\rm (SC1)}. We claim that
	\begin{equation}\label{eqn5inv}
		\mcE^*_{Q'}(g\circ \psi)=\mcE^*_Q(g)\qquad\hbox{for each }g\in L^2(F_Q;\mu).
	\end{equation}
	Let $k$ be such that $m_k\geq n$ and let $\psi_k(x):=L_F^{m_k}\psi(L_F^{-m_k}x)$. Then $\psi_k$ is an isometry of $\R^d$ that maps $L_F^{m_k}Q'\in \hcQ_{n-m_k}(\hF)$ onto $L_F^{m_k}Q$. A change of variables shows that, for $\omega\in \Omega$ and $u\in W^{1,2}(F_{m_k,Q})$,
	\[
	\mcE^{(F_{m_k,Q'},\omega)}(u\circ\psi)=L_F^{(d_w-d_f)m_k}\sum_{Q''\in \hcQ_0(\hF),\,Q''\subset L_F^{m_k}Q}\frac{\omega_{\psi_k^{-1}(Q'')}}{2}\int_{Q''}\big|\nabla (u\circ \mathcal{R}^{m_k})(x)\big|^2\mu_0(dx).
	\]
	By {\rm (A1)}, applied to $\psi_k^{-1}$, the family $(\omega_{\psi_k^{-1}(Q'')})_{Q''\subset L_F^{m_k}Q}$ has the same law under $\bP$ as $(\omega_{Q''})_{Q''\subset L_F^{m_k}Q}$. Choose $g_k\in L^2(F_{m_k,Q};\mu_{m_k})$ with $g_k\to g$ strongly in $L^2$. Then $g_k\circ \psi\to g\circ \psi$ strongly in $L^2$. With the notation of the proof of (i), the variables $\big(g_k\circ\psi,U_\lambda^{(k,Q',\ro)}(g_k\circ\psi)\big)_{L^2(F_{m_k,Q'};\mu_{m_k})}$ and $\big(g_k,U_\lambda^{(k,Q,\ro)}g_k\big)_{L^2(F_{m_k,Q};\mu_{m_k})}$ have the same law under $\rP$. We let $k\to\infty$ and then $\lambda\to\infty$, as in the proof of (i). It follows that $\bar{\mcE}^{(F_{Q'},\ro)}(g\circ\psi)$ and $\bar{\mcE}^{(F_Q,\ro)}(g)$ have the same law under $\rP$. This proves the claim \eqref{eqn5inv}.
	
\smallskip

	\noindent(\emph{Local symmetry}). We verify conditions (i), (ii) and (iii) of  locally symmetric forms  in Section \ref{sec2} for $(\mcE^*,\mcF^{(F)})$.  Condition (i) only concerns the domain $\mcF^{(F)}$, and it holds because $(\mcE^{(F)},\mcF^{(F)})$ is locally symmetric. Let $n\geq 0$, $Q\in \hcQ_n(F)$, $f\in \mcF^{(F)}$ and $g=f|_{F_Q}$. For each $Q'\in \hcQ_n(F)$, the restriction of the folding map $\phi_Q$ to $Q'$ is an isometry from $Q'$ onto $Q$. By Corollary \ref{coro415}(ii), the Tonelli theorem and \eqref{eqn5inv}, 
	\begin{equation}\label{eqn5fold}
		\mcE^*(g\circ \phi_Q)=\sum_{Q'\in \hcQ_n(F)}\mcE^*_{Q'}\big((g\circ\phi_Q)|_{F_{Q'}}\big)=m_F^n\,\mcE^*_Q(g).
	\end{equation}
	Let $Q_1,Q_2\in \hcQ_n(F)$, let $\psi:Q_2\to Q_1$ be an isometry and let $g=f|_{F_{Q_1}}$.
Then, by \eqref{eqn5inv} and \eqref{eqn5fold}, $\mcE^*(g\circ\psi\circ  \phi_{Q_2}) =m_F^n\,\mcE^*_{Q_2}(g\circ\psi) 
=m_F^n\,\mcE^*_{Q_1}(g)=\mcE^*(g\circ\phi_{Q_1})$. This verifies condition (ii). By Corollary \ref{coro415}(ii), the Tonelli theorem and \eqref{eqn5fold},
	\[
	\mcE^*(f)=\sum_{Q\in \hcQ_n(F)}\mcE^*_Q(f|_{F_Q})=m_F^{-n}\sum_{Q\in \hcQ_n(F)}\mcE^*\big((f|_{F_Q})\circ\phi_Q\big).
	\]
	This verifies condition (iii).
	
	\smallskip
	
	\noindent(\emph{Identification}). By Theorem \ref{thm22}, there is a constant $C$ with $\mcE^*=C\,\mcE^{(F)}$. Since $\Lambda^{-1}\mcE^{(F)}\leq \mcE^*\leq \Lambda\mcE^{(F)}$, we have $C\in [\Lambda^{-1},\Lambda]$. Let $Q\in \hcQ_0(\hF)$. The map $\Psi_Q$ is a translation with $\Psi_Q(F_0)=Q$. By \eqref{eqn5inv} and the definition of $\mcE^{(F_Q)}$, for each $g\in L^2(F_Q;\mu)$,
	\[
	\mcE^*_Q(g)=\mcE^*(g\circ \Psi_Q)=C\,\mcE^{(F)}(g\circ\Psi_Q)=C\,\mcE^{(F_Q)}(g).
	\]
	
	\noindent(\emph{Conclusion}). Let $f\in \mcF^{(\hF)}$. By Corollary \ref{coro415}(i) with $n=0$, applied to $\bar{\mcE}^{(\hF,\ro)}$ and to $\mcE^{(\hF)}$, and by the Tonelli theorem,
	\[
	\rE\big[\bar{\mcE}^{(\hF,\ro)}(f)\big]=\sum_{Q\in \hcQ_0(\hF)}\mcE^*_Q(f|_{F_Q})=C\sum_{Q\in \hcQ_0(\hF)}\mcE^{(F_Q)}(f|_{F_Q})=C\,\mcE^{(\hF)}(f).
	\]
	For $f\in L^2(\hF;\mu)\setminus\mcF^{(\hF)}$, the equality holds since both sides are infinite.
\end{proof}

\begin{proof}[Proof of Proposition \ref{prop51}]
	The proof uses {\rm (A1)} and {\rm (A2)}. By Lemma \ref{lemma53} we fix a coupled Mosco limit along a subsequence $(m_k)_{k\geq 1}$. Let $C_0\in[\Lambda^{-1},\Lambda]$ be the constant $C$ of Lemma \ref{lemma54}(ii), so that 
	\begin{equation}\label{eqn52}
		\rE\big[\bar{\mcE}^{(\hF,\ro)}(f)\big]=C_0\,\mcE^{(\hF)}(f)\qquad \hbox{for each } f\in L^2(\hF; \mu).
	\end{equation}
	
	\noindent(\emph{Small cells carry little energy}). Fix $f\in \mcF^{(\hF)}\cap C_c(\hF)$ and set
	\[
	\vartheta_n:=\max_{Q\in \hcQ_n(\hF)}\mu^{(\hF)}_{\<f\>}(F_Q)\qquad\hbox{for }n\geq 0.
	\]
	We claim that $\lim_{n\to\infty}\vartheta_n=0$. The measure $\mu^{(\hF)}_{\<f\>}$ is finite and it is supported in the compact set $\operatorname{supp}[f]$. By the energy image density property \cite[Theorem 4.3.8]{CF}, the image of $\mu^{(\hF)}_{\<f\>}$ under $f$ is absolutely continuous with respect to the Lebesgue measure on $\R$. Hence $\mu^{(\hF)}_{\<f\>}$ has no atoms. 
	Suppose that $\limsup_{n\to\infty}\vartheta_n>\eta>0$. Then there are infinitely many $n$ and cubes $Q_n\in \hcQ_n(\hF)$ with $\mu^{(\hF)}_{\<f\>}(F_{Q_n})>\eta$. These cubes intersect  $\operatorname{supp}[f]$. Since $\operatorname{supp}[f]$ is compact and the side length of $Q_n$ tends to $0$, a subsequence of them converges to a point $x\in \hF$ in the Hausdorff metric. Then every ball $B_{\hF}(x,r)$, $r>0$, has $\mu^{(\hF)}_{\<f\>}$-measure at least $\eta$, and so $\mu^{(\hF)}_{\<f\>}(\{x\})\geq\eta$. This contradicts the absence of atoms.
	Hence we must have 
	\begin{equation} \label{e:5.5}
	\lim_{n\to\infty}\vartheta_n=0 .
	\end{equation}
	
	\smallskip
	
	\noindent(\emph{The variance bound}). Fix $n\geq 0$.  By Corollary \ref{coro415}(i), applied to $\bar{\mcE}^{(\hF,\ro)}$ and to $\mcE^{(\hF)}$,
	\begin{equation}\label{eqn53} 
		\bar{\mcE}^{(\hF,\ro)}(f)=\sum_{Q\in \hcQ_n(\hF)}  \bar{\mu}^{(\hF,\ro)}_{\<f\>}(F_Q),
		\qquad 0\leq  \bar{\mu}^{(\hF,\ro)}_{\<f\>}(F_Q) \leq \Lambda\,\mcE^{(F_Q)}(f|_{F_Q})=\Lambda\,\mu^{(\hF)}_{\<f\>}(F_Q).
	\end{equation}
	Only finitely many $\bar{\mu}^{(\hF,\ro)}_{\<f\>}(F_Q),Q\in \hcQ_n(\hF)$ are non-zero. By Lemma \ref{lemma54}(i), $\bar{\mu}^{(\hF,\ro)}_{\<f\>}(F_Q)$ and $\bar{\mu}^{(\hF,\ro)}_{\<f\>}(F_{Q'})$ are independent if $Q\cap Q'=\emptyset$. For each $Q$ there are at most $3^d$ cubes $Q'\in \hcQ_n(\hF)$ with $Q\cap Q'\neq\emptyset$. By \eqref{eqn53}, the variance of $\bar{\mcE}^{(\hF,\ro)}(f)$ under $\rP$ satisfies
	\begin{equation}\label{eqn54}  
		\begin{aligned} 
			\operatorname{Var}\big(\bar{\mcE}^{(\hF,\ro)}(f)\big)&=\sum_{Q,Q'\in \hcQ_n(\hF),\,Q\cap Q'\neq\emptyset}\operatorname{Cov}( \bar{\mu}^{(\hF,\ro)}_{\<f\>}(F_Q),\bar{\mu}^{(\hF,\ro)}_{\<f\>}(F_{Q'}))\\
			&\leq \Lambda^2\sum_{Q,Q'\in \hcQ_n(\hF),\,Q\cap Q'\neq\emptyset}\mu^{(\hF)}_{\<f\>}(F_Q)\,\mu^{(\hF)}_{\<f\>}(F_{Q'})\\
			&\leq 3^d\Lambda^2\,\vartheta_n\,\mcE^{(\hF)}(f).
		\end{aligned}
	\end{equation}
	Since $n\geq0$ is arbitrary, \eqref{e:5.5} gives $\operatorname{Var}\big(\bar{\mcE}^{(\hF,\ro)}(f)\big)=0$. 
	 By \eqref{eqn52},
	\begin{equation}\label{eqn55}
		\bar{\mcE}^{(\hF,\ro)}(f)=C_0\,\mcE^{(\hF)}(f)\qquad\rP\hbox{-a.s.  for each }f\in \mcF^{(\hF)}\cap C_c(\hF).
	\end{equation}
	
	\noindent(\emph{Identification of the limit form}). Let $\mathscr{C}_0$ be a countable subset of $\mcF^{(\hF)}\cap C_c(\hF)$ that is dense in $\mcF^{(\hF)}$ with respect to the norm $\|\cdot\|_{\mcE_1^{(\hF)}}$. It exists because $(\mcE^{(\hF)},\mcF^{(\hF)})$ is regular and $\mcF^{(\hF)}$ is separable. By \eqref{eqn55} there is an event $\rO_1\subset \rO_0$ with $\rP(\rO_1)=1$ on which $\bar{\mcE}^{(\hF,\ro)}(f)=C_0\,\mcE^{(\hF)}(f)$ for all $f\in \mathscr{C}_0$. Since $\bar{\mcE}^{(\hF,\ro)}\leq \Lambda\mcE^{(\hF)}$, both sides are continuous in $f$ with respect to $\|\cdot\|_{\mcE_1^{(\hF)}}$. Hence $\bar{\mcE}^{(\hF,\ro)}=C_0\,\mcE^{(\hF)}$ on $L^2(\hF;\mu)$ for each $\ro\in \rO_1$.
	
	\smallskip
	
	\noindent(\emph{Almost sure convergence}). By Lemma \ref{lemma53}(i) and the previous step, $\lim_{k\to\infty}\mathfrak{Cap}^{(m_k)}(\ro_k)=C_0\,\mathfrak{Cap}(\mcE^{(\hF)})$ on $\rO_1$. Since $\ro_k$ has law $\bP$, the vectors $\mathfrak{Cap}^{(m_k)}$ under $\bP$ converge in law, as $k\to\infty$, to the deterministic vector $C_0\,\mathfrak{Cap}(\mcE^{(\hF)})$. So they converge in $\bP$-probability. We pass to a further subsequence, still denoted by $(m_k)_{k\geq 1}$, along which $\lim_{k\to\infty}\mathfrak{Cap}^{(m_k)}(\omega)=C_0\,\mathfrak{Cap}(\mcE^{(\hF)})$ for $\bP$-a.e. $\omega\in \Omega$. By Proposition \ref{prop417}, for these $\omega$, the Dirichlet forms $\mcE^{(\hF_{m_k},\omega)}$ are Mosco convergent to $C_0\,\mcE^{(\hF)}$ as $k\to\infty$.
\end{proof}

\begin{remark}\label{remark56}\rm
	In the proof of Proposition \ref{prop51}, the assumptions on the environment are used only through Lemma \ref{lemma54}. Part (i) of that lemma needs the asymptotic independence of the environment on distant blocks. Part (ii) needs the invariance of its law under the isometries between cells. The bound \eqref{eqn54} does not use any information on neighboring cells.  \qed
\end{remark}

\section{The Quenched Invariance Principle}\label{sec6}
In this section we prove Theorem \ref{thm}. The arguments of Section \ref{sec5} are enough for an annealed convergence result as in \cite{KK,CHK}. The goal of this section is to strengthen Proposition \ref{prop51} to almost sure convergence along the full sequence. Throughout the section we assume that {\rm (A1)} and {\rm (A2)} hold, and $(m_k)_{k\geq 1}$ and $C_0$ are the subsequence and the constant of Proposition \ref{prop51}.

The following lemma is a consequence of Propositions \ref{prop51} and \ref{prop:4.12}. 
\begin{lemma}\label{lemma61}
Let $C_0 \in (0, \infty)$ be the constant and $(m_k)_{k\geq 1}$ be the subsequence in Proposition \ref{prop51}. There is an event $\Omega_1\in \mathscr{F}$ with $\bP(\Omega_1)=1$ such that, for each $\omega\in \Omega_1$, each $n\in \Z$ and each $Q\in \hcQ_n(\hF)$, the Dirichlet forms $\mcE^{(F_{m_k,Q},\omega)}$ are Mosco convergent to $C_0\,\mcE^{(F_Q)}$ as $k\to\infty$.
\end{lemma}

From now on until the end of the proof of Proposition \ref{prop66}, \emph{we assume that $C_0=1$}. This is not a loss of generality. 
Since $C_0\in[\Lambda^{-1},\Lambda]$, the environment $C_0^{-1}\omega$ satisfies {\rm (A1)} and {\rm (A2)} with $\Lambda^2$ in place of $\Lambda$, and Proposition \ref{prop51} and Lemma \ref{lemma61} hold for it with the constant $1$. Since $\mathfrak{Cap}\big(\mcE^{(\hF_m,C_0^{-1}\omega)}\big)=C_0^{-1}\mathfrak{Cap}\big(\mcE^{(\hF_m,\omega)}\big)$, Proposition \ref{prop66} for $\omega$ follows from Proposition \ref{prop66} for $C_0^{-1}\omega$. The constant $C_0$ in the proof of Theorem \ref{thm} is again the general constant of Proposition \ref{prop51}.

We write $\partial_oF_Q:=F_Q\cap \partial Q$ for $n\in \Z$ and $Q\in \hcQ_n(\hF)$, and $\partial_oF_{m,Q}:=F_{m,Q}\cap\partial Q$ for $m\geq 0$, $n\in \Z$ and $Q\in\hcQ_n(\hF_m)$. For $n\in \Z$ and $Q\in \hcQ_n(\hF)$ let $\mathcal{S}_Q:=\{Q'\in \hcQ_n(\hF):Q'\cap Q\neq\emptyset\}$. For a subset $A$ of $\hF_m$ we write $\operatorname{int}_m(A)$ for the interior of $A$ in $\hF_m$.\medskip 

\noindent(\textbf{\emph{Harmonic replacement}}). Let $m\geq 0$, $n\in \Z$ with $n\leq m$, $Q\in \hcQ_n(\hF)$ and $h\in W^{1,2}(\hF_m)\cap C(\hF_m)$. Let $\bar{\mcE}^{(F_{m,Q})}$ be a Dirichlet form as in Section \ref{sec3}. 
Let $W^{1,2}_0$ be the closure in $W^{1,2}(F_{m,Q})$ of  the set of the functions that vanish in a neighborhood of $\partial_oF_{m,Q}$. The \emph{$\bar{\mcE}^{(F_{m,Q})}$-harmonic replacement of $h$ in $Q$} is the unique minimizer of $\bar{\mcE}^{(F_{m,Q})}(u)$ among all $u\in W^{1,2}(F_{m,Q})$ with $u-h|_{F_{m,Q}}\in W^{1,2}_0$. It is $\bar{\mcE}^{(F_{m,Q})}$-harmonic in $F_{m,Q}\setminus \partial_oF_{m,Q}$ and  it takes the same value as $h$ on $\partial_oF_{m,Q}$.

\medskip 

\noindent\textbf{\emph{(Good and bad cubes).}}  Let $(m_k)_{k\geq 1}$ be the subsequence in Proposition \ref{prop51}. Fix a sequence of integers $\mathscr{L}=\{l_i:i\geq 0\}$ with $0=l_0<l_1<l_2<\cdots$, a number $\varepsilon>0$ and an integer $k\geq 1$. Let $n\geq 0$, $Q\in \hcQ_n(\hF)$ and $\omega\in \Omega$. 
\begin{enumerate}
	\item[\rm (i)] Write $M=m_k+n$. We say the cube $Q$ is \emph{$(\mathscr{L},k,\varepsilon)_0$-good} for $\omega$ if {\rm (G1)} and {\rm (G2)} hold.
	
	\noindent{\rm (G1)} Let $h\in W^{1,2}(\hF_M)\cap C(\hF_M)$ be $\mcE^{(\hF_M)}$-harmonic in $\operatorname{int}_M(F_{M,\mathcal{S}_Q})$, and let $h'$ be the $\mcE^{(F_{M,Q},\omega)}$-harmonic replacement of $h$ in $Q$. Then
	\[
	\big|\mcE^{(F_{M,Q},\omega)}(h')-\mcE^{(F_{M,Q})}(h)\big|\leq \varepsilon\; \mu^{(\hF_M)}_{\<h\>}(F_{M,\mathcal{S}_Q}).
	\]
	
	\noindent{\rm (G2)} Let $h\in W^{1,2}(\hF_M)\cap C(\hF_M)$ be $\mcE^{(\hF_M,\omega)}$-harmonic in $\operatorname{int}_M(F_{M,\mathcal{S}_Q})$, and let $h'$ be the $\mcE^{(F_{M,Q})}$-harmonic replacement of $h$ in $Q$. Then
	\[
	\big|\mcE^{(F_{M,Q},\omega)}(h)-\mcE^{(F_{M,Q})}(h')\big|\leq \varepsilon\; \mu^{(\hF_M,\omega)}_{\<h\>}(F_{M,\mathcal{S}_Q}).
	\]
We say the cube $Q$ is \emph{$(\mathscr{L},k,\varepsilon)_0$-bad} for $\omega$ if it is not $(\mathscr{L},k,\varepsilon)_0$-good for $\omega$.

\smallskip

	\item[\rm (ii)] Let $i\geq 1$ and $n'=n+l_i-l_{i-1}$. 
	Two cubes $Q',Q''\in \hcQ_{n'}(\hF)$ are said to be \emph{well separated} if $\rho\big(\bigcup\mathcal{S}_{Q'},\bigcup\mathcal{S}_{Q''}\big)\geq L_F^{-n'}$. We define good and bad cubes inductively as follows. The cube  $Q$ is said to be \emph{$(\mathscr{L},k,\varepsilon)_i$-good} for $\omega$ if there are no two well separated cubes in $\hcQ_{n'}(F_Q)$ that are both $(\mathscr{L},k,\varepsilon)_{i-1}$-bad for $\omega$. We say the cube $Q$ is \emph{$(\mathscr{L},k,\varepsilon)_i$-bad} for $\omega$ if it is not $(\mathscr{L},k,\varepsilon)_i$-good for $\omega$.
 \end{enumerate}

\medskip

\begin{remark}\label{remark62}\rm
\begin{enumerate}
	\item[\rm (i)] 
 	The property that $Q\in \hcQ_n(\hF)$ is $(\mathscr{L},k,\varepsilon)_i$-good depends only on the coordinates $\omega_{Q'}$ with $Q'\in \hcQ_0(L_F^{m_k+n+l_i}F_{\mathcal{S}_Q})$. The events that neighboring cubes are good or bad need not be independent, even when the environment is i.i.d. This is why the definition of good cubes in part {\rm (ii)} above uses well separated cubes: for such cubes the mixing condition {\rm (A2)} applies.
		
	\item[\rm (ii)]  We briefly explain why the event in {\rm (G2)} is measurable. Let $A:=F_{M,\mathcal S_Q}$, let $\mcE^{(A,\omega)}:=\sum_{Q'\in\mathcal{S}_Q}\mcE^{(F_{M,Q'},\omega)}$ on $W^{1,2}(A)$, and let $H_0$ be the closure in $W^{1,2}(A)$ of functions supported in $\operatorname{int}_M(A)$. For $g\in W^{1,2}(A)$, let $h_\omega^g$ be the unique function in $g+H_0$ satisfying $\mcE^{(A,\omega)}(h_\omega^g,v)=0$ for all $v\in H_0$, and let $(h_\omega^g)'$ be its $\mcE^{(F_{M,Q})}$-harmonic replacement in $Q$. By uniform ellipticity, both functions depend continuously on $g$ in the $W^{1,2}(A)$-norm. The quantities in {\rm (G2)} depend only on the restriction of $h$ to $A$, and the restrictions of the functions in $W^{1,2}(\hF_M)\cap C(\hF_M)$ are dense in $W^{1,2}(A)$. Thus it suffices to check the inequality in {\rm (G2)} for $h^g_\omega,(h^g_\omega)'$ with $g$ in a countable dense subset of $W^{1,2}(A)$. For each such fixed $g$, both sides of the inequality depend continuously on finitely many coordinates of $\omega$. Hence the event in {\rm (G2)} is a countable intersection of closed sets, and is therefore measurable.
		
		The measurability of {\rm (G1)} follows by the same argument, with the roles of the deterministic and random forms interchanged. Consequently, the events that $Q$ is good or bad are measurable.
 		
	\item[\rm (iii)] Let $Q',Q''\in \hcQ_{n'}(\hF)$ be two cubes that are not well separated, that is, $\rho\big(\bigcup\mathcal{S}_{Q'},\bigcup\mathcal{S}_{Q''}\big)<L_F^{-n'}$, and let $x'\in Q'$. Then $Q''\subset B(x',5\sqrt{d}L_F^{-n'})$.  \qed
	\end{enumerate}
\end{remark}

Lemma \ref{lemma63} explains the meaning of $(\mathscr{L},k,\varepsilon)_i$-good for $i>0$. 

\begin{lemma}\label{lemma63}
	There are constants $C,c\in(0,\infty)$ depending only on $\Lambda$ and $F$ such that the following hold. Let $\mathscr{L}=\{l_i:i\geq 0\}$ be integers with $0=l_0<l_1<l_2<\cdots$, let $\varepsilon>0$, $k\geq 1$, $i\geq 0$, $n\geq 0$ and $\omega\in \Omega$.  Assume that
	$Q\in \hcQ_n(\hF)$ is $(\mathscr{L},k,\varepsilon)_i$-good for $\omega$. Write $M=m_k+n+l_i$ and $\varepsilon_i:=\varepsilon+\sum_{j=1}^{i}e^{-c(l_j-l_{j-1})}$.
	\begin{enumerate}
		\item[\rm (i)] Let $h\in W^{1,2}(\hF_M)\cap C(\hF_M)$ be $\mcE^{(\hF_M)}$-harmonic in $\operatorname{int}_M(F_{M,\mathcal{S}_Q})$. Let $h_\omega\in W^{1,2}(F_{M,Q})$ be the function whose restriction to $F_{M,Q'}$ is the $\mcE^{(F_{M,Q'},\omega)}$-harmonic replacement of $h$ in $Q'$, for each $Q'\in \hcQ_{n+l_i}(F_Q)$. Then
		\[
		\big|\mcE^{(F_{M,Q})}(h)-\mcE^{(F_{M,Q},\omega)}(h_\omega)\big|\leq C\,\varepsilon_i\,\mu^{(\hF_M)}_{\<h\>}(F_{M,\mathcal{S}_Q}).
		\]
		
		\item[\rm (ii)] Let $h\in W^{1,2}(\hF_M)\cap C(\hF_M)$ be $\mcE^{(\hF_M,\omega)}$-harmonic in $\operatorname{int}_M(F_{M,\mathcal{S}_Q})$. Let $h_*\in W^{1,2}(F_{M,Q})$ be the function whose restriction to $F_{M,Q'}$ is the $\mcE^{(F_{M,Q'})}$-harmonic replacement of $h$ in $Q'$, for each $Q'\in \hcQ_{n+l_i}(F_Q)$. Then
		\[
		\big|\mcE^{(F_{M,Q},\omega)}(h)-\mcE^{(F_{M,Q})}(h_*)\big|\leq C\,\varepsilon_i\,\mu^{(\hF_M,\omega)}_{\<h\>}(F_{M,\mathcal{S}_Q}).
		\]
	\end{enumerate}
\end{lemma}
\begin{proof}
	(i). The cube $Q\in \hcQ_n(\hF)$ is $(\mathscr{L},k,\varepsilon)_i$-good for $\omega$, and $h$ is $\mcE^{(\hF_M)}$-harmonic in $\operatorname{int}_M(F_{M,\mathcal{S}_Q})$. We write $\nu:=\mu^{(\hF_M)}_{\<h\>}$.
	
	\smallskip
	
	\noindent(\emph{Decomposition of $Q$}). We define families of cubes $\mathscr{G}_j,\mathscr{B}_j\subset \hcQ_{n+l_i-l_j}(F_Q)$ for $j=i,i-1,\cdots,0$ by backward induction. Let $\mathscr{G}_i=\{Q\}$ and $\mathscr{B}_i=\emptyset$. For $1\leq j\leq i$, let $\mathscr{G}_{j-1}$ be the family of all $(\mathscr{L},k,\varepsilon)_{j-1}$-good cubes in $\bigcup_{Q^*\in \mathscr{G}_j}\hcQ_{n+l_i-l_{j-1}}(F_{Q^*})$, and let $\mathscr{B}_{j-1}$ be the family of all $(\mathscr{L},k,\varepsilon)_{j-1}$-bad cubes in the same union. Every cube of $\mathscr{G}_j$ is $(\mathscr{L},k,\varepsilon)_j$-good. Every cube of $\hcQ_{n+l_i}(F_Q)$ either belongs to $\mathscr{G}_0$ or is contained in exactly one cube of $\bigcup_{j=0}^{i-1}\mathscr{B}_j$.
	
	\smallskip
	
	\noindent(\emph{Energy of the bad cubes}). Let $1\leq j\leq i$ and $Q^*\in \mathscr{G}_j$, and write $n^*=n+l_i-l_j$ and $n'=n+l_i-l_{j-1}$. Since $Q^*$ is $(\mathscr{L},k,\varepsilon)_j$-good, no two of the bad cubes in $\hcQ_{n'}(F_{Q^*})$ are well separated. 
	By Remark \ref{remark62}(iii), there is $x^*\in F_{M,Q^*}$ such that all these bad cubes are contained in $B(x^*,5\sqrt{d}L_F^{-n'})$.  The ball $B_{\hF_M}(x^*,L_F^{-n^*})$ is contained in $\operatorname{int}_M(F_{M,\mathcal{S}_{Q^*}})\subset \operatorname{int}_M(F_{M,\mathcal{S}_Q})$, where $h$ is harmonic. By Proposition \ref{propA2}(ii) with $a\equiv 1$, $r_0=L_F^{-n^*}$ and $\delta=5\sqrt{d}L_F^{-(l_j-l_{j-1})}$,
	\[
	\nu\Big(\bigcup_{Q'\in \mathscr{B}_{j-1},\,Q'\subset Q^*}F_{M,Q'}\Big)\leq C_1e^{-c(l_j-l_{j-1})}\,\nu\big(F_{M,\mathcal{S}_{Q^*}}\big),
	\]
	where $C_1,c$ depend only on $F$ and $\Lambda$. This also holds when $\delta\geq 1$ if $C_1$ is large. Each cube of $\hcQ_{n^*}(\hF)$ belongs to $\mathcal{S}_{Q^*}$ for at most $3^d$ cubes $Q^*$, and $F_{M,\mathcal{S}_{Q^*}}\subset F_{M,\mathcal{S}_Q}$ for $Q^*\subset Q$. We sum over $Q^*\in \mathscr{G}_j$ and get
	\begin{equation}\label{eqn61}
		\nu\Big(\bigcup_{Q'\in \mathscr{B}_{j-1}}F_{M,Q'}\Big)\leq 3^dC_1e^{-c(l_j-l_{j-1})}\,\nu\big(F_{M,\mathcal{S}_Q}\big)\qquad\hbox{for }1\leq j\leq i.
	\end{equation}
	
	\smallskip
	
	\noindent(\emph{Comparison on the bad cubes}). Let $Q'\in \hcQ_{n+l_i}(F_Q)$. By the minimality of the harmonic replacement and by $\mcE^{(F_{M,Q'},\omega)}\leq \Lambda\mcE^{(F_{M,Q'})}$,
	\begin{equation}\label{eqn62}
		\big|\mcE^{(F_{M,Q'})}(h)-\mcE^{(F_{M,Q'},\omega)}(h_\omega)\big|\leq \mcE^{(F_{M,Q'})}(h)+\mcE^{(F_{M,Q'},\omega)}(h)\leq (1+\Lambda)\,\nu(F_{M,Q'}).
	\end{equation}
	
	\smallskip
	
	\noindent(\emph{Comparison on the good cubes}). Let $Q'\in \mathscr{G}_0$. Then $Q'\in \hcQ_{n+l_i}(\hF)$ is $(\mathscr{L},k,\varepsilon)_0$-good, $M=m_k+(n+l_i)$, and $h$ is $\mcE^{(\hF_M)}$-harmonic in $\operatorname{int}_M(F_{M,\mathcal{S}_{Q'}})$. By {\rm (G1)},
	\begin{equation}\label{eqn63}
		\big|\mcE^{(F_{M,Q'})}(h)-\mcE^{(F_{M,Q'},\omega)}(h_\omega)\big|\leq \varepsilon\,\nu(F_{M,\mathcal{S}_{Q'}}).
	\end{equation}
	
	\smallskip
	
	\noindent(\emph{Conclusion}). We have $\mcE^{(F_{M,Q})}(h)=\sum_{Q'\in \hcQ_{n+l_i}(F_Q)}\mcE^{(F_{M,Q'})}(h)$ and the same identity for $\mcE^{(F_{M,Q},\omega)}(h_\omega)$. We use \eqref{eqn62} for the cubes $Q'$ that are contained in a cube of $\bigcup_{j=0}^{i-1}\mathscr{B}_j$, and \eqref{eqn63} for $Q'\in \mathscr{G}_0$. By \eqref{eqn61},
	\begin{equation}\label{eqn64}
		\big|\mcE^{(F_{M,Q})}(h)-\mcE^{(F_{M,Q},\omega)}(h_\omega)\big|\leq \Big(3^d\varepsilon+3^d(1+\Lambda)C_1\sum_{j=1}^ie^{-c(l_j-l_{j-1})}\Big)\nu\big(F_{M,\mathcal{S}_Q}\big).
	\end{equation}
	This establishes (i) with $C=3^d(1+\Lambda)(1+C_1)$.
	
	\medskip
	
	(ii). The proof is the same, with the following changes. We use $\nu:=\mu^{(\hF_M,\omega)}_{\<h\>}$, and Proposition \ref{propA2}(ii) is applied to the form $\mcE^{(\hF_M,\omega)}$. In \eqref{eqn62} we use $\mcE^{(F_{M,Q'})}(h_*)\leq \mcE^{(F_{M,Q'})}(h)\leq \Lambda\,\mcE^{(F_{M,Q'},\omega)}(h)$. In \eqref{eqn63} we use {\rm (G2)}.
\end{proof}

Next, we consider the probability that a cube is bad. For $\mathscr{L}$, $k$, $\varepsilon$ as above and $i\geq 0$,  we set
\[
\delta_i=\delta_i(\mathscr{L},k,\varepsilon):=\sup\big\{\bP\big(Q\hbox{ is }(\mathscr{L},k,\varepsilon)_i\hbox{-bad}\big):\,n\geq 0,\ Q\in \hcQ_n(\hF)\big\}.
\]
Note that $\delta_0$ does not depend on $\mathscr{L}$.

\begin{lemma}\label{lemma64}
	For each $\varepsilon>0$ we have $\lim_{k\to\infty}\delta_0(\mathscr{L},k,\varepsilon)=0$.
\end{lemma}

\begin{proof}
The proof uses {\rm (A1)}. We first show that $\delta_0$ is the maximum of $\bP\big(Q\hbox{ is }(\mathscr{L},k,\varepsilon)_0\hbox{-bad}\big)$ over finitely many cubes $Q$ in  $\hcQ_0(\hF)$. For $n\geq 0$ and $Q\in \hcQ_n(\hF)$, let $\mathcal{T}_Q$ be the set of $v\in \{-1,0,1\}^d$ such that $Q+L_F^{-n}v\in \hcQ_n(\hF)$, and we call $\mathcal{T}_Q$ the type of $Q$. There are finitely many types, and for each $Q\in\hcQ_n(\hF)$ with $n\geq 0$,  the cube $L_F^nQ\in \hcQ_0(\hF)$ has the same type as $Q$.  Hence, for each type $\mathcal{T}$ that occurs,  we can find a cube $Q_{\mathcal{T}}\in \hcQ_0(\hF)$ of type $\mathcal{T}$.   Then, for each $Q\in \hcQ_n(\hF)$ of type $\mathcal{T}$, there is a translation $\psi$ of $\R^d$ that maps $L_F^{m_k}Q_{\mathcal{T}}$ onto $L_F^{m_k+n}Q$ and that maps $L_F^{m_k}Q'$ onto a cube $L_F^{m_k+n}Q''$ with $Q''\in \mathcal{S}_Q$, for each $Q'\in \mathcal{S}_{Q_{\mathcal{T}}}$. Let $\omega'$ be an environment with $\omega'_{\wh Q}=\omega_{\psi(\wh Q)}$ for each $\wh Q\in \hcQ_0(\hF)$ contained in $L_F^{m_k}\bigcup\mathcal{S}_{Q_{\mathcal{T}}}$. By Remark \ref{remark62}(i), $Q$ is $(\mathscr{L},k,\varepsilon)_0$-good for $\omega$ if and only if $Q_{\mathcal{T}}$ is $(\mathscr{L},k,\varepsilon)_0$-good for $\omega'$. By {\rm (A1)},
	\[
	\bP\big(Q\hbox{ is }(\mathscr{L},k,\varepsilon)_0\hbox{-bad}\big)=\bP\big(Q_{\mathcal{T}}\hbox{ is }(\mathscr{L},k,\varepsilon)_0\hbox{-bad}\big).
	\]
	So $\delta_0$ is a maximum over finitely many cubes $Q_{\mathcal{T}}\in \hcQ_0(\hF)$.
	
	  Let $Q\in \hcQ_0(\hF)$ and $\omega\in \Omega_1$. By Lemma \ref{lemma61}, $\mcE^{(F_{m_k,Q'},\omega)}$ is Mosco convergent to $\mcE^{(F_{Q'})}$ as $k\to\infty$ for each $Q'\in \mathcal{S}_Q$. By \cite[Theorem 1.1]{CaoChen1}, $\mcE^{(F_{m_k,Q'})}$ is Mosco convergent to $\mcE^{(F_{Q'})}$ as well. It follows from \cite[Theorem 6.2 and Corollary 5.13]{CaoChen1} that $Q$ is $(\mathscr{L},k,\varepsilon)_0$-good for $\omega$ for all large $k$. In particular, conditions {\rm (A1)} and {\rm (A3)} of \cite[Corollary 5.13]{CaoChen1} are verified in the same way as there, and condition {\rm (A2)} of \cite[Corollary 5.13]{CaoChen1} is a consequence of Proposition \ref{prop:4.12} and Corollary \ref{coro415}. Since $\bP(\Omega_1)=1$, the dominated convergence theorem gives $\lim_{k\to\infty}\bP\big(Q\hbox{ is }(\mathscr{L},k,\varepsilon)_0\hbox{-bad}\big)=0$.
\end{proof}

\begin{lemma}\label{lemma65}
	Let $C,c$ be the constants of Lemma \ref{lemma63}. For each $\varepsilon>0$ there are $\varepsilon_0>0$, an integer $k\geq 1$ and a sequence of integers $\mathscr{L}=\{l_i:i\geq 0\}$ with $0=l_0<l_1<l_2<\cdots$ such that 
	\begin{equation}\label{eqn65}
		C\,\varepsilon_0+C\,\sum_{i=1}^\infty e^{-c(l_i-l_{i-1})}<\varepsilon
	\end{equation}
	and
	\begin{equation}\label{eqn66}
		\sum_{i=0}^\infty m_F^{l_{i+1}-l_i}\,\delta_i(\mathscr{L},k,\varepsilon_0)<\infty.
	\end{equation}
\end{lemma}

\begin{proof}
	The proof uses {\rm (A2)}.
	
	\smallskip
	
	\noindent(\emph{Choice of the parameters}). Let $\varepsilon_0=\frac{\varepsilon}{2C}$. Choose $\beta\in \N$ so large that  $C\sum_{i=1}^\infty e^{-c\beta i}<\varepsilon/2$, and let $l_i=\frac{i(i+1)}{2}\beta$. Then $l_i-l_{i-1}=i\beta$ for $i\geq 1$, and \eqref{eqn65} holds. 
	By Lemma \ref{lemma64} we can choose $k$ so large that 
	\begin{equation}\label{eqn67}
		\delta_0(\mathscr{L},k,\varepsilon_0)\leq m_F^{-8\beta}\ \hbox{and}
		\  C_\alpha L_F^{-\kappa(m_k+l_{i-1})} 
		\leq \frac12 m_F^{-(6i+8)\beta}\ \hbox{ for }i\in\N,
	\end{equation}
where $C_\alpha$ and $\kappa$ are the constants of {\rm (A2)}, and $(m_k)_{k\geq 1}$ is the subsequence in Proposition \ref{prop51}. The second condition can be satisfied for all $i\in\N$ at once, because $l_{i-1}=\frac{i(i-1)}2\beta$ grows quadratically in $i$, so that $\sup_{i\geq1}m_F^{(6i+8)\beta}L_F^{-\kappa l_{i-1}}<\infty$.
	
	\smallskip 
	
	\noindent(\emph{A recursive inequality}). Let $i\geq 1$, $n\geq 0$ and $Q\in \hcQ_n(\hF)$, and write $n'=n+l_i-l_{i-1}$. If $Q$ is $(\mathscr{L},k,\varepsilon_0)_i$-bad, then there are two well separated cubes $Q',Q''\in \hcQ_{n'}(F_Q)$ that are both $(\mathscr{L},k,\varepsilon_0)_{i-1}$-bad. There are $m_F^{i\beta}$ cubes in $\hcQ_{n'}(F_Q)$. By Remark \ref{remark62}(i), the event that $Q'$ is $(\mathscr{L},k,\varepsilon_0)_{i-1}$-bad belongs to $\mathscr{F}_{\mathcal{A}'}$, where $\mathcal{A}'$ is the set of cubes of $\hcQ_0(\hF)$ contained in $L_F^{m_k+n'+l_{i-1}}\bigcup\mathcal{S}_{Q'}$. The same holds for $Q''$ with a set $\mathcal{A}''$. Since $Q'$ and $Q''$ are well separated, the distance between $\bigcup \mathcal{A}'$ and $\bigcup\mathcal{A}''$ is at least $L_F^{m_k+l_{i-1}}$. By {\rm (A2)},
	\begin{equation}\label{eqn68}
		\delta_i\leq m_F^{2i\beta}\big(\delta_{i-1}^2+C_\alpha L_F^{-\kappa(m_k+l_{i-1})}\big)\qquad\hbox{for }i\geq 1.
	\end{equation}
	
	\smallskip
	
    Next, we claim that $\delta_i\leq m_F^{-4(i+2)\beta}$ for $i\geq 0$. For $i=0$ this is  the first inequality of \eqref{eqn67}. Let $i\geq 1$ and assume the claim for $i-1$. Then $m_F^{2i\beta}\delta_{i-1}^2\leq m_F^{-(6i+8)\beta}\leq \frac12m_F^{-4(i+2)\beta}$, and by \eqref{eqn67}, 
     $m_F^{2i\beta}C_\alpha L_F^{-\kappa(m_k+l_{i-1})}\leq \frac12m_F^{-4(i+2)\beta}$. So the claim follows from \eqref{eqn68}. 
    
    Finally, \eqref{eqn66} holds because $\sum_{i=0}^\infty m_F^{(i+1)\beta}m_F^{-4(i+2)\beta}<\infty$.
\end{proof}

The next proposition is the main step of the proof of Theorem \ref{thm}.

\begin{proposition}\label{prop66}
	Let  $C_0$ be the constant of Proposition \ref{prop51}. There is an event $\Omega_2\in \mathscr{F}$ with $\bP(\Omega_2)=1$ such that, for each $\omega\in \Omega_2$,
	\[
	\lim_{m\to\infty}\mathfrak{Cap}\big(\mcE^{(\hF_m,\omega)}\big)= C_0\,\mathfrak{Cap}\big(\mcE^{(\hF)}\big)\qquad\hbox{pointwise on }\mathbb{K}.
	\]
\end{proposition}

\begin{proof}
	The proof uses {\rm (A1)} and {\rm (A2)}. Recall that we assume $C_0=1$; see the paragraph after Lemma \ref{lemma61}.
	
	 Since $\mathbb{K}$ is countable, it suffices to consider one pair $(\mcK_1,\mcK_2)\in \mathbb{K}$. Let $n\in\Z$ be such that $\mcK_1,\mcK_2\subset \hcQ_n(\hF)$. Let $K=F_{\mcK_1}$ and $U=\hF\setminus F_{\hcQ_n(\hF)\setminus \mcK_2}$. For $m\geq n^+ $, let $K_m=F_{m,\mcK_1}$ and $U_m=\hF_m\setminus F_{m,\hcQ_n(\hF)\setminus \mcK_2}$. By Corollary \ref{coro:4.13} and Proposition \ref{prop417},
	\begin{equation}\label{eqn69}
		\lim_{m\to\infty}\capa_{\mcE^{(\hF_m)}}(K_m,U_m)=\capa_{\mcE^{(\hF)}}(K,U).
	\end{equation}
	We compare $\capa_{\mcE^{(\hF_m,\omega)}}(K_m,U_m)$ with $\capa_{\mcE^{(\hF_m)}}(K_m,U_m)$. Fix $\varepsilon\in (0,1)$.
	
	\smallskip
	
	\noindent(\emph{Choice of the parameters}). Choose $\varepsilon_0$, $k$ and $\mathscr{L}$ by Lemma \ref{lemma65}, so that \eqref{eqn65} and \eqref{eqn66} hold. Let $c_1,c_2$ be the constants of Proposition \ref{propositionA3}(ii) for the pair $(\mcK_1,\mcK_2)$. Choose $N\geq n^+ $ so large that $4c_2(3\sqrt{d}L_F^{-N})^{c_1}\leq \varepsilon/\Lambda$.   Recall that for $n\in\Z$ and $\mathcal{A}\subset\hcQ_n$, the notation $\cup\mathcal{A}$ stands for $\cup_{Q\in\mathcal{A}}Q$.
	Let  
	\[
	\mathcal{D}_N:=\big\{Q\in \hcQ_N(\hF):\, \cup\mathcal{S}_Q\subset 	\cup(\mcK_2\setminus\mcK_1) \big\} 
	\]
	and $D_{N,m}:=F_{m,\mathcal{D}_N}$ for $m\geq N$. We record two properties of $\mathcal{D}_N$.
	
	First, let $x\in U_m\setminus K_m$ with $\rho(x,K_m)\geq 3\sqrt{d}L_F^{-N}$ and $\rho(x,\hF_m\setminus U_m)\geq 3\sqrt{d}L_F^{-N}$, and let $Q\in \hcQ_N(\hF)$ with $x\in Q$. Then $F_{m,\mathcal{S}_Q}\subset B(x,3\sqrt{d}L_F^{-N})\cap\hF_{m}\subset U_m\setminus K_m{ \subset F_{m,\mcK_2\setminus\mcK_1}}$.  Note that each $\mathcal{S}_Q\subset \hcQ_N(\hF)=\hcQ_N(\hF_m)$. This implies $\bigcup\mathcal{S}_Q\subset\bigcup(\mcK_2\setminus\mcK_1)$, 	and so $Q\in \mathcal{D}_N$.  
		
    Second, let $n'\geq N$ and $Q\in \hcQ_{n'}(F_{\mathcal{D}_N})$. Let $Q^*\in\mathcal{D}_N$ with $Q\subset Q^*$.  Then
    \[
    F_{m,\mathcal{S}_Q}\subset F_{m,\mathcal{S}_{Q^*}}\subset F_{m,\mcK_2\setminus\mcK_1}
    \]
    Note that $U_m\setminus K_m=\operatorname{int}_m(F_{m,\mcK_2\setminus\mcK_1})$. It follows that
   	\begin{equation}\label{eqn610}
	\operatorname{int}_m(F_{m,\mathcal{S}_Q})\subset U_m\setminus K_m. 
	\end{equation}

	\smallskip
	
	\noindent(\emph{All cubes are eventually good}). For $m\geq m_k+N$ let $i=i(m)\geq 0$ be the integer with $l_i\leq m-m_k-N<l_{i+1}$, and let $n(m):=m-m_k-l_i$. Then $N\leq n(m)<N+l_{i+1}-l_i$. Let $\Omega^{(m)}$ be the event that every $Q\in \hcQ_{n(m)}(\hF)$ with $Q\subset\bigcup\mathcal{D}_N$ is $(\mathscr{L},k,\varepsilon_0)_{i(m)}$-good. There are $m_F^{n(m)-N}\,\#\mathcal{D}_N$ such cubes. Hence
	\begin{align*}
		\sum_{m=m_k+N}^\infty\bP\big(\Omega\setminus\Omega^{(m)}\big)&\leq \#\mathcal{D}_N\sum_{i=0}^\infty\ \sum_{m=m_k+N+l_i}^{m_k+N+l_{i+1}-1}m_F^{m-m_k-N-l_i}\,\delta_i(\mathscr{L},k,\varepsilon_0)\\
		&\leq \#\mathcal{D}_N\sum_{i=0}^\infty m_F^{l_{i+1}-l_i}\,\delta_i(\mathscr{L},k,\varepsilon_0)<\infty
	\end{align*}
	by \eqref{eqn66}. By the Borel--Cantelli lemma, there is an event $\Omega_{\varepsilon}$ with $\bP(\Omega_{\varepsilon})=1$ such that each $\omega\in \Omega_\varepsilon$ belongs to $\Omega^{(m)}$ for all but finitely many $m$.
	
	\smallskip
	
	\noindent(\emph{Lower bound}). Let $\omega\in \Omega^{(m)}$, with $m\geq m_k+N$, and write $i=i(m)$. Let $h_{m,\omega}\in W^{1,2}(\hF_m)$ be the function that is $1$ on $K_m$, $0$ on $\hF_m\setminus U_m$ and $\mcE^{(\hF_m,\omega)}$-harmonic in $U_m\setminus K_m$. It is continuous by Lemma \ref{lemma35} and the regularity of the boundary points, as in the proof of Proposition \ref{prop417}. Let $\wh h\in W^{1,2}(\hF_m)$ be the function that equals $h_{m,\omega}$ on $\hF_m\setminus D_{N,m}$ and whose restriction to $F_{m,Q'}$ is the $\mcE^{(F_{m,Q'})}$-harmonic replacement of $h_{m,\omega}$ in $Q'$, for each $Q'\in \hcQ_{m-m_k}(F_{\mathcal{D}_N})$. Then $\wh h=1$ on $K_m$ and $\wh h=0$ on $\hF_m\setminus U_m$.  Note that $n(m)\geq N$. By \eqref{eqn610}, $h_{m,\omega}$ is $\mcE^{(\hF_m,\omega)}$-harmonic in $\operatorname{int}_m(F_{m,\mathcal{S}_Q})$ for each 
	$Q\in \hcQ_{n(m)}(F_{\mathcal{D}_N})$.
	We apply Lemma \ref{lemma63}(ii) to each such $Q$, and use \eqref{eqn65}. Then with $\nu_\omega:=\mu^{(\hF_m,\omega)}_{\<h_{m,\omega}\>}$, and with the sums taken over $Q\in\hcQ_{n(m)}(F_{\mathcal{D}_N})$,
	\begin{align*}
		\capa_{\mcE^{(\hF_m)}}(K_m,U_m)&\leq \mcE^{(\hF_m)}(\wh h)=\mu^{(\hF_m)}_{\<\wh{h}\>}\big(\hF_m\setminus D_{N,m}\big)+\sum_{Q}\mcE^{(F_{m,Q})}(\wh h)\\
		&\leq \Lambda\,\nu_\omega\big((U_m\setminus K_m)\setminus D_{N,m}\big)+\sum_{Q}\Big(\mcE^{(F_{m,Q},\omega)}(h_{m,\omega})+\varepsilon\,\nu_\omega(F_{m,\mathcal{S}_Q})\Big)\\
		&\leq \big(1+(3^d+1)\varepsilon\big)\,\mcE^{(\hF_m,\omega)}(h_{m,\omega})\\
		&=\big(1+(3^d+1)\varepsilon\big)\,\capa_{\mcE^{(\hF_m,\omega)}}(K_m,U_m).
	\end{align*}
	In the third line, we used Proposition \ref{propositionA3}(ii) and the choice of $N$ for the first term. For the last term, we used that each cube belongs to at most $3^d$ of the families $\mathcal{S}_Q$.
	
	\smallskip
	
	\noindent(\emph{Upper bound}). Let $\omega\in \Omega^{(m)}$, with $m\geq m_k+N$. Let $h_m\in W^{1,2}(\hF_m)$ be the function that is $1$ on $K_m$, $0$ on $\hF_m\setminus U_m$ and $\mcE^{(\hF_m)}$-harmonic in $U_m\setminus K_m$. Let $\check h\in W^{1,2}(\hF_m)$ be the function that equals $h_m$ on $\hF_m\setminus D_{N,m}$ and whose restriction to $F_{m,Q'}$ is the $\mcE^{(F_{m,Q'},\omega)}$-harmonic replacement of $h_m$ in $Q'$, for each $Q'\in \hcQ_{m-m_k}(F_{\mathcal{D}_N})$. The same computation, with Lemma \ref{lemma63}(i) and Proposition \ref{propositionA3}(ii) for $a\equiv 1$, gives
	\[
	\capa_{\mcE^{(\hF_m,\omega)}}(K_m,U_m)\leq \mcE^{(\hF_m,\omega)}(\check h)\leq \big(1+(3^d+1)\varepsilon\big)\,\capa_{\mcE^{(\hF_m)}}(K_m,U_m).
	\]
	
	\smallskip
	
	\noindent(\emph{Conclusion}). Let $\omega\in\bigcap_{j\geq 2}\Omega_{1/j}$. By the above lower and upper bounds and \eqref{eqn69}, for each $j\geq 2$,
	\begin{align*}
	\frac{\capa_{\mcE^{(\hF)}}(K,U)}{1+(3^d+1)/j}&\leq \liminf_{m\to\infty}\capa_{\mcE^{(\hF_m,\omega)}}(K_m,U_m)\\
	&\leq \limsup_{m\to\infty}\capa_{\mcE^{(\hF_m,\omega)}}(K_m,U_m)\leq \big(1+\tfrac{3^d+1}{j}\big)\capa_{\mcE^{(\hF)}}(K,U).
	\end{align*}
	We let $j\to\infty$, and the proposition follows.
\end{proof}

Now we can present the proof of Theorem \ref{thm}.

\medskip

\begin{proof}[Proof of Theorem \ref{thm}]
	Let $C_0$ be the constant of Proposition \ref{prop51} and let $\Omega_2$ be the event of Proposition \ref{prop66}. Fix $\omega\in \Omega_2$. By Propositions \ref{prop66} and \ref{prop417}, $\mcE^{(\hF_m,\omega)}$ is Mosco convergent to $C_0\,\mcE^{(\hF)}$ as $m\to\infty$. The diffusion associated with $(C_0\,\mcE^{(\hF)},\mcF^{(\hF)})$ on $L^2(\hF;\mu)$ is $(X^{(\hF)}_{C_0t})_{t\geq 0}$. Let $x_m\in \hF_m$ and $x\in \hF$ with $\lim_{m\to\infty}x_m=x$. Every subsequence of $(m)_{m\geq 0}$ has a further subsequence along which the law of $X^{(\hF_m,\omega)}$ under $\bP^{(\hF_m,\omega)}_{x_m}$ converges weakly, by Proposition \ref{prop:4.8}. The limit is the law of the diffusion associated with the Mosco limit, started at $x$. It is the law of $(X^{(\hF)}_{C_0t})_{t\geq 0}$ under $\bP^{(\hF)}_x$, and does not depend on the subsequence. This proves the theorem. The constant $C_0$ is unique, because it is determined by the limit in Proposition \ref{prop66}. The bounds on $C_0$ are given in Proposition \ref{prop67} below.
\end{proof}

\begin{proposition}\label{prop67}
	The constant $C_0$ of Theorem \ref{thm} satisfies $\big(\bE[\omega_Q^{-1}]\big)^{-1}\leq C_0\leq \bE[\omega_Q]$ for each $Q\in \hcQ_0(\hF)$.
\end{proposition}
\begin{proof}
	By {\rm (A1)}, applied to a translation of $\R^d$, the coordinates $\omega_Q$, $Q\in\hcQ_0(\hF)$, have the same law. Fix $(\mcK_1,\mcK_2)\in\mathbb{K}$ with $\mcK_1\neq\emptyset$, and let $n$, $K$, $U$, $K_m$, $U_m$ be as in the proof of Proposition \ref{prop66}. For $m\geq n^+ $ and $f,g\in W^{1,2}(\hF_m)$ let
	\[
	\fe_{m,Q}(f,g):=\frac{L_F^{(d_w-d_f)m}}{2}\int_Q\nabla (f\circ\mathcal{R}^m)(x)\cdot\nabla (g\circ\mathcal{R}^m)(x)\,\mu_0(dx),\qquad \fe_{m,Q}(f):=\fe_{m,Q}(f,f),
	\]
	so that $\mcE^{(\hF_m,\omega)}(f)=\sum_{Q\in \hcQ_0(\hF)}\omega_Q\,\fe_{m,Q}(f)$. Let $\mathscr{V}_m$ be the set of $f\in W^{1,2}(\hF_m)$ with $f=1$ $\mu_m$-a.e. on $K_m$ and $f=0$ $\mu_m$-a.e. on $\hF_m\setminus U_m$, and let $h_m\in \mathscr{V}_m$ be the function that is $\mcE^{(\hF_m)}$-harmonic in $U_m\setminus K_m$. Write $\capa_m(\omega):=\capa_{\mcE^{(\hF_m,\omega)}}(K_m,U_m)$ and $\capa_m(1):=\capa_{\mcE^{(\hF_m)}}(K_m,U_m)=\mcE^{(\hF_m)}(h_m)$.
	
	\noindent(\emph{Upper bound}). Since $h_m\in\mathscr{V}_m$, we have $\capa_m(\omega)\leq \sum_{Q}\omega_Q\,\fe_{m,Q}(h_m)$. The function $h_m$ does not depend on $\omega$. Hence $\bE[\capa_m(\omega)]\leq \bE[\omega_Q]\,\capa_m(1)$.
	
	\noindent(\emph{Lower bound}). Let $f\in\mathscr{V}_m$. Then $f-h_m$ vanishes on $K_m\cup(\hF_m\setminus U_m)$, so $\mcE^{(\hF_m)}(h_m,f-h_m)=0$. By the Cauchy--Schwarz inequality, first for each $\fe_{m,Q}$ and then for the sum over $Q$,
	\[
	\capa_m(1)=\sum_{Q}\fe_{m,Q}(h_m,f)\leq \Big(\sum_{Q}\omega_Q^{-1}\fe_{m,Q}(h_m)\Big)^{1/2}\Big(\sum_{Q}\omega_Q\,\fe_{m,Q}(f)\Big)^{1/2}.
	\]
	By taking the square on both sides, taking the infimum over $f\in\mathscr{V}_m$ and rearranging the terms, we get 
	\[
	\capa_m(1)^2\capa_m(\omega)^{-1}\leq\sum_{Q}\omega_Q^{-1}\fe_{m,Q}(h_m).
	\]
	This implies $\capa_m(1)^2\,\bE[\capa_m(\omega)^{-1}]\leq \bE[\omega_Q^{-1}]\,\capa_m(1)$.
	
	\noindent(\emph{Limit}). By Corollary \ref{coro:4.13} and Proposition \ref{prop417}, $\lim_{m\to\infty}\capa_m(1)=\capa_{\mcE^{(\hF)}}(K,U)=:\capa$. We have $\capa>0$, since otherwise the function $h\in\mcF^{(\hF)}$ of the proof of Proposition \ref{prop417} would have zero energy, and it would be constant by the irreducibility of $(\mcE^{(\hF)},\mcF^{(\hF)})$. By Proposition \ref{prop66}, $\lim_{m\to\infty}\capa_m(\omega)=C_0\,\capa$ $\bP$-a.s. Moreover, $\Lambda^{-1}\capa_m(1)\leq\capa_m(\omega)\leq \Lambda\capa_m(1)$. By the dominated convergence theorem, $C_0\,\capa\leq \bE[\omega_Q]\,\capa$ and $(C_0\,\capa)^{-1}\leq \bE[\omega_Q^{-1}]\,\capa^{-1}$.
\end{proof}

\color{black}
\appendix
\renewcommand{\appendixname}{Appendix~\Alph{section}}
\section{Estimates of Energy Measures}\label{secA}
In this appendix, we prove two estimates of energy measures, which are used in Section \ref{sec6}. 

First, we establish a power-law decay estimate for the energy measure of harmonic functions on concentric balls.
For its proof we need a lemma about the connectivity of GSCs. We write 
\[
\begin{aligned}
\mathcal{S}_Q&=\{Q'\in\hcQ_n(\hF):Q'\cap Q\neq\emptyset\}\quad\hbox{ for }Q\in\hcQ_n(\hF),\\
\mathcal{S}_{m,Q}&=\{Q'\in\hcQ_n(\hF_m):Q'\cap Q\neq\emptyset\}\quad\hbox{ for }Q\in\hcQ_n(\hF_m),m\geq 0.
\end{aligned}
\]

\begin{lemma}\label{lemmaA1}
\begin{enumerate}
\item[\rm (i)] Let $x\in \hF$, $n\in\mathbb{Z}$ and $Q\in \hcQ_n(\hF)$ with $x\in F_Q$. Then, there is an open neighborhood $U$ in $\hF$ of $x$ such that $\rho(U,\hF\setminus F_{\mathcal{S}_Q})>0$, $F_{\mathcal{S}_Q}\setminus U$ is connected and $B_{\hF}(x,cL_F^{-n})\subset U\subset B_{\hF}(x,CL_F^{-n})$ for some $c,C\in (0,\infty)$ depending only on $F$. 

\item[\rm (ii)] Let $m\geq 0$, $x\in \hF_m$, $n\in \mathbb{Z}$ and $Q\in \hcQ_n(\hF_m)$ with $x\in F_{m,Q}$. Then, there is an open neighborhood $U$ in $\hF_m$ of $x$ such that $\rho(U,\hF_m\setminus F_{m,\mathcal{S}_{m,Q}})>0$, $F_{m,\mathcal{S}_{m,Q}}\setminus U$ is connected and $B_{\hF_m}(x,cL_F^{-n})\subset U\subset B_{\hF_m}(x,CL_F^{-n})$ for some $c,C\in (0,\infty)$ depending only on $F$. 
\end{enumerate}
\end{lemma}
\begin{proof}
We prove (i), and the proof of (ii) is the same.  Let 
\[
E=\big\{y=(y_1,\cdots,y_d)\in \R^d:\hbox{ there is at most one }i\in \{1,\cdots,d\}\hbox{ such that }y_i\notin\{0,1\}\big\}
\]  
be the union of edges of the unit cube $F_0$. The set $E$ is connected, and $E\subset F$ by the (Borders included) condition. Let 
\[
E^*=\bigcup_{Q'\in \hcQ_1(F),\, Q'\cap E\neq\emptyset}F_{Q'},
\]   
be the union of $1$-cells that are attached to $E$, then $E^*$ is also connected and $E^*\subset F$. In addition, we let 
\[D:=(-\frac{1}{2},\frac{3}{2})^d\]
be the open $1/2$-neighborhood of $F_0$ in $l^\infty$ distance of $\R^d$. 

Recall that $\Psi_Q$ is the orientation preserving affine map that maps $F_0$ to $Q$. We choose the neighborhood $U$ of $x$ according to the following rule. 

If $\rho\big(x,\Psi_Q(E^*)\big)>L_F^{-n-1}$, we let 
\[
U=(\Psi_Q(D)\cap F_{\mathcal{S}_Q})\setminus \big(\bigcup_{Q'\in \mathcal{S}_Q}\Psi_{Q'}(E^*)\big).
\]
Then $F_{\mathcal{S}_Q}\setminus U$ is a union of half cells and $\Psi_{Q'}(E^*)$, $Q'\in \mathcal{S}_Q$, and $F_{\mathcal{S}_Q}\setminus U$ is connected by {\rm (SC2)} and {\rm (SC3)}. In addition, $B_{\hF}(x,L_F^{(-n-1)})\subset U\subset F_{\mathcal{S}_Q}\subset B_{\hF}(x,2\sqrt{d}L_F^{(-n)})$ and $\rho(U,\hF\setminus F_{\mathcal{S}_Q})\geq 2^{-1}L_F^{-n}$.  

If $\rho\big(x,\Psi_Q(E^*)\big)\leq L_F^{-n-1}$, then we can find a line segment of the form \[L:=\{y\in \R^d:\hbox{ there is }i\in \{1,2,\cdots,d\}\hbox{ such that }y_i\in [0,1]\hbox{ and }y_j\in \{0,1\}\hbox{ for }j\neq i\}\]
such that $\rho\big(x,F_{Q'}\big)\leq L_F^{-n-1}$ for some $Q'\in \hcQ_{n+1}(F_Q)$ with $Q'\cap \Psi_Q(L)\neq\emptyset$. Let $L^{(1/2)}$ be the $1/2$-neighborhood of $L$ in $\R^d$ with respect to the $l^\infty$ distance, and let 
\[
U=\Psi_Q(L^{(1/2)})\cap F_{\mathcal{S}_Q}.
\]
By the reflection argument in the proof of \cite[Lemma 4.4]{CaoChen1}, $F\cap [0,\frac{1}{2}]^d$ is connected. The set $F_{\mathcal{S}_Q}\setminus U$ is a union of copies of $F\cap [0,\frac{1}{2}]^d$, and it is connected. In addition, $B_{\hF}(x,L_F^{(-n-1)})\subset U\subset F_{\mathcal{S}_Q}\subset B_{\hF}(x,2\sqrt{d}L_F^{(-n)})$ and $\rho(U,\hF\setminus F_{\mathcal{S}_Q})\geq 2^{-1}L_F^{-n}$.  
\end{proof}

We also recall that the geodesic distance on $\hF$ is comparable with the Euclidean distance. Let
\[\rho_\gamma(x,y):=\inf\{|\gamma|:\gamma\text{ is a path connecting }x,y\text{ in }\hF\}\]
be the geodesic distance between $x,y$ in $\hF$. Then, there is $C_\gamma\in (1,\infty)$ such that 
\[
\rho(x,y)\leq \rho_\gamma(x,y)\leq C_\gamma \rho(x,y)\text{ for every }x,y\in \hF.
\]

\begin{proposition}\label{propA2}
\begin{enumerate}
\item[\rm (i)] Let $x_0\in \hF$, $r_0>0$, and let $h\in\mcF^{(\hF)}$ be such that $h$ is $\mcE^{(\hF)}$-harmonic in $B_{\hF}(x_0,r_0)$. Then, 
\[
\mu^{(\hF)}_{\<h\>}\big(B_{\hF}(x_0,\delta r_0)\big)\leq C\,\delta^c\; \mu^{(\hF)}_{\<h\>}\big(B_{\hF}(x_0,r_0)\big)\quad\hbox{ for }\delta\in (0,1),
\]
where $C,c$ depend only on $F$.

\item[\rm (ii)] Let $(\bar{\mcE}^{(\hF_m)},W^{1,2}(\hF_m))$ be the Dirichlet form introduced in Section \ref{sec3}. Let $m\geq 0$, $x_0\in \hF_m$, $r_0>0$, and let $h\in W^{1,2}(\hF_m)$ be such that $h$ is $\bar{\mcE}^{(\hF_m)}$-harmonic in $B_{\hF_m}(x_0,r_0)$. Then, 
\[
\bar{\mu}^{(\hF_m)}_{\<h\>}\big(B_{\hF_m}(x_0,\delta r_0)\big)\leq C\,\delta^c\,\bar{\mu}^{(\hF_m)}_{\<h\>}\big(B_{\hF_m}(x_0,r_0)\big)\quad\hbox{ for }\delta\in (0,1),
\]
where $C,c$ depend only on $F$ and $\Lambda$.
\end{enumerate}
\end{proposition}
\begin{proof}
(i). It suffices to show that there is $\delta_0\in (0,1)$ and $c_0\in (0,1)$ depending only on $F$ such that 
\begin{equation}\label{eqnA1}
\mu^{(\hF)}_{\<h\>}\big(B_{\hF}(x_0,\delta_0r_*)\big)\leq c_0\mu^{(\hF)}_{\<h\>}\big(B_{\hF}(x_0,r_*)\big)\quad\hbox{ for each }r_*\leq r_0.
\end{equation}
Then by iterating \eqref{eqnA1}, we get the desired estimate.

By the heat kernel estimates (Proposition \ref{prop26}) and \cite[Lemma 3.3]{KM}, the reverse Poincar\'e inequality holds for $h$: in particular, for $r\leq r_0/2$ and $a\in \R$, we have
\begin{equation}\label{eqnA2}
\mu^{(\hF)}_{\<h\>}\big(B_{\hF}(x_0,r)\big)\leq C_1r^{-d_w}\int_{B_{\hF}(x_0,2r)\setminus B_{\hF}(x_0,r)}|h(x)-a|^2\mu(dx).
\end{equation}

We fix $r\in (0,r_0/2]$ in \eqref{eqnA2}. By Lemma \ref{lemmaA1}, there are $c_2\in (0,1)$ depending only on $\hF$, a cube $Q\in \hcQ_n(\hF)$, $n\in \Z$, with $x_0\in F_Q$, and an open neighborhood $U$ of $x_0$ such that
\begin{eqnarray}
\label{eqnA3}&B_\hF(x_0,c_2r)\subset U\subset B_\hF(x_0,r),\\ 
\label{eqnA4}&\rho(U,\hF\setminus F_{\mathcal{S}_Q})>0\hbox{ and }F_{\mathcal{S}_Q}\setminus U\hbox{ is connected}. 
\end{eqnarray}
Next, by choosing a suitable geodesic ball centered at $x_0$ in $\hF$, we can find a closed neighborhood $K$ of $x_0$ in $\hF$ such that 
\begin{eqnarray}
\label{eqnA5}& B_{\hF}(x_0,2r)\subset K\subset B_{\hF}(x_0,C_2r),\\
\label{eqnA6}&K\setminus U\hbox{ is connected}, 
\end{eqnarray}
where $C_2\in (2,\infty)$ depends only on $\hF$. Here we use that $F_{\mathcal{S}_Q}\setminus U$ is connected. It implies that $K\setminus U$ is connected when $K$ is a large enough geodesic ball centered at $x_0$. Then \eqref{eqnA2}, together with \eqref{eqnA3} and \eqref{eqnA5}, implies that 
\begin{equation}\label{eqnA7}
\mu^{(\hF)}_{\<h\>}\big(B_{\hF}(x_0,c_2r)\big)\leq C_1r^{-d_w}\int_{K\setminus U}|h(x)-a|^2\mu(dx)\quad\forall a\in \R.
\end{equation}
To complete the proof, we show that the right side of \eqref{eqnA7} is bounded by a multiple of the energy measure of a neighborhood of $K\setminus U$. By the heat kernel estimate Proposition \ref{prop26} and \cite[Theorem 1.2]{GHL}, we see the Poincar\'e inequalities
\[ \int_{B_{\hF}(x,c_3s)}\big|h(y)-[h]_{\mu|_{B_{\hF}(x,c_3s)}}\big|^2\mu(dy)\leq C_3s^{d_w}\,\mu^{(\hF)}_{\<h\>}\big(B_{\hF}(x,s)\big)\quad\hbox{ for }x\in \hF,s>0,
\]
for some $C_3>0,c_3\in (0,1)$ depending only on $\hF$, where we use the notation
\[
[h]_{\mu|_A}:=\fint_A h(x)\mu(dx)\hbox{ for }A\subset \hF.
\]
Next, we choose a $(c_3c_2/8)r$-net $\{x^{(i)}\}_{i=1}^N$ of $K\setminus U$, where $N\geq 2$ is an integer depending only on $F$. Let 
$B_i:=B_{\hF}(x^{(i)},c_2r/2)$ and  $B_i'=B_{\hF}(x^{(i)},c_2c_3r/2)$ for each $1\leq i\leq N$. By the Poincar\'e inequalities,
\begin{equation}\label{eqnA8}
\int_{B_i'}\big(h(x)-[h]_{\mu|_{B_i'}}\big)^2\mu(dx)\leq   C_4r^{d_w}\mu^{(\hF)}_{\<h\>}(B_i)\ \hbox{ for }1\leq i\leq N,
\end{equation} 
where $C_4=C_3(c_2/2)^{d_w}$. For each $1\leq i,j\leq N$ such that $\rho(x^{(i)},x^{(j)})<c_3c_2r/4$,
$$ 
B'_i\cap B'_j   \supset  B_{\hF}\big(x^{(i)},c_2c_3r/4\big)\cup B_{\hF}\big(x^{(j)},c_2c_3r/4\big)   .
$$
Moreover, there is a constant $ C_5>0$  depending only on $F$ such that 
$$ 
\mu\big(B_{\hF}(x^{(i)},c_2c_3r/4)\big) \geq C_5\mu(B'_i)  \quad \hbox{and} \quad 
\mu\big(B_{\hF}(x^{(j)},c_2c_3r/4)\big) \geq C_5\mu(B'_j).
$$
Thus by \eqref{eqnA8}, 
\begin{eqnarray*}
	&& \big|[h]_{\mu|_{B'_i}}-[h]_{\mu|_{B_j'}}\big|\\
	&\leq & \frac{1}{\mu(B_i'\cap B_j')}\int_{B_i'\cap B_j'} \left(\Big|h(x)-[h]_{\mu|_{B'_i}}\Big|+\Big|h(x)-[h]_{\mu|_{B_j'}}\Big|\right) \mu(dx)\\
	&\leq & \frac{1}{C_5\mu(B_i')}\int_{B_i'}\Big|h(x)-[h]_{\mu|_{B'_i}}\Big|\mu(dx) 
	+ \frac{1}{C_5\mu(B_j')}\int_{B_j'}\Big|h(x)-[h]_{\mu|_{B'_j}}\Big|\mu(dx)  \\
	&\leq & C_6\sqrt{r^{d_w-d_f}\mu^{(\hF)}_{\<h\>}(B_i\cup B_j)}\\
	&\leq & C_6\sqrt{r^{d_w-d_f}\mu^{(\hF)}_{\<h\>}\big(B_{\hF}(x_0,C_2r+c_2r/2)\setminus B_{\hF}(x_0,c_2r/2)\big)}
\end{eqnarray*}	
for some $C_6$ depending only on $F$. In the third inequality we used that $\mu(B_i')\asymp r^{d_f}$, that is, the ratio of the two sides is bounded above and below by positive constants depending only on $F$. In the last step we used \eqref{eqnA3}, \eqref{eqnA5} and $\{x^{(i)}\}_{i=1}^N\subset K\setminus U$. Next, noticing that $K\setminus U$ is connected and $\{x^{(i)}\}_{i=1}^N$ is a $(c_2c_3r/8)$-net of $K\setminus U$, we have by the triangle inequality that 
\begin{equation} \label{eqnA9}
	\big|[h]_{\mu|_{B'_i}}-[h]_{\mu|_{B_j'}}\big|\leq C_6N\sqrt{r^{d_w-d_f}\mu^{(\hF)}_{\< h\>}\big(B_{\hF}(x_0,C_2r+c_2r/2)\setminus B_{\hF}(x_0,c_2r/2)\big)}
\end{equation}
for every $1\leq i,j\leq N$. It follows from \eqref{eqnA8} and \eqref{eqnA9} that 
\begin{eqnarray}
	&&\int_{K\setminus U}\big(h(x)-[h]_{\mu|_{B_1'}}\big)^2\mu(dx) \nonumber \\  
	&\leq & \sum_{i=1}^N \int_{B_i'}\big(h(x)-[h]_{\mu|_{B'_1}}\big)^2\mu(dx)\nonumber \\ 
	&\leq &  \sum_{i=1}^N \Big(2\int_{B_i'}\big(h(x)-[h]_{\mu|_{B'_i}}\big)^2\mu(dx)+2\mu(B_i')\big|[h]_{\mu|_{B'_i}}-[h]_{\mu|_{B'_1}}\big|^2\Big)\nonumber\\ 
	&\leq &  C_7 r^{d_w}\mu^{(\hF)}_{\<h\>}\big(B_{\hF}(x_0,C_2r+c_2r/2)\setminus B_{\hF}(x_0,c_2r/2)\big),    \label{eqnA10} 
\end{eqnarray}
where the constants $C_7$ depends only on $F$ and we use the fact that $\mu(B_i')\asymp r^{d_f}$. 

Finally, combining \eqref{eqnA7} and \eqref{eqnA10}, we see that 
\[
\mu^{(\hF)}_{\<h\>}\big(B_{\hF}(x_0,c_2r)\big)\leq C_8\mu^{(\hF)}_{\<h\>}\big(B_{\hF}(x_0,C_2r+c_2r/2)\setminus B_{\hF}(x_0,c_2r/2)\big)
\]
for some $C_8\in (0,\infty)$ depending only on $F$. Hence,
\[
\mu^{(\hF)}_{\<h\>}\big(B_{\hF}(x_0,C_2r+c_2r/2)\setminus B_{\hF}(x_0,c_2r/2)\big)\geq \frac{1}{C_8+1}\mu^{(\hF)}_{\<h\>}\big(B_{\hF}(x_0,C_2r+c_2r/2)\big),
\] 
which implies that 
\[
\mu^{(\hF)}_{\<h\>}\big(B_{\hF}(x_0,c_2r/2)\big)\leq \frac{C_8}{C_8+1}\mu^{(\hF)}_{\<h\>}\big(B_{\hF}(x_0,C_2r+c_2r/2)\big).
\]
Since $r\in(0,r_0/2]$ is arbitrary, and $C_2,c_2,C_8$ depend only on $F$, we see that \eqref{eqnA1} holds. 

(ii). The  case $m=0$  is proved  by the same argument. In the reverse Poincar\'e inequalities and the Poincar\'e inequalities, $r^{d_w}$ is replaced by $\psi_0(r)$, and the constants also depend on $\Lambda$. So the constants in the statement depend on $\Lambda$ and $F$. The $m\geq 1$ cases are consequences of the $m=0$ case, since $\bar{\mcE}^{(\hF_m)}$ are scaled version of $\bar{\mcE}^{(\hF_0)}$. 
\end{proof}

Second, we consider the capacitary potential $h$ of a pair $(K,U)$. We show that the set of points at distance less than $\varepsilon$ from $K$ or from the complement of $U$ carries at most the fraction $4c_2\varepsilon^{c_1}$ of the energy measure of $h$.

\begin{proposition}\label{propositionA3}
 Recall that $\mathbb{K}$ was introduced in Subsection \ref{sec:4.3}.
Let $(\mcK_1,\mcK_2)\in \mathbb{K}$, and let $n$ be the integer such that $\mcK_1,\mcK_2\subset \hcQ_n$. 
\begin{enumerate}
\item[\rm (i)] We write $K=F_{\mcK_1}$, $U=\hF\setminus (F_{\hcQ_n(\hF)\setminus \mcK_2})$ and 
\[
D_\varepsilon:=\{x\in U\setminus K:\,\rho(x,K)\geq\varepsilon\text{ and }\rho(x,\hF\setminus U)\geq\varepsilon\}.
\]
Then, there are positive finite $c_1,c_2$ depending only on $(\mcK_1,\mcK_2)$ and $\hF$ such that
\[
\mu^{(\wh {F})}_{\<h\>}\big(D_\varepsilon\big)\geq(1-4c_2\varepsilon^{c_1})\, \mcE^{(\hF)}(h)=(1-4c_2\varepsilon^{c_1})\; \mu^{(\wh {F})}_{\<h\>}\big(U\setminus K\big). 
\] 
for $h\in \mcF^{(\wh {F})}$ such that $h|_{K}=1$, $h|_{\wh {F}\setminus U}=0$ and $h$ is  $\mcE^{(\wh {F})}$-harmonic in $U\setminus K$. 

\item[\rm (ii)] Let $m\geq n^+$, and write $K_m=F_{m,\mcK_1}$, $U_m=\hF_m\setminus F_{m,\hcQ_n(\hF)\setminus \mcK_2}$ and 
\[
D_{m,\varepsilon}:=\{x\in U_m\setminus K_m:\,\rho(x,K_m)\geq\varepsilon\text{ and }\rho(x,\hF_m\setminus U_m)\geq\varepsilon\}.
\]
There are $c_1,c_2\in(0,\infty)$ depending only on $(\mcK_1,\mcK_2)$, $\Lambda$ and $\hF$, and not on $m$, such that
\[
\bar{\mu}^{(\wh {F}_m)}_{\<h\>}\big(D_{m,\varepsilon}\big)\geq(1-4c_2\varepsilon^{c_1})\, \bar{\mcE}^{(\hF_m)}(h)=(1-4c_2\varepsilon^{c_1})\,\bar{\mu}^{(\wh {F}_m)}_{\<h\>}\big(U_m\setminus K_m\big),
\] 
for $h\in W^{1,2}(\hF_m)$ such that $h|_{K_m}=1$, $h|_{\hF_m\setminus U_m}=0$ and $h$ is $\bar{\mcE}^{(\hF_m)}$-harmonic in $U_m\setminus K_m$. 
\end{enumerate}
\end{proposition}
\begin{proof}
The proofs of (i) and (ii) are the same. We prove (ii). 
	
The main step is to show that there are $c_1,c_2\in(0,\infty)$ independent of $m$ such that 
\begin{equation}\label{eqnA11}
h(x)\geq 1-c_2\big(\rho(x,K_m)\big)^{c_1}\text{ and }h(x)\leq c_2\big(\rho(x,\wh {F}_m\setminus U_m)\big)^{c_1}\quad \forall x\in U_m\setminus K_m.
\end{equation}
As before, we let $\big((\bar{X}^{(\wh {F}_m)}_t)_{t\geq 0},\bar{\mathbb{P}}^{(\wh {F}_m)}_x\big)$ be the diffusion process associated with the form $\bar{\mcE}^{(\wh {F}_m)}$ on $W^{1,2}(\wh {F}_m)$. Also, recall that for a Borel set $A$, we let $\sigma_A$ be the entry time and let $\tau_A$ be the exit time:
\[
\sigma_A=\inf\{t\geq 0:\bar{X}_t^{(\wh {F}_m)}\in A\}, \quad \tau_A=\inf\{t\geq 0:\bar{X}_t^{(\wh {F}_m)}\notin A\}
\]
Then 
\[
h(x)=\bar{\bP}^{(\hF_m)}_x\big(\sigma_{K_m}<\tau_{U_m}\big).
\]
	
Recall the heat kernel estimates in Theorem \ref{thm37}, with
\[
\psi_m(r):=
\begin{cases}
r^{d_w},&\text{ if }r\geq L_F^{-m},\\
L_F^{(2-d_w)m}\,r^2,&\text{ if }0<r<L_F^{-m},
\end{cases}
\]
and
\[
\phi_m(r,t):=\begin{cases}
    	(L_F^mr)^2/{L_F^{md_w}t},&\text{ if }L_F^{md_w}t\leq L_F^mr,\\
    	(r^{d_w}/t)^{1/(d_w-1)},&\text{ if }L_F^{md_w}t> L_F^mr.
    \end{cases}
    \]\vspace{0.0cm}
    
    \noindent\textit{Claim 1}. There is $c_3\in (0,1)$ independent of $m$ such that 
    \[
    \bar{\mathbb{P}}^{(\wh {F}_m)}_x\big(\sigma_{K_m}\leq \psi_m(r)\big)\geq c_3\quad \hbox{ for } 0<r<L_F^{-n},\, x\in \hF_m\hbox{ such that }\rho(x,K_m)<r/2.
    \] 
    
    By Theorem \ref{thm37}, for each $y\in B_{\hF_m}(x,r)$, we have the transition kernel estimates
    \[
    \bar{p}_{\psi_m(r)}^{\hF_m}(x,y)\geq \frac{c_1'}{\mu_m\big(B_{\hF_m}(x,r)\big)}e^{-c_2'\,\phi_m(r,\psi_m(r))}= \frac{c_1'e^{-c_2'}}{\mu_m\big(B_{\hF_m}(x,r)\big)},
    \]
    where $c_1',c_2'$ are the constants $c_1,c_2$ of Theorem \ref{thm37}. Moreover,
    \[
    \mu_m\big(K_m\cap B_{\hF_m}(x,r)\big)>c_3'\cdot \mu_m\big(B_{\hF_m}(x,r)\big)
    \] 
    for some constant $c_3'\in (0,1)$ depending only on $F$, where we use the fact that $K_m$ is a union of $n$-cells and $\rho(x,K_m)<r/2<L_F^{-n}/2$. Hence,
    \[
    \bar{\mathbb{P}}^{(\wh {F}_m)}_x\big(\sigma_{K_m}\leq \psi_m(r)\big)\geq \bar{\mathbb{P}}^{(\wh {F}_m)}_x\big(\bar{X}^{(\hF_m)}_{\psi_m(r)}\in K_m\cap B_{\hF_m}(x,r)\big)\geq c_3'c_1'e^{-c_2'}.
    \]\vspace{0cm}

    \noindent\textit{Claim 2}. There is $C_1>0$ independent of $m$ such that 
    \[
    \bar{\mathbb{P}}^{(\wh {F}_m)}_x\big(\tau_{B(x,C_1r)}<\psi_m(r)\big)\leq c_3/2\quad\hbox{ for }x\in\hF_m,r>0. 
    \]
    
    We use Lemma \ref{lemma34} and strong Markov property to see that for $\eta>1$
    \[
    \begin{aligned}
    C_2^{-1}\eta^2\psi_m(r)\leq C_2^{-1}\psi_m(\eta r)&\leq \bar{\mathbb{E}}^{(\wh {F}_m)}_x[\tau_{B(x, \eta r)}]\\
    &\leq \psi_m(r)+\bar{\mathbb{E}}^{(\wh {F}_m)}_x[\tau_{B(x,\eta r)}\circ \theta_{\psi_m(r)};\tau_{B(x,\eta r)}>\psi_m(r)]\\
    & \leq \psi_m(r)+\big(\sup_{y\in \hF_m}\bar{\bE}^{(\hF_m)}_y[\tau_{B(y,2\eta r)}]\big)\cdot \bar{\mathbb{P}}^{(\wh {F}_m)}_x\big(\tau_{B(x, \eta r)}>\psi_m(r)\big)\\
    &\leq \psi_m(r)+C_2\,\psi_m(2\eta r)\cdot\bar{\mathbb{P}}^{(\wh {F}_m)}_x\big(\tau_{B(x,\eta r)}>\psi_m(r)\big)\\
    &\leq \psi_m(r)+C_2(2\eta)^{d_w}\psi_m(r)\cdot  \bar{\mathbb{P}}^{(\wh {F}_m)}_x\big(\tau_{B(x, \eta r)}>\psi_m(r)\big)
    \end{aligned}
    \]
    where $C_2$ is the constant of Lemma \ref{lemma34} and $\theta_t$ is the shift operator, that is,  $X^{(\hF_m)}_{s+t}=X^{(\hF_m)}_s\circ \theta_t$ for each $s\geq 0$. Hence, if we choose $\eta=2C_2$ in the inequality, we see that 
    \[
    \bar{\mathbb{P}}^{(\wh {F}_m)}_x\big(\tau_{B(x,2C_2\,r)}>\psi_m(r)\big)\geq c_4'\quad\hbox{ for }x\in\hF_m,r>0,
    \]
    with $c'_4=(4C_2-1)C_2^{-1}(4C_2)^{-d_w}$. By the strong Markov property, we can see that
    \[
    \begin{aligned}
    \bar{\bP}^{(\wh {F}_m)}_x\big(\tau_{B(x,4C_2\,r)}\leq \psi_m(r)\big)
    \leq &\bar{\mathbb{P}}^{(\wh {F}_m)}_x\big(\tau_{2C_2r}\leq \psi_m(r),\ \tau_{2C_2r}\circ \theta_{\tau_{2C_2r}}\leq \psi_m(r)\big)\\
    \leq &(1-c_4')^2,
    \end{aligned}
    \]
    where we define the stopping time \[\tau_s:=\inf\{t>0:\rho\big(\bar{X}^{(\hF_m)}_t,\bar{X}^{(\hF_m)}_0\big)\geq s\}\]
    for short. Similarly, one can also see that 
    \[
    \bar{\bP}^{(\wh {F}_m)}_x\big(\tau_{B(x,2kC_2\,r)}\leq \psi_m(r)\big)\leq (1-c_4')^k\quad \hbox{ for }k\geq 1.
    \]
    The claim follows by choosing a large enough $k$ and letting $C_1=2kC_2$. 
    
    \medskip

	Combining Claims 1 and 2, we finally see that 
	\[
    \bar{\bP}^{(\wh {F}_m)}_x(\sigma_{K_m}\leq \tau_{C_1r})\geq c_3/2\quad \hbox{ for } 0<r<L_F^{-n},\, x\in \hF_m\hbox{ such that }\rho(x,K_m)<r/2.
	\]
    We can use the strong Markov property to see that 
    \[
    \begin{aligned}
	&\bar{\bP}^{(\wh {F}_m)}_x(\sigma_{K_m}>\tau_{(2C_1+1)^2r/2})\\
	\leq &\bar{\mathbb{P}}^{(\wh {F}_m)}_x(\sigma_{K_m}>\tau_{C_1r}, \sigma_{K_m}\circ\theta_{\tau_{C_1r}}>\tau_{C_1(2C_1+1)r}\circ\theta_{\tau_{C_1r}})\\
	\leq &(1-c_3/2)^2,\qquad\hbox{ if }\rho(x,K_m)<r/2,\ (2C_1+1)r<L_F^{-n}
    \end{aligned}
    \]
    where in the second inequality we use 
    \[
    \bar{\bP}^{(\hF_m)}_{\bar{X}^{(\hF_m)}_{\tau_{C_1r}}}(\sigma_{K_m}>\tau_{C_1(2C_1+1)r})<1-c_3/2\qquad \bar{\bP}^{(\hF_m)}_x\hbox{-a.s.}
    \]
    due to  $\rho(\bar{X}^{(\hF_m)}_{\tau_{C_1r}},K_m)<\rho(x,K_m)+C_1r<(2C_1+1)r/2$ and $(2C_1+1)r<L_F^{-n}$.
    More generally, we have 
    \[
    \bar{\bP}^{(\wh {F}_m)}_x(\sigma_{K_m}>\tau_{(2C_1+1)^kr/2})\leq (1-c_3/2)^k.
    \]
    for any $k\geq 1$, $(2C_1+1)^{k-1}r<L_F^{-n}$ and $\rho(x,K_m)<r/2$. Moreover, 
    \[
    h(x)=\bar{\bP}^{(\hF_m)}_x(\sigma_{K_m}\leq \tau_{U_m})\geq \bar{\bP}^{(\wh {F}_m)}_x(\sigma_{K_m}\leq\tau_{(2C_1+1)^kr/2})
    \]
    if $(2C_1+1)^kr/2<\rho(K_m,\hF_m\setminus U_m)$ and $\rho(x,K_m)<r/2$. Combining the above estimates, we see that there are $c_1,c_2$ such that $h(x)\geq 1-c_2\big(\rho(x,K_m)\big)^{c_1}$, which is the first inequality of \eqref{eqnA11}. The other inequality of \eqref{eqnA11} can be proved with the same method. \medskip 
	
	Now, we fix a small $\varepsilon$, and let 
	\[
	h'= \Big(\frac{h-c_2\varepsilon^{c_1}}{1-2c_2\varepsilon^{c_1}} \Big)^+\wedge 1,
	\]
	then we have 
	\[
	\bar{\mcE}^{(\hF_m)}(h)\leq \bar{\mcE}^{(\hF_m)}(h')=\bar{\mu}^{(\hF_m)}_{\<h'\>}(D_{m,\varepsilon})\leq (1-2c_2\varepsilon^{c_1})^{-2}\bar{\mu}^{(\hF_m)}_{\<h\>}(D_{m,\varepsilon}).
	\]
	The first inequality holds because $h$ and $h'$ have the same values on $K_m$ and on $\hF_m\setminus U_m$, and $h$ is $\bar{\mcE}^{(\hF_m)}$-harmonic in $U_m\setminus K_m$. By \eqref{eqnA11}, $h'(x)=1$ if $\rho(x,K_m)<\varepsilon$, and $h'(x)=0$ if $\rho(x,\hF_m\setminus U_m)<\varepsilon$. This gives the equality. The last inequality follows from the chain rule for energy measures \cite[Theorem 3.2.2]{FOT}. It follows that $\bar{\mu}^{(\wh {F}_m)}_{\<h\>}(D_{m,\varepsilon})\geq (1-2c_2\varepsilon^{c_1})^2\bar{\mcE}^{(\wh {F}_m)}(h)\geq (1-4c_2\varepsilon^{c_1})\bar{\mcE}^{(\wh {F}_m)}(h)$.
\end{proof}

\begin{lemma}\label{lemmaA4}
	Let $(\mathcal{X},\rho)$ be a locally compact separable metric space, and let $\nu$ be a Radon measure on $\mathcal{X}$ with full support. Let $(\mcE,\mcF)$ and $(\mcE',\mcF)$ be strongly local regular Dirichlet forms on $L^2(\mathcal{X};\nu)$ with the same domain, and assume that $\mcE(f)\leq C\,\mcE'(f)$ for all $f\in\mcF$, for a constant $C\in(0,\infty)$. Then $\mu_{\<f\>}(A)\leq C\,\mu'_{\<f\>}(A)$ for each $f\in\mcF$ and each Borel set $A\subset\mathcal{X}$, where $\mu_{\<f\>}$ and $\mu'_{\<f\>}$ are the energy measures of $f$ for $\mcE$ and $\mcE'$.
\end{lemma}

\begin{proof}
	Let $(\mcE,\mcF)$ and $(\mcE',\mcF)$ be strongly local regular Dirichlet forms on $L^2(\mathcal{X};\nu)$ with $\mcE\leq C\mcE'$ on $\mcF$.
	
	\smallskip
	
	\noindent(\emph{Bounded function $f$}). Let $f\in\mcF\cap L^\infty(\mathcal{X};\nu)$ and $\varepsilon>0$. Let $\Phi_\varepsilon(t):=\varepsilon\sin(t/\varepsilon)$ and $\Psi_\varepsilon(t):=\varepsilon\cos(t/\varepsilon)-\varepsilon$ for $t\in\R$. These are $C^1$ functions with bounded derivatives, $\Phi_\varepsilon(0)=\Psi_\varepsilon(0)=0$, $|\Phi_\varepsilon|\leq\varepsilon$, $|\Psi_\varepsilon|\leq2\varepsilon$ and $(\Phi_\varepsilon')^2+(\Psi_\varepsilon')^2=1$. By the chain rule \cite[Theorem 3.2.2]{FOT}, $u_\varepsilon:=\Phi_\varepsilon(f)$ and $w_\varepsilon:=\Psi_\varepsilon(f)$ belong to $\mcF$, and $\mu_{\<u_\varepsilon\>}+\mu_{\<w_\varepsilon\>}=\mu_{\<f\>}$; similarly for $\mu'$. Let $\varphi\in\mcF\cap C_c(\mathcal{X})$ with $0\leq\varphi\leq1$. By the Leibniz rule for energy measures \cite[Section 3.2]{FOT},
	\[
	\mu_{\<\varphi u\>}=\varphi^2\mu_{\<u\>}+2\varphi u\,\mu_{\<\varphi,u\>}+u^2\mu_{\<\varphi\>}\qquad\hbox{for }u\in\mcF\cap L^\infty(\mathcal{X};\nu).
	\]
	The same identity holds for $\mu'$. We apply it to $u=u_\varepsilon$ and $u=w_\varepsilon$, and we use the Cauchy--Schwarz inequality for $\mu_{\<\varphi,u\>}$. We obtain
	\[
	\Big|\mcE(\varphi u_\varepsilon)+\mcE(\varphi w_\varepsilon)-\int\varphi^2\,d\mu_{\<f\>}\Big|\leq 6\,\varepsilon\,\mcE(\varphi)^{1/2}\mcE(f)^{1/2}+5\,\varepsilon^2\,\mcE(\varphi),
	\]
	and the same bound holds with $\mcE',\mu'$ in place of $\mcE,\mu$. Here we used $\mu_{\<g\>}(\mathcal{X})=\mcE(g)$ and $\mu_{\<u_\varepsilon\>},\mu_{\<w_\varepsilon\>}\leq\mu_{\<f\>}$, and the same for $\mcE',\mu'$. Since $\mcE(\varphi u_\varepsilon)+\mcE(\varphi w_\varepsilon)\leq C\big(\mcE'(\varphi u_\varepsilon)+\mcE'(\varphi w_\varepsilon)\big)$, we let $\varepsilon\to0$ and get $\int\varphi^2\,d\mu_{\<f\>}\leq C\int\varphi^2\,d\mu'_{\<f\>}$.
	
	\smallskip

	\noindent(\emph{Energy measure}). Let $K\subset\mathcal{X}$ be compact and $G\supset K$ be open. Since the forms are regular, there is $\varphi\in\mcF\cap C_c(\mathcal{X})$ with $0\leq\varphi\leq1$, $\varphi=1$ on $K$ and $\varphi=0$ outside $G$ \cite[Exercise 1.4.1]{FOT}. Hence $\mu_{\<f\>}(K)\leq C\mu'_{\<f\>}(G)$. The energy measures are finite Radon measures. Taking the infimum over $G$ and then the supremum over $K\subset A$ gives $\mu_{\<f\>}(A)\leq C\mu'_{\<f\>}(A)$.
	
	\smallskip

	\noindent(\emph{General function $f$}). Let $f\in\mcF$ and $f_n:=(f\wedge n)\vee(-n)$. Then $f_n\in\mcF\cap L^\infty(\mathcal{X};\nu)$, and $\lim_{n\to\infty}\mcE(f-f_n)=0$. For each Borel set $A$, $\big|\mu_{\<f\>}(A)^{1/2}-\mu_{\<f_n\>}(A)^{1/2}\big|\leq\mu_{\<f-f_n\>}(A)^{1/2}\leq\mcE(f-f_n)^{1/2}$ \cite[Section 3.2]{FOT}. Hence $\mu_{\<f_n\>}(A)\to\mu_{\<f\>}(A)$, and likewise for $\mcE',\mu'$. The claim follows from the previous step.
\end{proof}

{\noindent\textbf{Acknowledgements.} S.C. is supported by the General Research Fund grant (CUHK14304626) from the Research Grants Council of Hong Kong, and by a direct grant for research (4053774) from the Chinese University of Hong Kong.

\medskip

\noindent\textbf{AI Usage Disclosure.} The authors first studied and developed the proofs for the quenched invariance principle in the i.i.d. random environments  in 2023, alongside with the results in \cite{CaoChen1}, as part of a research program. After the manuscript was completely written and nearly finalized, they used AI tools (ChatGPT and Claude)  to check the arguments and improve the presentation. Claude suggested that with a small adjustment in three places of the proofs, our results can be extended from the i.i.d random environments to locally symmetric, polynomially mixing environments, 
which we did in this final version.  
Both authors have reviewed the final text and take full responsibility for the content of the article.

\vskip 0.2truein 
\end{document}